\documentclass[11pt]{article}
\usepackage[english]{babel}
\usepackage[utf8]{inputenc}
\usepackage[T1]{fontenc}
\usepackage{lmodern}
\usepackage{geometry}
\usepackage{amsmath,amsthm,amssymb}
\usepackage{bbm}
\usepackage{mathrsfs}
\usepackage{booktabs}
\usepackage{array}
\usepackage{caption}
\usepackage{tikz}
\usetikzlibrary{angles,quotes}
\usepackage{tocloft}
\usepackage{titlesec}
\usepackage[nottoc,notlot,notlof]{tocbibind}
\usepackage[hidelinks,pdftitle={The counting problem for roots of harmonic trinomials with vanishing constant coefficient},pdfauthor={Gerardo Barrera, Waldemar Barrera, Juan Pablo Navarrete, Roberto Zamora-Zamora}]{hyperref}
\usepackage{orcidlink}
\numberwithin{equation}{section}
\newtheorem{theorem}{Theorem}[section]
\newtheorem{corollary}[theorem]{Corollary}
\newtheorem{proposition}[theorem]{Proposition}
\newtheorem{lemma}[theorem]{Lemma}
\newtheorem{remark}[theorem]{Remark}
\newtheorem{example}[theorem]{Example}
\newtheorem{hypothesis}{Hypothesis}
\newcommand{\ii}{\mathsf{i}}
\newcommand{\qedw}{\hfill\qedsymbol}
\newcommand{\gc}{\mathsf{gcd}}
\newcommand{\fa}{\mathfrak{a}}
\newcommand{\fb}{\mathfrak{b}}
\newcommand{\fc}{\mathfrak{c}}
\newcommand{\CardZ}{\mathrm{Card}_{\mathbb{Z}}}
\newcommand{\z}{\mathtt{z}}
\newcommand{\ud}{\mathsf{d}}
\newcommand{\MR}[1]{\href{https://mathscinet.ams.org/mathscinet/article?mr=#1}{MR#1}}

\titleformat{\section}
{\centering\normalfont\Large}{\thesection.}{0.5em}{}

\titleformat{\subsection}[runin]
{\normalfont\bfseries}{\thesubsection.}{0.5em}{}[.]

\titleformat*{\paragraph}{\bfseries}

\renewcommand{\arraystretch}{0.93}

\title{\Large The counting problem for roots of harmonic trinomials with vanishing constant coefficient}
\author{Gerardo Barrera\,\orcidlink{0000-0002-8012-2600}
\thanks{\raggedright Center for Mathematical Analysis, Geometry and Dynamical Systems, Mathematics Department,
Instituto Superior T\'ecnico, Universidade de Lisboa, Portugal.
{\footnotesize ORCID iD \mbox{\url{https://orcid.org/0000-0002-8012-2600}}. \href{mailto:gerardo.barrera.vargas@tecnico.ulisboa.pt}{\mbox{gerardo.barrera.vargas@tecnico.ulisboa.pt}}.}}
\and
Waldemar Barrera\,\orcidlink{0000-0001-6885-5556}
\thanks{\raggedright Facultad de Matem\'aticas, Universidad Aut\'onoma de Yucat\'an. Anillo Perif\'erico Norte Tablaje CAT 13615, M\'erida, Yucat\'an, M\'exico.
{\footnotesize
ORCID iD \mbox{\url{https://orcid.org/0000-0001-6885-5556}}. \href{mailto:bvargas@correo.uady.mx}{\mbox{bvargas@correo.uady.mx}}.}}
\and
Juan Pablo Navarrete\,\orcidlink{0000-0002-3930-4365}
\thanks{\raggedright Facultad de Matem\'aticas, Universidad Aut\'onoma de Yucat\'an. Anillo Perif\'erico Norte Tablaje CAT 13615, M\'erida, Yucat\'an, M\'exico.
{\footnotesize
ORCID iD \mbox{\url{https://orcid.org/0000-0002-3930-4365}}. \href{mailto:jp.navarrete@correo.uady.mx}{\mbox{jp.navarrete@correo.uady.mx}}.}}
\and
Roberto Zamora-Zamora\,\orcidlink{0000-0003-0272-657X}
\thanks{\raggedright Departamento de F\'isica, Facultad de Ciencias,
Universidad Nacional Aut\'onoma de M\'exico, Ciudad de M\'exico, Mexico.
{\footnotesize ORCID iD \mbox{\url{https://orcid.org/0000-0003-0272-657X}}. \href{mailto:roberto.zamorazamora@ciencias.unam.mx}{\mbox{roberto.zamorazamora@ciencias.unam.mx}}.}}
}

\begin{document}

\maketitle

{\renewcommand{\thefootnote}{}
\footnotetext{\emph{MSC 2020 subject codes:} Primary 30C15. Secondary 12D10, 26C10, 30C10, 31A05.}
\footnotetext{\emph{Keywords:} Harmonic trinomials, Bohl's theorem, zero counting, lacunary polynomials, Wilmshurst's conjecture.}}

\begin{abstract}
In this manuscript, we study the roots of harmonic trinomials with vanishing constant coefficient and non-zero complex coefficients in degrees $n>m>k\geq1$. For each of the three possible positions of the conjugate variable, we give an exact formula for the number of roots in every open disk centered at the origin. The formula reduces the problem to real polynomials and a real function of one variable. We count each non-zero root once and the origin with weight $k$.
When the term of degree $k$ or $n$ is conjugated, this real function can change its monotonicity twice, whereas for harmonic trinomials with non-zero constant coefficient it changes at most once. We count each occurrence of an integer value on the resulting intervals of monotonicity and treat their endpoints separately.

When the conjugated term has degree $k$, $m$ or $n$, respectively, the total number of roots is at most
\[
3n+2k-4,\qquad n+2m+2k,\qquad
n+2m+2d\left\lceil\frac{2k}{\pi d}\arcsin\!\left(\frac{m-k}{n-k}\right)\right\rceil,
\]
where $d=\gc(n+k,m-k)$ in the third bound. Here $\gc$ denotes the greatest common divisor and $\lceil x\rceil$ denotes the smallest integer that is larger than or equal to $x$. We also obtain a refinement of the first bound involving $\gc(n+k,m+k)$. For the second family the maximum is $n+2m+2k$ for every admissible triple of exponents. For the first family the maximum is equal to $n+2k+2\,\gc(n+k,m+k)$ whenever $\gc(n+k,m+k)\geq k$, and for the third family the maximum is equal to $n+2m$ under an explicit condition on the exponents. All three bounds grow at most linearly in $n$ and imply the inequality conjectured by Wilmshurst for the corresponding family. For each $n\geq3$, the maximum over the three families, all admissible $m,k$ and all non-zero coefficients is $5n-6$.
\end{abstract}

\tableofcontents

\section{Introduction}\label{sec:intro}
\subsection{Motivation, novelty and contributions}
Let $h$ and $g$ be analytic polynomials of degrees $n$ and $\ell$, respectively, with $\ell<n$. The harmonic polynomial $h+\overline{g}$, where the bar denotes the complex conjugate, has at most $n^2$ distinct roots~\cite{Wilmshurst}. For $1\leq\ell<n$, Wilmshurst conjectured the sharper bound $\ell(\ell-1)+3n-2$, see~\cite{WilmshurstThesis} and Remark~2 of~\cite{Wilmshurst}, and counterexamples for some values of $n$ and $\ell$ are given in~\cite{Lee,Lundberg}. For the harmonic trinomials~\eqref{eq:HT1}, the counting results in Theorem~1.1~(iii) of~\cite{Barreracorri} show that the total number of roots is at most $n+2m$, which is consistent with the bound in Wilmshurst's conjecture. In this manuscript we apply Bohl's method to the harmonic trinomials~\eqref{eq:H11},~\eqref{eq:H2} and~\eqref{eq:H3}, whose constant coefficient vanishes.

The bound $n^2$ of~\cite{Wilmshurst} follows from B\'ezout's Theorem, and it is sharp~\cite{Wilmshurst}. For $\ell=1$, Khavinson and \'Swi\k{a}tek~\cite{KhavinsonSwiatek} prove the bound $3n-2$ with methods of holomorphic dynamics. Bshouty and Lyzzaik~\cite{BshoutyLyzzaik} establish the sharpness of this bound for $n\in\{4,5,6,8\}$, and Geyer~\cite{Geyer} shows that it is attained for every $n\geq 2$. For $\ell=n-2$ and $n\geq4$, Lee and Saez~\cite{LeeSaez} obtain a lower bound for the maximal number of distinct roots. The counterexamples of~\cite{Lee} concern the case $\ell=n-3$, and those of~\cite{Lundberg} include every fixed $\ell\geq 10$ and all sufficiently large $n$. The conjecture proposed in~\cite{Lee} in place of Wilmshurst's conjecture implies the bound $2\ell(n-1)+n$ for harmonic polynomials without singular roots, that is, without roots at which $|h'|=|g'|$, where $h'$ and $g'$ denote the derivatives of $h$ and $g$, respectively, and $|\cdot|$ denotes the modulus. For every $1\leq\ell<n$, Theorem~1.1 of~\cite{LundbergRosenZhang} gives at most $(4\ell+1)n-5\ell$ distinct roots. For lacunary harmonic polynomials, explicit counts are available for special families. Brilleslyper, Brooks, Dorff, Howell and Schaubroeck~\cite{BRILLESLYPER} consider the harmonic trinomials \eqref{eq:HT1} with $A=1$, $B>0$, $C=-1$ and $\gc(n,m)=1$, where $\gc$ denotes the greatest common divisor, and they show with the argument principle for harmonic functions that the number of roots increases from $n$ to $n+2m$ as $B$ increases. This range agrees with Theorem~\ref{th:bohlharm}~(iii). For complex $B$, see Theorem~1.1 of~\cite{Brooks}. Melman also derives the extremal counts for harmonic trinomials with a non-zero constant coefficient, see Section~2 of~\cite{Melman2025}. Bohl's method gives in addition the number of roots in every disk centered at the origin, for all non-zero complex coefficients~\cite{Barrera,Barreracorri}, with the counting convention explained after Theorem~\ref{th:bohlharm}.

Trinomial equations have a long history, which includes the location of their roots~\cite{CermakFedorkova2022,Fell,Melman,Theobald}, explicit solutions and series expansions~\cite{Belki,Eagle,Nekrassoff}, the work of Egerv\'ary~\cite{eger,Rapcsak}, which is extended to~\eqref{eq:HT1} in~\cite{BarreraEger}, and the geometry of spaces of trinomials~\cite{Ferrerbook,MunozSeoane}, see also the monographs~\cite{Mardenbook,RahmanSchmeisser,SheilSmallbook}.

For the analytic trinomials $\z^n+\z^m-1$ with integers $1\leq m<n$, Brilleslyper and Schaubroeck~\cite{BrilleslyperSchaubroeck2014} characterize the roots on the unit circle in terms of a divisibility condition on the exponents. They subsequently study the number of roots in the open unit disk~\cite{BrilleslyperSchaubroeck2018}. Howell and Kyle~\cite{Howell} obtain explicit counts inside and outside the unit circle for the same family. J\'ansk\'y and Tom\'a\v{s}ek~\cite{Jansky2023} study the distribution of roots relative to the unit circle for a family of trinomials with complex coefficients.

Trinomials also appear in the stability of linear difference equations with delays~\cite{Cermak2015survey,Cohn1922,Kuruklis} and in knot theory~\cite{BarreraMaganaNavarrete}. The roots of harmonic polynomials, which are also related to gravitational lensing~\cite{AlrajhiThesis,KhavinsonNeumann2008}, are studied in~\cite{Bshouty,Harrat,Hauenstein,Khavinson,Mayya2025}, those of harmonic trinomials in~\cite{BRILLESLYPER,Brooks,Gao,Geleta2026,Mayya2026}, and those of random harmonic polynomials in~\cite{Lerario,LiWei}. For a two-parameter family of harmonic quadrinomials, Alemu and Geleta~\cite{AlemuGeleta} study the number and location of the roots and determine a curve separating the sense-preserving and sense-reversing regions. For $\z^n+a\z^k+b\overline{\z}^{\,k}-1$ with $n>k\geq1$ and $a,b>0$, Carlson~\cite{Carlson} determines the number of roots under explicit inequalities relating $a$ and $b$. The roots of $\z^n\pm\overline{\z}^{\,k}\pm1$ on the unit circle are classified in~\cite{BarreraSelmer}.

\paragraph{Comparison with earlier results.}
With respect to the harmonic trinomials~\eqref{eq:HT1} treated in~\cite{Barrera,Barreracorri}, there are three differences. First, the origin is a root, which is counted $k$ times, see Remark~\ref{rem:origin}. Second, the three families~\eqref{eq:H11},~\eqref{eq:H2} and~\eqref{eq:H3} can have different numbers of roots, depending on which term is conjugated, see Table~\ref{tb:summary}. When no non-zero root is singular, see Subsection~\ref{sub:main}, the lower bounds $n+2k$ for~\eqref{eq:H11} and~\eqref{eq:H3} and $n$ for~\eqref{eq:H2} also follow from the argument principle for harmonic functions~\cite{Duren,Khavinson}. The argument principle gives the difference between the number of non-zero roots with $|h'|>|g'|$ and the number of non-zero roots with $|h'|<|g'|$, and Rouch\'e's theorem applies on the circles on which the modulus of one term is larger than the sum of the moduli of the other two. On the remaining circles no term dominates, and the number of roots in the corresponding disks depends in general on the arguments of the coefficients. Bohl's method gives this number exactly. Third, and this is the main difference, the function of the modulus that governs the counting lacks monotonicity, which makes the computations considerably harder than in~\cite{Barrera,Barreracorri}, see the paragraph on the lack of monotonicity in Subsection~\ref{sub:setting}.

For~\eqref{eq:H2} with $k=1$, $A>0$, $B>0$ and $C=1$, Work shows in Theorem~4.1 and Theorem~5.1 of~\cite{Work} that there are $n$ roots when $B$ is small enough and, under the additional assumption that two annuli contain no roots, $n+2m+2$ roots when $B$ is large enough. For $n=m+2$ the exact number, $n$ or $3n-2$, is also given in Theorem~3.2 of~\cite{Work}. This dichotomy also follows from Corollary~\ref{cor:H2}, Corollary~\ref{cor:H2gap} and Proposition~\ref{prop:gcd}. Indeed, for $k=1$ and $n=m+2$ we have $\gc(n-k,m+k)=m+1$. For these positive coefficients, the total number of roots is $n$ when the function of the modulus that governs the counting is increasing, and it is $n+2(m+1)=3n-2$ otherwise.

For arbitrary $n>m>1$ and the same positive coefficients with $k=1$, Corollary~\ref{cor:H2gap}~(d) and Proposition~\ref{prop:gcd} give $n+2m+2$ roots for all $B>A+1$, without additional conditions.

Geleta and Alemu~\cite{Geleta} obtain annular bounds for the moduli of the roots of certain harmonic trinomials with a non-zero constant coefficient. For~\eqref{eq:H2} divided by $A$, Theorem~3 of~\cite{Geleta2026} localizes the non-zero roots in the closed annulus centered at the origin with inner radius~$\fc$ and outer radius~$\fa$, see Subsection~\ref{sub:main}, and Theorem~4 of~\cite{Geleta2026} characterizes the roots on its two boundary circles. The boundary congruences of~\cite{Geleta2026} are equivalent to~\eqref{eq:typeH2} at $\fc$ and $\fa$. The closed annulus is essential, since a boundary root is possible whenever the corresponding congruences are compatible. The localization results in~\cite{Geleta2026,Geleta} rely on inequalities involving the moduli of the terms. In this manuscript, Bohl's method incorporates the angular information of the associated triangles, and we analyze the monotonicity of the function of the modulus that governs the counting to obtain exact root counts in disks centered at the origin.

\paragraph{Contributions.}
First, for each of the harmonic trinomials $\mathscr{H}_1$, $\mathscr{H}_2$ and $\mathscr{H}_3$ given in~\eqref{eq:H11},~\eqref{eq:H2} and~\eqref{eq:H3} we give the exact number of roots with modulus less than any given $r>0$, for all non-zero complex coefficients, all integers $n>m>k\geq1$ and every shape of the triangle domain given in~\eqref{eq:defT}, see Theorem~\ref{th:H1general}, Theorem~\ref{th:H2} and Theorem~\ref{th:H3}, and Proposition~\ref{prop:gcd} for greatest common divisors larger than one. This number is obtained by counting how many times two explicit real functions of the modulus take integer values, and the radii at which this happens are the moduli of the non-zero roots. As a consequence, we prove the inequality conjectured by Wilmshurst for every harmonic trinomial of the three families, see Theorem~\ref{th:wilmshurst}. These families are not covered by the results of~\cite{Barrera,Barreracorri,Bohl}. The proofs start from Bohl's method~\cite{Bohl}, which is used for~\eqref{eq:HT1} in~\cite{Barrera,Barreracorri}, and they also treat the case in which these functions change their monotonicity twice. The distinction between counting integer values and counting the radii at which they occur already matters for~\eqref{eq:HT1}, as Example~\ref{ex:nine} illustrates. For~\eqref{eq:H11} and~\eqref{eq:H3}, one of these functions can attain the same integer at three distinct radii.

Second, our counting formulas reduce the problem in the complex plane to one real variable. For $j\in\{1,2,3\}$ they involve the constant $P_j$, the real polynomials $\mathscr{A}$, $\mathscr{B}$, $\mathscr{C}$ and $f_j$ and the real function $\Omega_j$, see~\eqref{ec:rdef},~\eqref{eq:defABC},~\eqref{eq:defP1} and~\eqref{eq:defomega1} for $j=1$, Subsection~\ref{sec:pivH2} for $j=2$ and Subsection~\ref{sec:pivH3} for $j=3$. The polynomials $\mathscr{A}$, $\mathscr{B}$ and $\mathscr{C}$ determine the triangle domain, and $f_j$, which has at most two positive roots, determines the radii at which $\Omega_j$ changes its monotonicity. Hence the number of roots in a disk is obtained from finitely many values of $\Omega_j$, without computing any root of $\mathscr{H}_j$. This reduction is also useful in computations, since harmonic polynomials need not be analytic and Newton's method for analytic polynomials does not apply directly, see~\cite{SeteZur} for harmonic functions. Under suitable assumptions, in particular that the Jacobian does not vanish at any root, all the roots of a harmonic function can be computed by the continuation method of~\cite{SeteZurTransport}.

Third, we compute the total numbers of roots, see Corollary~\ref{cor:totalH1}, Corollary~\ref{cor:H2}, Corollary~\ref{cor:H2gap} and Lemma~\ref{lem:totalH3}. For~\eqref{eq:H2}, Corollary~\ref{cor:totalH2} gives the exact minimum and maximum as the coefficients vary. For~\eqref{eq:H11} and~\eqref{eq:H3}, Theorem~\ref{th:maxima} gives the exact maximum under explicit conditions on the exponents.

Fourth, we bound the contribution of the intervals on which $\Omega_1$ and $\Omega_3$ decrease. For~\eqref{eq:H11} and~\eqref{eq:H3}, Lemma~\ref{lem:windowH1} and Lemma~\ref{lem:windowH3} restrict the possible values of $\Omega_1$ and $\Omega_3$ on these intervals. Counting integers in the resulting intervals gives the bounds~\eqref{eq:wilmH1} and~\eqref{eq:wilmH3}, which retain the dependence on $\gc(n+k,m+k)$ and on $\gc(n+k,m-k)$, respectively. In particular, we obtain the bound of Wilmshurst's conjecture, and this bound is attained for $n=3$, $m=2$ and $k=1$, see Remark~\ref{rem:sharp}. For~\eqref{eq:H11} with $k=1$ this bound also follows from~\cite{KhavinsonSwiatek}, and for the distinct roots of~\eqref{eq:H2} and~\eqref{eq:H3} with $m=n-1$ it is equal to $n^2$ and follows from~\cite{Wilmshurst}.
Together with Corollary~\ref{cor:totalH2}, the bounds~\eqref{eq:wilmH1} and~\eqref{eq:wilmH3} give the common bound $5n-6$ for the three families. This bound is attained for every $n\geq3$ by~\eqref{eq:H2} with $m=n-1$ and $k=n-2$, see Corollary~\ref{cor:uniform}.

\paragraph{Idea of the method.}
Let $\z=re^{\ii\phi}$ with $r>0$ and $\phi\in\mathbb{R}$, where $\ii$ denotes the imaginary unit, and let $j\in\{1,2,3\}$. The method has four steps.
\begin{itemize}
\item[(1)] \textit{Triangle.} After division by $r^k$, the equation $\mathscr{H}_j(\z)=0$ states that three complex numbers of moduli $|A|r^{n-k}$, $|B|r^{m-k}$ and $|C|$ add up to zero, that is, they form a possibly degenerate triangle. Hence every non-zero root has its modulus in the closure of the triangle domain $\mathbb{T}$ given in~\eqref{eq:defT}.
\item[(2)] \textit{Congruences.} The argument $\phi$ of a root of modulus $r$ satisfies two congruences modulo $2\pi$ that involve the angles $w_1(r)$ and $w_2(r)$ of this triangle opposite to the sides of lengths $|A|r^{n-k}$ and $|B|r^{m-k}$, respectively, and a sign $\varepsilon\in\{-1,1\}$, which distinguishes the two mirror-image positions of the triangle.
\item[(3)] \textit{Elimination of $\phi$.} Let $r\in\mathbb{T}$ and assume that the relevant greatest common divisor is equal to one. After relabeling the sign $\varepsilon$ if necessary, the two congruences have a solution $\phi$ if and only if $P_j+\varepsilon\Omega_j(r)$ is an integer, and this solution is unique modulo $2\pi$. Here $P_j$ is a constant determined by the exponents and by the arguments of $A$, $B$ and $C$, and $\Omega_j(r)$ is a linear combination of $w_1(r)$ and $w_2(r)$.
\item[(4)] \textit{Counting.} Let $\fc$ and $\fa$ be the smallest and the largest endpoint of $\mathbb{T}$, see Subsection~\ref{sub:main}. For $r\in(\fc,\fa]$, the number of roots with modulus less than $r$ is the number of pairs $(s,\varepsilon)$ with $s\in(\fc,r)\cap\mathbb{T}$ and $\varepsilon\in\{-1,1\}$ such that $P_j+\varepsilon\Omega_j(s)$ is an integer, plus the contributions of the origin and of the degenerate circles, that is, the circles centered at the origin whose radius belongs to the closure of $\mathbb{T}$ and not to $\mathbb{T}$. The pairs are counted on each interval on which $\Omega_j$ is strictly monotone.
\end{itemize}

\paragraph{Organization of the manuscript.}
In Subsection~\ref{sub:setting} we state Hypothesis~\ref{hyp:standing}, we recall Bohl's Theorem for~\eqref{eq:HT1}, we summarize the results in Table~\ref{tb:summary}, and we explain the role of the lack of monotonicity. In Subsection~\ref{sub:main} we introduce the triangle domain $\mathbb{T}$ and the notation. The main results for~\eqref{eq:H11},~\eqref{eq:H2} and~\eqref{eq:H3} are stated in Subsection~\ref{sub:H1}, Subsection~\ref{sub:H2} and Subsection~\ref{sub:H3}, respectively, and the upper bounds and the exact maxima are stated in Subsection~\ref{sub:wilmshurst}. Their proofs are given in Section~\ref{sec:proofsH1}, Section~\ref{sec:proofsH2}, Section~\ref{sec:proofsH3} and Section~\ref{sec:wilmshurst}, respectively. Table~\ref{tb:exH1}, Table~\ref{tb:exH2} and Table~\ref{tb:exH3} give examples that satisfy the hypotheses of the main results for~\eqref{eq:H11},~\eqref{eq:H2} and~\eqref{eq:H3}, respectively. The assumptions on the greatest common divisors are removed in Proposition~\ref{prop:gcd}. In Subsection~\ref{sub:numerics} we explain how the numerical values are computed. In Appendix~\ref{ap:H1} we determine the roots of~\eqref{eq:H11} on each circle centered at the origin and we prove Lemma~\ref{lem:general}.

\subsection{The setting and the counting problem}\label{sub:setting}
\begin{hypothesis}\label{hyp:standing}
The integers $n$, $m$ and $k$ satisfy $n>m>k\geq 1$, and $A=|A|e^{\ii\alpha}$, $B=|B|e^{\ii\beta}$ and $C=|C|e^{\ii\gamma}$ are non-zero complex numbers with $\alpha,\beta,\gamma\in\mathbb{R}$.
\end{hypothesis}
For the three families considered here, we assume Hypothesis~\ref{hyp:standing}. We consider general harmonic trinomials with vanishing constant coefficient. More precisely, we consider lacunary harmonic polynomials of the form
\begin{equation}\label{eq:H11}
\mathscr{H}_1(\z):=A\z^n+B\z^m+C\overline{\z}^k, \quad \z \in \mathbb{C},
\end{equation}
or
\begin{equation}\label{eq:H2}
\mathscr{H}_2(\z):=A\z^n+B\overline{\z}^m+C\z^k, \quad \z \in \mathbb{C},
\end{equation}
or
\begin{equation}\label{eq:H3}
\mathscr{H}_3(\z):=A\overline{\z}^n+B\z^m+C\z^k, \quad \z \in \mathbb{C},
\end{equation}
where $A$, $B$ and $C$ are given in Hypothesis~\ref{hyp:standing}.
We note that the counting problem for trinomials of the form $A\z^n+B\z^m+C\z^k$, $\z\in\mathbb{C}$,
follows from Bohl's Theorem due to the trivial factorization
\[
A\z^n+B\z^m+C\z^k=\z^k(A\z^{n-k}+B\z^{m-k}+C),
\]
see~\cite{Bohl} or Theorem~1.1 in~\cite{Barrera2} and Theorem~1 in~\cite{Cermak2022} for English statements of~\cite{Bohl}.
Recently, in~\cite{Barrera,Barreracorri} Bohl's Theorem has been extended to harmonic trinomials of the form
\begin{equation}\label{eq:HT1}
\mathscr{T}_1(\z):=A\z^n+B\overline{\z}^m+C, \quad \z \in \mathbb{C}.
\end{equation}
We emphasize that~\eqref{eq:H11}, \eqref{eq:H2}~and~\eqref{eq:H3} do not admit a trivial factorization of this kind.
For the reader's convenience, we provide
Bohl's Theorem for the setting of harmonic trinomials excluding the radii $r>0$ that satisfy one of the following \textit{exceptional degenerate cases}:
\[|C|=|A|r^n+|B|r^m,\quad |B|r^m=|A|r^n+|C|\quad \textrm{ or }\quad |A|r^n=|B|r^m+|C|.
\]
By Lemma~2.8 in~\cite{Barrera} we have that the degenerate cases occur only when $r\in \{\fc,\fb_1,\fb_2,\fa\}$, where
$\fc$ is the unique positive solution $r$ of $|C|=|A|r^n+|B|r^m$, $\fa$ is the unique positive solution $r$ of $|A|r^n=|B|r^m+|C|$, and $\fb_1\leq\fb_2$ are the positive solutions $r$ of $|B|r^m=|A|r^n+|C|$, with $\fb_1=\fb_2$ when there is only one. When these solutions exist, we have $\fc<\fb_1\leq\fb_2<\fa$, see Theorem~2.7 of~\cite{Barrera}.
The equation $|B|r^m=|A|r^n+|C|$ may have no positive solution. In this case, the conditions and the terms of Theorem~\ref{th:bohlharm} that involve $\fb_1$ and $\fb_2$ are void. We then interpret both $[\fb_1,\fb_2]$ and $\{\fb_1,\fb_2\}$ as empty sets.
The exceptional degenerate cases are described in~\cite{Barreracorri}.

\begin{theorem}[Bohl's Theorem for harmonic trinomials: non-degenerate case, see~\cite{Barrera,Barreracorri}]\label{th:bohlharm}
Let $n>m\geq1$ be integers and let $A,B,C$ be non-zero complex numbers with arguments $\alpha,\beta,\gamma$, respectively. Assume that $\gc(n,m)=1$.
For the counting formula, let $r>0$ be such that $|A|r^n$, $|B|r^m$
and $|C|$ are the side lengths of a non-degenerate triangle.
For each $s>0$ such that $|A|s^n$, $|B|s^m$ and $|C|$ are the side lengths of a non-degenerate triangle, let $w_1(s)$ and $w_2(s)$ be the angles opposite to the sides of lengths $|A|s^n$ and $|B|s^m$, respectively.
For such an $r$, which belongs to $(\fc,\fa)\setminus[\fb_1,\fb_2]$, it follows that
the number of roots of $\mathscr{T}_1$ with modulus strictly less than $r$, $(\# \mathscr{T}_1)_r$, with each distinct root counted once, is given by
\begin{equation}\label{eq:formula}
\begin{split}
&\#\left\{(s,\varepsilon)\in\big((\fc,r)\setminus[\fb_1,\fb_2]\big)\times\{-1,1\}:\ P_*+\varepsilon\,\Omega_*(s) \textrm{ is an integer}\right\}\\
&\qquad+\mathbbm{1}_{\{P_* \textrm{ is an integer}\}}+\#\big(\{\fb_1,\fb_2\}\cap(0,r)\big)\,\mathbbm{1}_{\{P_*+\frac{m}{2} \textrm{ is an integer}\}},
\end{split}
\end{equation}
where $\#$ denotes the cardinality,
the pivot terms $P_*$ and $\Omega_*(s)$ are given by
\[
P_*:=\frac{n(\beta-\gamma-\pi)+m(\alpha-\gamma-\pi)}{2\pi},
\qquad
\Omega_*(s):= \frac{nw_1(s)-mw_2(s)}{2\pi},
\]
and
$\mathbbm{1}_{\{U\}}:=1$ when the statement $U$ holds true and $\mathbbm{1}_{\{U\}}:=0$ otherwise.
The following bounds hold for the indicated radii, without the triangle assumption on $r$.
\begin{itemize}
\item[(i)] $(\# \mathscr{T}_1)_r=0$ for all $r\in(0,\fc)$.
\item[(ii)] If $\fb_1$ and $\fb_2$ exist, including the case $\fb_1=\fb_2$, then
$(\# \mathscr{T}_1)_r\leq m$ for all $r\in(0,\fb_1)$, whereas
$(\# \mathscr{T}_1)_r\geq m$ for all $r\in(\fb_2,\infty)$.
\item[(iii)] $n\leq (\# \mathscr{T}_1)_r\leq n+2m$
for all $r\in (\fa,\infty)$.
\end{itemize}
\end{theorem}
The bounds in Theorem~\ref{th:bohlharm}~(i)--(iii) are those of Theorem~1.1 of~\cite{Barreracorri}. In particular, item~(iii) replaces the exact count $n+2m$ in Theorem~1.2 of~\cite{Barrera}, which is restated in Theorem~1.2 of~\cite{Campa} for the degrees $n+m$ and $m$. For instance, $n+2m=4$ for $\z^2+\frac{1}{10}\overline{\z}-1$, whereas this harmonic trinomial has exactly two roots. Indeed, the imaginary part of the equation gives $\mathrm{Im}\,\z=0$ or $\mathrm{Re}\,\z=\frac{1}{20}$, where $\mathrm{Re}\,\z$ and $\mathrm{Im}\,\z$ denote the real part and the imaginary part of $\z$, respectively. The second case contradicts the real part, and the real roots are the two solutions of $x^2+\frac{x}{10}-1=0$. Formula~\eqref{eq:formula} differs both from~(1.4) in~\cite{Barrera} and from~(1.1) in~\cite{Barreracorri}, also stated in Theorem~1.4 of~\cite{Campa}. The formula in the corrigendum includes the contribution at $\fc$, but the cardinality of an image set does not record repeated occurrences of an integer on different intervals of monotonicity.
In~\eqref{eq:formula} the sign $\varepsilon$ distinguishes the two mirror-image positions of the triangle with side lengths $|A|s^n$, $|B|s^m$ and $|C|$. Theorem~\ref{th:bohlharm} follows from the arguments in~\cite{Barrera,Barreracorri}, with the following clarification. In~\eqref{eq:formula} each integer is counted once for each pair $(s,\varepsilon)$ for which it is attained by $P_*+\varepsilon\Omega_*(s)$ on $(\fc,r)\setminus[\fb_1,\fb_2]$. This distinction is necessary because $\Omega_*$ is not monotone in general, as shown in Lemma~2.12 of~\cite{Barrera}. Theorem~\ref{th:bohlharm} is also the case $k=0$ of the proofs of Theorem~\ref{th:H2}, Corollary~\ref{cor:H2} and Corollary~\ref{cor:H2gap}, where $\z=0$ is not a root.

\begin{example}[Nine roots and six distinct pairs of a sign and an integer]\label{ex:nine}
Let $\mathscr{T}_1(\z)=\z^4+3e^{\ii}\overline{\z}^3+\frac12$ and $r=3.0152$. Then $P_*=2/\pi-7/2\in(-2.87,-2.86)$. Since $3\cdot2^3-2^4>1/2$ and $0<r^4-3r^3<1/2$, we have $\fb_1<2<\fb_2<r<\fa$. The maximum of $3s^3-s^4$ for $s>0$ occurs at $9/4\in(\fb_1,\fb_2)$. Thus $\Omega_*$ decreases from $0$ to $-3/2$ on the first component $(\fc,\fb_1)$ and increases from $-3/2$ to $\Omega_*(r)$ on $(\fb_2,r]$.

Substitution of $r=3769/1250$ in the Law of Cosines gives
\[
-\frac{833}{1000}<\cos(w_1(r))=\frac{1/4+9r^6-r^8}{3r^3}<-\frac{832}{1000}.
\]
Comparing with $\cos(4\pi/5)$ and $\cos(5\pi/6)$ gives $4\pi/5<w_1(r)<5\pi/6$. Hence $0<w_2(r)<\pi/5$ and $13/10<\Omega_*(r)<5/3$. The integers attained on the two intervals, in order of increasing radius, are therefore
\[
\begin{array}{c|cc}
s&P_*+\Omega_*(s)&P_*-\Omega_*(s)\\ \hline
(\fc,\fb_1)&-3,\,-4&-2\\
(\fb_2,r)&-4,\,-3,\,-2&-2,\,-3,\,-4
\end{array}
\]
as illustrated in Figure~\ref{fig:crossings}.
There is no boundary contribution here, since neither $P_*$ nor $P_*+3/2$ is an integer. Thus~\eqref{eq:formula} gives nine roots inside the disk, and there are $n+2m=10$ roots in total, since $\fb_1<\fb_2$, see Corollary~\ref{cor:H2gap}~(d) with $k=0$. Counting only distinct integer values for each sign would give six inside the disk.
\end{example}
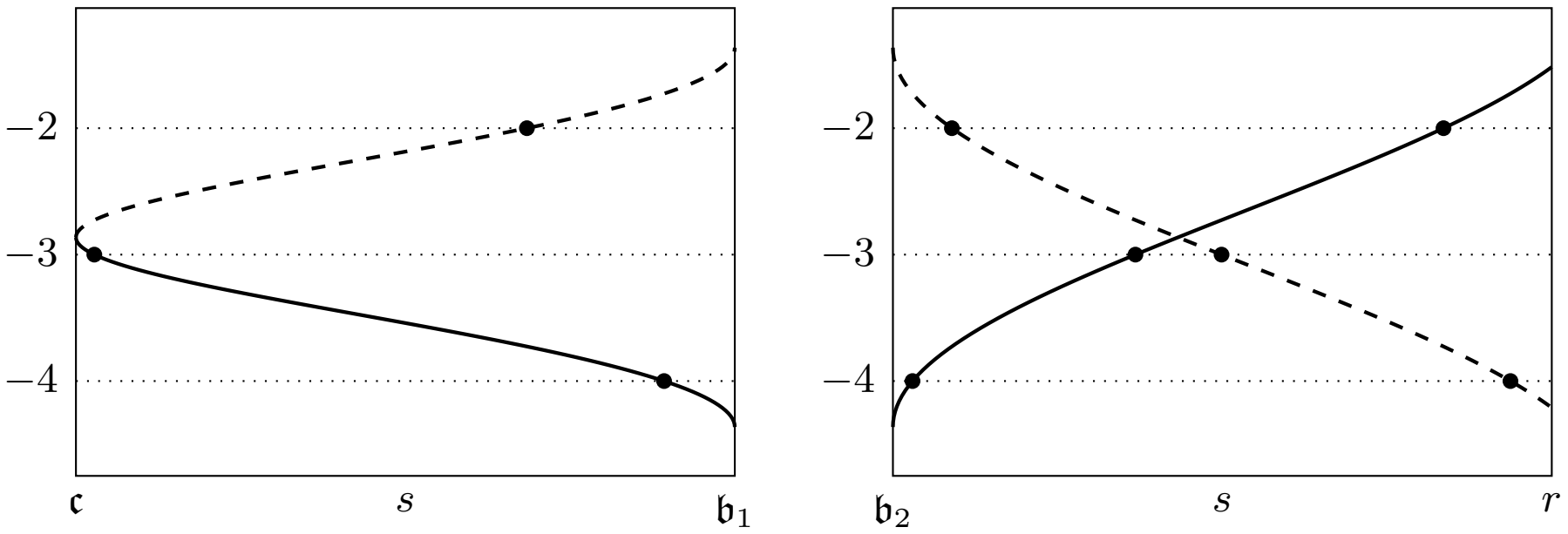
\begin{figure}[htbp]
\centering
\begin{tikzpicture}[x=1cm,y=.96cm,font=\footnotesize]
\begin{scope}[xshift=0.0cm]
\draw[thin] (0,-4.75) rectangle (5,-1.05);
\draw[thin,dotted] (0,-4) node[left] {$-4$} -- (5,-4);
\draw[thin,dotted] (0,-3) node[left] {$-3$} -- (5,-3);
\draw[thin,dotted] (0,-2) node[left] {$-2$} -- (5,-2);
\node[below] at (0,-4.75) {$\fc$};
\node[below] at (5,-4.75) {$\fb_1$};
\node[below] at (2.5,-4.75) {$s$};
\draw[thick,solid] plot coordinates {
(0.00000,-2.86338)
(0.00193,-2.87931)
(0.00771,-2.89524)
(0.01733,-2.91118)
(0.03078,-2.92714)
(0.04804,-2.94311)
(0.06908,-2.95910)
(0.09386,-2.97512)
(0.12236,-2.99117)
(0.15452,-3.00725)
(0.19030,-3.02337)
(0.22964,-3.03954)
(0.27248,-3.05574)
(0.31876,-3.07200)
(0.36840,-3.08831)
(0.42133,-3.10468)
(0.47746,-3.12111)
(0.53671,-3.13761)
(0.59899,-3.15417)
(0.66419,-3.17081)
(0.73223,-3.18751)
(0.80300,-3.20430)
(0.87638,-3.22117)
(0.95227,-3.23812)
(1.03054,-3.25516)
(1.11107,-3.27229)
(1.19375,-3.28951)
(1.27845,-3.30682)
(1.36502,-3.32423)
(1.45335,-3.34174)
(1.54329,-3.35935)
(1.63471,-3.37706)
(1.72746,-3.39488)
(1.82140,-3.41280)
(1.91639,-3.43083)
(2.01227,-3.44897)
(2.10891,-3.46722)
(2.20616,-3.48557)
(2.30385,-3.50404)
(2.40185,-3.52261)
(2.50000,-3.54130)
(2.59815,-3.56010)
(2.69615,-3.57901)
(2.79384,-3.59804)
(2.89109,-3.61717)
(2.98773,-3.63641)
(3.08361,-3.65577)
(3.17860,-3.67523)
(3.27254,-3.69480)
(3.36529,-3.71447)
(3.45671,-3.73425)
(3.54665,-3.75413)
(3.63498,-3.77411)
(3.72155,-3.79420)
(3.80625,-3.81438)
(3.88893,-3.83465)
(3.96946,-3.85502)
(4.04773,-3.87548)
(4.12362,-3.89603)
(4.19700,-3.91666)
(4.26777,-3.93737)
(4.33581,-3.95816)
(4.40101,-3.97903)
(4.46329,-3.99997)
(4.52254,-4.02097)
(4.57867,-4.04205)
(4.63160,-4.06318)
(4.68124,-4.08438)
(4.72752,-4.10563)
(4.77036,-4.12693)
(4.80970,-4.14827)
(4.84548,-4.16966)
(4.87764,-4.19109)
(4.90614,-4.21255)
(4.93092,-4.23404)
(4.95196,-4.25556)
(4.96922,-4.27709)
(4.98267,-4.29865)
(4.99229,-4.32022)
(4.99807,-4.34180)
(5.00000,-4.36338)
};
\fill (4.46339,-4) circle (1.7pt);
\fill (0.13957,-3) circle (1.7pt);
\draw[thick,dashed] plot coordinates {
(0.00000,-2.86338)
(0.00193,-2.84745)
(0.00771,-2.83152)
(0.01733,-2.81558)
(0.03078,-2.79962)
(0.04804,-2.78365)
(0.06908,-2.76766)
(0.09386,-2.75164)
(0.12236,-2.73559)
(0.15452,-2.71951)
(0.19030,-2.70339)
(0.22964,-2.68722)
(0.27248,-2.67102)
(0.31876,-2.65476)
(0.36840,-2.63845)
(0.42133,-2.62208)
(0.47746,-2.60565)
(0.53671,-2.58915)
(0.59899,-2.57259)
(0.66419,-2.55596)
(0.73223,-2.53925)
(0.80300,-2.52246)
(0.87638,-2.50559)
(0.95227,-2.48864)
(1.03054,-2.47160)
(1.11107,-2.45447)
(1.19375,-2.43725)
(1.27845,-2.41994)
(1.36502,-2.40253)
(1.45335,-2.38502)
(1.54329,-2.36741)
(1.63471,-2.34970)
(1.72746,-2.33188)
(1.82140,-2.31396)
(1.91639,-2.29593)
(2.01227,-2.27779)
(2.10891,-2.25955)
(2.20616,-2.24119)
(2.30385,-2.22272)
(2.40185,-2.20415)
(2.50000,-2.18546)
(2.59815,-2.16666)
(2.69615,-2.14775)
(2.79384,-2.12872)
(2.89109,-2.10959)
(2.98773,-2.09035)
(3.08361,-2.07099)
(3.17860,-2.05153)
(3.27254,-2.03196)
(3.36529,-2.01229)
(3.45671,-1.99251)
(3.54665,-1.97263)
(3.63498,-1.95265)
(3.72155,-1.93256)
(3.80625,-1.91238)
(3.88893,-1.89211)
(3.96946,-1.87174)
(4.04773,-1.85128)
(4.12362,-1.83074)
(4.19700,-1.81010)
(4.26777,-1.78939)
(4.33581,-1.76860)
(4.40101,-1.74773)
(4.46329,-1.72679)
(4.52254,-1.70579)
(4.57867,-1.68471)
(4.63160,-1.66358)
(4.68124,-1.64238)
(4.72752,-1.62113)
(4.77036,-1.59984)
(4.80970,-1.57849)
(4.84548,-1.55710)
(4.87764,-1.53567)
(4.90614,-1.51421)
(4.93092,-1.49272)
(4.95196,-1.47121)
(4.96922,-1.44967)
(4.98267,-1.42811)
(4.99229,-1.40654)
(4.99807,-1.38496)
(5.00000,-1.36338)
};
\fill (3.42232,-2) circle (1.7pt);
\end{scope}
\begin{scope}[xshift=6.2cm]
\draw[thin] (0,-4.75) rectangle (5,-1.05);
\draw[thin,dotted] (0,-4) node[left] {$-4$} -- (5,-4);
\draw[thin,dotted] (0,-3) node[left] {$-3$} -- (5,-3);
\draw[thin,dotted] (0,-2) node[left] {$-2$} -- (5,-2);
\node[below] at (0,-4.75) {$\fb_2$};
\node[below] at (5,-4.75) {$r$};
\node[below] at (2.5,-4.75) {$s$};
\draw[thick,solid] plot coordinates {
(0.00000,-4.36338)
(0.00193,-4.32223)
(0.00771,-4.28108)
(0.01733,-4.23992)
(0.03078,-4.19877)
(0.04804,-4.15762)
(0.06908,-4.11647)
(0.09386,-4.07532)
(0.12236,-4.03418)
(0.15452,-3.99303)
(0.19030,-3.95189)
(0.22964,-3.91074)
(0.27248,-3.86960)
(0.31876,-3.82847)
(0.36840,-3.78734)
(0.42133,-3.74621)
(0.47746,-3.70509)
(0.53671,-3.66397)
(0.59899,-3.62286)
(0.66419,-3.58176)
(0.73223,-3.54067)
(0.80300,-3.49959)
(0.87638,-3.45852)
(0.95227,-3.41747)
(1.03054,-3.37643)
(1.11107,-3.33541)
(1.19375,-3.29441)
(1.27845,-3.25343)
(1.36502,-3.21248)
(1.45335,-3.17155)
(1.54329,-3.13066)
(1.63471,-3.08980)
(1.72746,-3.04897)
(1.82140,-3.00819)
(1.91639,-2.96746)
(2.01227,-2.92677)
(2.10891,-2.88614)
(2.20616,-2.84558)
(2.30385,-2.80508)
(2.40185,-2.76466)
(2.50000,-2.72432)
(2.59815,-2.68407)
(2.69615,-2.64392)
(2.79384,-2.60387)
(2.89109,-2.56395)
(2.98773,-2.52416)
(3.08361,-2.48451)
(3.17860,-2.44502)
(3.27254,-2.40570)
(3.36529,-2.36657)
(3.45671,-2.32765)
(3.54665,-2.28895)
(3.63498,-2.25051)
(3.72155,-2.21234)
(3.80625,-2.17448)
(3.88893,-2.13694)
(3.96946,-2.09978)
(4.04773,-2.06302)
(4.12362,-2.02671)
(4.19700,-1.99089)
(4.26777,-1.95562)
(4.33581,-1.92095)
(4.40101,-1.88696)
(4.46329,-1.85370)
(4.52254,-1.82127)
(4.57867,-1.78975)
(4.63160,-1.75925)
(4.68124,-1.72986)
(4.72752,-1.70173)
(4.77036,-1.67497)
(4.80970,-1.64973)
(4.84548,-1.62617)
(4.87764,-1.60445)
(4.90614,-1.58473)
(4.93092,-1.56719)
(4.95196,-1.55200)
(4.96922,-1.53931)
(4.98267,-1.52927)
(4.99229,-1.52201)
(4.99807,-1.51761)
(5.00000,-1.51614)
};
\fill (0.14882,-4) circle (1.7pt);
\fill (1.84041,-3) circle (1.7pt);
\fill (4.17848,-2) circle (1.7pt);
\draw[thick,dashed] plot coordinates {
(0.00000,-1.36338)
(0.00193,-1.40453)
(0.00771,-1.44568)
(0.01733,-1.48684)
(0.03078,-1.52799)
(0.04804,-1.56914)
(0.06908,-1.61029)
(0.09386,-1.65144)
(0.12236,-1.69258)
(0.15452,-1.73373)
(0.19030,-1.77487)
(0.22964,-1.81602)
(0.27248,-1.85716)
(0.31876,-1.89829)
(0.36840,-1.93942)
(0.42133,-1.98055)
(0.47746,-2.02167)
(0.53671,-2.06279)
(0.59899,-2.10390)
(0.66419,-2.14500)
(0.73223,-2.18609)
(0.80300,-2.22717)
(0.87638,-2.26824)
(0.95227,-2.30929)
(1.03054,-2.35033)
(1.11107,-2.39135)
(1.19375,-2.43235)
(1.27845,-2.47333)
(1.36502,-2.51428)
(1.45335,-2.55521)
(1.54329,-2.59610)
(1.63471,-2.63696)
(1.72746,-2.67779)
(1.82140,-2.71857)
(1.91639,-2.75931)
(2.01227,-2.79999)
(2.10891,-2.84062)
(2.20616,-2.88118)
(2.30385,-2.92168)
(2.40185,-2.96210)
(2.50000,-3.00244)
(2.59815,-3.04269)
(2.69615,-3.08285)
(2.79384,-3.12289)
(2.89109,-3.16281)
(2.98773,-3.20260)
(3.08361,-3.24225)
(3.17860,-3.28174)
(3.27254,-3.32106)
(3.36529,-3.36019)
(3.45671,-3.39911)
(3.54665,-3.43781)
(3.63498,-3.47625)
(3.72155,-3.51442)
(3.80625,-3.55228)
(3.88893,-3.58982)
(3.96946,-3.62698)
(4.04773,-3.66374)
(4.12362,-3.70005)
(4.19700,-3.73587)
(4.26777,-3.77114)
(4.33581,-3.80581)
(4.40101,-3.83981)
(4.46329,-3.87306)
(4.52254,-3.90549)
(4.57867,-3.93701)
(4.63160,-3.96752)
(4.68124,-3.99690)
(4.72752,-4.02503)
(4.77036,-4.05179)
(4.80970,-4.07703)
(4.84548,-4.10059)
(4.87764,-4.12231)
(4.90614,-4.14203)
(4.93092,-4.15957)
(4.95196,-4.17476)
(4.96922,-4.18745)
(4.98267,-4.19749)
(4.99229,-4.20475)
(4.99807,-4.20915)
(5.00000,-4.21062)
};
\fill (4.68640,-4) circle (1.7pt);
\fill (2.49405,-3) circle (1.7pt);
\fill (0.44748,-2) circle (1.7pt);
\end{scope}
\end{tikzpicture}
\caption{The solid and dashed curves represent $P_*+\Omega_*(s)$ and $P_*-\Omega_*(s)$, respectively. Each dot counts one root. The panels use different radial scales.}
\label{fig:crossings}
\end{figure}

In Theorem~\ref{th:bohlharm} the numbers $\fc$, $\fb_1$, $\fb_2$ and $\fa$ and the angles $w_1$ and $w_2$ refer to the triangle with side lengths $|A|r^n$, $|B|r^m$ and $|C|$ associated with~\eqref{eq:HT1}, as in Theorem~2.7 of~\cite{Barrera}. From Subsection~\ref{sub:main} on, the same symbols refer to the triangle with side lengths $|A|r^{n-k}$, $|B|r^{m-k}$ and $|C|$, see~\eqref{eq:defT}.

\begin{remark}\label{rem:remocoprime}
The assumption $\gc(n,m)=1$ in Theorem~\ref{th:bohlharm} can be removed by the change of variable $\z\mapsto \z^{d}$ in \eqref{eq:HT1}, where $d:=\gc(n,m)$, which gives a reduced trinomial of the form~\eqref{eq:HT1} with exponents $n/d$ and $m/d$. Each root of the reduced trinomial is non-zero and has exactly $d$ distinct preimages. Thus the original count at radius $r$ is $d$ times the reduced count at radius $r^d$, see Corollary~2.1 in~\cite{Barrera}.
\end{remark}

By Lemma~\ref{lem:deriH1}~in~Subsection~\ref{sec:pivH1} for~\eqref{eq:H11}
we see that on the triangle domain $\mathbb{T}$ given in~\eqref{eq:defT} the derivative of the interval length $2\Omega_1(r)$, where $\Omega_1$ is given in~\eqref{eq:defomega1}, is a positive multiple, depending on $r$, of
\begin{equation}\label{ec:rdef}
r\mapsto f_1(r):=n(n-m)|A|^2r^{2(n-k)}-m(n-m)|B|^2r^{2(m-k)}+(nm-k^2)|C|^2,
\end{equation}
which may take positive and negative values.
For instance,
it may happen that the length of the interval centered at the pivot $P_1$ given in~\eqref{eq:defP1} is increasing, then decreasing, and then increasing again, see~Table~\ref{tb:1}.
The behavior shown in Table~\ref{tb:1} complicates the analysis of Bohl's method.
By Descartes' rule of signs, see Proposition~1 of~\cite{AlbouyFu}, we have that $f_1$ has at most two roots, including multiplicity, on $(0,\infty)$.
\begin{table}[ht!]
\centering
\footnotesize
\renewcommand{\arraystretch}{1.12}
\setlength{\tabcolsep}{5pt}
\captionsetup{font=small,skip=5pt}
\begin{tabular}{@{}lccc@{}}
\toprule
$(n,m,k)$ & $(8,4,1)$ & $(4,3,1)$ & $(6,3,1)$\\
\midrule
$(|A|,|B|,|C|)$ & $(1.8,2.24,0.8)$ & $(1,2^{1/2},(2/11)^{1/2})$ & $(1,1,1)$\\
$s_0$ & $0.8565$ & $1$ & --\\
$s_1$ & $0.8846$ & $1$ & --\\
\midrule
$f_1(r)>0$ & $r\in(0,s_0)\cup(s_1,\infty)$ & $r\in(0,\infty)\setminus\{1\}$ & $r\in(0,\infty)$\\
$f_1(r)<0$ & $r\in(s_0,s_1)$ & -- & --\\
\bottomrule
\end{tabular}
\caption{The function $f_1$ can take positive and negative values. Here $s_0\leq s_1$ are the positive roots of $f_1$, see Lemma~\ref{lem:general}. A dash means that there is no such root or no such $r$. The decimal numbers in the rows of $s_0$ and $s_1$ are rounded to four decimals.}
\label{tb:1}
\end{table}

In the case of trinomials of the form $A\z^n+B\z^m+C$, $\z\in \mathbb{C}$,
following the footnote on p.~564~of~\cite{Bohl} one can deduce that
on each open interval of non-degenerate triangles the derivative of the corresponding
interval length is a positive multiple, depending on $r$, of
\begin{equation}\label{eq:defqr}
r\mapsto
n(n-m)|A|^2 r^{2n} - m(n - m)|B|^2 r^{2m} + nm|C|^2,
\end{equation}
which satisfies
\[
\begin{split}
&n(n-m)|A|^2 r^{2n} - m(n - m)|B|^2 r^{2m} + nm|C|^2\\
&\qquad=
(n|A|r^n - m|B|r^m)^2 + nm(|C| + |A|r^n - |B|r^m)(|C| - |A|r^n + |B|r^m)\\
&\qquad \geq 0\quad\textrm{ whenever }\quad \big||A|r^n-|B|r^m\big|\leq|C|.
\end{split}
\]
Due to the monotonicity on the set of $r>0$ for which $|A|r^n$, $|B|r^m$ and $|C|$ are the side lengths of a triangle,
one can readily count the number of integers in the image of any interval under the corresponding pivot term, whose derivative has the sign of~\eqref{eq:defqr}.
In the case of trinomials of the form $A\z^n+B\overline{\z}^m+C$, $\z\in \mathbb{C}$, on $(\fc,\fa)\setminus[\fb_1,\fb_2]$ the derivative of the pivot term $\Omega_*(r)$ is a positive multiple, depending on $r$, of
\[
r\mapsto (n|A|r^n - m|B|r^m)(n|A|r^n + m|B|r^m),
\]
which has the sign of $n|A|r^{n-m}-m|B|$, see the proof of Lemma~2.12~in~\cite{Barrera}.

Table~\ref{tb:summary} summarizes the results, and it includes~\eqref{eq:HT1} for comparison. For $x\in\mathbb{R}$ we denote by $\lceil x\rceil$ the smallest integer that is larger than or equal to $x$. For~\eqref{eq:H3} the minimum $n+2k$ follows from Lemma~\ref{lem:totalH3} and Proposition~\ref{prop:gcd}, since $d\leq m-k$ gives $n+2m-d\geq n+2k$, and it is attained by Corollary~\ref{cor:H3} when $|B|$ is small enough. Indeed, with the notation of Subsection~\ref{sub:main} and~\eqref{eq:defcrit}, for fixed $A$ and $C$ we have $r_0\to0$ and $|A|r_0^{n-k}+|B|r_0^{m-k}\to0$ as $|B|\to0^+$. Thus $\mathscr{B}(r_0)<0$ and $r_0<\fc$ for all $|B|$ small enough, so Lemma~\ref{lem:windowH3} gives $f_3(r)>0$ for all $r\in\mathbb{T}$, where $f_3$ is given in Lemma~\ref{lem:deriH3}. Likewise, $r_*\to0$ and $f_1(r_*)\to(nm-k^2)|C|^2>0$, giving the minimum for~\eqref{eq:H11} by Corollary~\ref{cor:totalH1} and Proposition~\ref{prop:gcd}. In shape (iii) the total number of roots of~\eqref{eq:H3} is at least $n+2m$, also by Lemma~\ref{lem:totalH3} and Proposition~\ref{prop:gcd}.
\begin{table}[ht!]
\centering
\footnotesize
\renewcommand{\arraystretch}{1.12}
\setlength{\tabcolsep}{3.5pt}
\captionsetup{font=small,skip=5pt}
\begin{tabular}{@{}lcccc@{}}
\toprule
& $\mathscr{T}_1$ in~\eqref{eq:HT1} & $\mathscr{H}_1$ in~\eqref{eq:H11} & $\mathscr{H}_2$ in~\eqref{eq:H2} & $\mathscr{H}_3$ in~\eqref{eq:H3}\\
\midrule
Trinomial & $A\z^n+B\overline{\z}^m+C$ & $A\z^n+B\z^m+C\overline{\z}^k$ & $A\z^n+B\overline{\z}^m+C\z^k$ & $A\overline{\z}^n+B\z^m+C\z^k$\\
$d$ & $\gc(n,m)$ & $\gc(n+k,m+k)$ & $\gc(n-k,m+k)$ & $\gc(n+k,m-k)$\\
Changes of monotonicity & at most $1$ & at most $2$ & at most $1$ & at most $2$\\
Candidate radii & $\left(\frac{m|B|}{n|A|}\right)^{\frac{1}{n-m}}$ & roots $s_0,s_1$ of $f_1$ & root $\rho_2$ of $f_2$ & roots $\sigma_0,\sigma_1$ of $f_3$\\
Roots in a disk & Theorem~\ref{th:bohlharm} & Theorem~\ref{th:H1general} & Theorem~\ref{th:H2} & Theorem~\ref{th:H3}\\
\midrule
Minimum of the total & $n$ & $n+2k$ & $n$ & $n+2k$\\
Upper bound & $n+2m$ & $n+2k+2d\left\lceil\frac{2\kappa_1}{d}\right\rceil$ & $n+2m+2k$ & $n+2m+2d\left\lceil\frac{2\kappa_3}{d}\right\rceil$\\
Pivot bound$^{*}$ & -- & $0<\frac{m+k}{2}-\Omega_1(r)<\kappa_1$ & -- & $\Omega_3(r)<\kappa_3$\\
Simpler upper bound & $n+2m$ & $3n+2k-4$ & $n+2m+2k$ & $n+4m-2$\\
Bound in terms of $n$ & $3n-2$ & $5n-8$ & $5n-6$ & $5n-6$\\
\midrule
Exact maximum & $n+2m$ & $n+2k+2d$ if $2\kappa_1\leq d$ & $n+2m+2k$ & $n+2m$ if $\tau_3\leq1$\\
Maximum otherwise & -- & at least $n+2k+2d$ & -- & at least $n+2m$\\
Examples of maxima & -- & $15$ for $(7,4,3)$ & \shortstack{$5n-6$ for\\$(n,n-1,n-2)$} & $12$ for $(4,3,2)$\\
\midrule
Wilmshurst's bound & $m(m-1)+3n-2$ & $k(k-1)+3n-2$ & $m(m-1)+3n-2$ & $m(m-1)+3n-2$\\
Total number of roots & Theorem~\ref{th:bohlharm}~(iii) (bounds) & Corollary~\ref{cor:totalH1} & Corollary~\ref{cor:H2} & Lemma~\ref{lem:totalH3}\\[-2pt]
& & & Corollary~\ref{cor:H2gap} & \\
\midrule
Maximum for fixed $n$ & $3n-2$ & \multicolumn{3}{c@{}}{$5n-6$ over the three families together (Corollary~\ref{cor:uniform})}\\
\bottomrule
\end{tabular}
\caption{Summary of the results. A candidate radius gives a change of monotonicity within a component only if it lies in the triangle domain and the derivative changes sign there. The roots of $f_1$, $f_2$ and $f_3$ are given in Lemma~\ref{lem:general}, Lemma~\ref{lem:deriH2} and Lemma~\ref{lem:f3sign}, respectively. In the last three columns the root $\z=0$ is counted $k$ times. Subtracting $k-1$ from such a count gives the number of distinct roots. $^{*}$The pivot bounds hold for $r\in\mathbb T$ with $f_j(r)\leq0$ by Lemma~\ref{lem:windowH1} and Lemma~\ref{lem:windowH3}. See~\eqref{eq:kappa1},~\eqref{eq:kappa3} and~\eqref{eq:tau3} for $\kappa_1$, $\kappa_3$ and $\tau_3$. The upper bounds and the exact maxima for $\mathscr{H}_1$, $\mathscr{H}_2$ and $\mathscr{H}_3$ are given in Corollary~\ref{cor:totalH2}, Theorem~\ref{th:wilmshurst} and Theorem~\ref{th:maxima}. The examples list $(n,m,k)$. In the last row $n\geq3$ is fixed and the other exponents and coefficients vary. The bounds $n$ and $n+2m$ for $\mathscr{T}_1$ are those of~\cite{Barreracorri}. The theorems on the roots in a disk assume that $d=1$. For $d>1$ see Remark~\ref{rem:remocoprime} and Proposition~\ref{prop:gcd}.}
\label{tb:summary}
\end{table}

\paragraph{Lack of monotonicity.}
The main difficulty of this manuscript, in comparison with~\cite{Barrera,Barreracorri}, is the lack of monotonicity of $\Omega_1$ and $\Omega_3$. For Bohl's Theorem the corresponding function is monotone. For~\eqref{eq:HT1} it changes its monotonicity at most once, at the explicit radius given in Table~\ref{tb:summary}, which does not depend on $C$. If the set of radii of non-degenerate triangles is not an interval, then this radius does not belong to it, and the function is monotone on each of the two intervals. For~\eqref{eq:H11} and~\eqref{eq:H3} the derivative of $\Omega_j$ has the sign of a polynomial $f_j$ that involves $|A|$, $|B|$ and $|C|$, whose roots are in general not available in closed form. This polynomial can change its sign twice in the triangle domain $\mathbb{T}$ given in~\eqref{eq:defT}, and it can have roots in $\mathbb{T}$ in each of the three shapes of $\mathbb{T}$. This has three consequences. First, the number of roots in a disk is not determined by the values of $\Omega_j$ at the endpoints of the intervals that form $\mathbb{T}$. Second, the roots of $f_j$ have to be located with respect to $\fc$, $\fb_1$, $\fb_2$ and $\fa$ in each shape, which leads to the case distinctions of Corollary~\ref{cor:totalH1} and Lemma~\ref{lem:totalH3}. Third, the total number of roots depends on the values of $\Omega_j$ at the roots of $f_j$, so that the upper bounds require the estimates of Lemma~\ref{lem:windowH1} and Lemma~\ref{lem:windowH3}. For~\eqref{eq:H2} the function $\Omega_2$ changes its monotonicity at most once, but the radius $\rho_2$ of this change also depends on $C$.

The polynomials $f_1$, $f_2$ and $f_3$ given in~\eqref{ec:rdef}, Lemma~\ref{lem:deriH2} and Lemma~\ref{lem:deriH3}, respectively, are related to the Jacobian determinant $|h'|^2-|g'|^2$ of a harmonic function $h+\overline{g}$. The sign of this determinant indicates whether the function preserves or reverses the orientation. Let $j\in\{1,2,3\}$ and let $\z$ be a non-zero root of $\mathscr{H}_j=h+\overline{g}$ with modulus $r$, where $h$ and $g$ are analytic. Since the sum of two of the three terms has the modulus of the third one, a direct computation shows that
\[
r^{2-2k}\left(|h'(\z)|^2-|g'(\z)|^2\right)
\]
is equal to $f_1(r)$ for $j=1$, to $f_2(r)$ for $j=2$ and to $-f_3(r)$ for $j=3$. Hence the sign of $|h'(\z)|^2-|g'(\z)|^2$ depends only on the modulus of the root, and the root is singular if and only if $f_j(r)=0$.

\begin{remark}[Winding numbers]
Some of the total numbers of roots, for instance $n+2m+2k$ for~\eqref{eq:H2} in shape~(iii), see Subsection~\ref{sub:main}, can also be obtained with winding numbers, that is, with the argument principle for harmonic functions~\cite{Duren,Khavinson} and Rouch\'e's theorem. On the circles of radius $r\in\mathbb{T}$ none of the three terms dominates the other two, and the winding numbers have to be computed in another way. Bohl's method replaces this computation by counting the integer values of explicit real functions of $r$, and it gives the exact number of roots in every open disk centered at the origin.
\end{remark}

\subsection{Notation and the triangle domain}\label{sub:main}
We begin by introducing notation used throughout the manuscript.
For $j\in\{1,2,3\}$
and for a given $r\in [0,\infty)$ we denote by
$(\# \mathscr{H}_j)_r$
the number of roots of~$\mathscr{H}_j$
with modulus strictly less than $r$.
Each non-zero root is counted once, and the root $\z=0$ is counted $k$ times, see Remark~\ref{rem:origin}.
In particular, $(\# \mathscr{H}_j)_0=0$. For every $r>0$ the number of distinct roots in the open disk is
\[
(\#\mathscr{H}_j)_r-k+1.
\]
The same subtraction of $k-1$ applies to the total count.
With this convention, all the counting formulas of Theorem~\ref{th:H1general}, Theorem~\ref{th:H2} and Theorem~\ref{th:H3} count each distinct non-zero root once. Writing $\mathscr{H}_j=h+\overline{g}$ with $h$ and $g$ analytic, we say that a non-zero root $\z_0$ is singular when $|h'(\z_0)|=|g'(\z_0)|$. Singular non-zero roots can occur, for instance in shape (ii), see Theorem~\ref{th:H1nueva}.

When referring to the radii $\fb,\fb_1,\fb_2$, we include only those that exist in the shape under consideration.
We then define the triangle domain
\begin{equation}\label{eq:defT}
\begin{split}
\mathbb{T}&:=\left\{r>0:\, \textrm{ the positive numbers }\,
|A|r^{n-k},\,|B|r^{m-k},\,\textrm{ and }\,|C|\,\right.\\
&
\qquad\qquad\qquad\qquad
\left.
\textrm{are the side lengths of a \textit{non-degenerate} triangle}\right\}.
\end{split}
\end{equation}
For any $r\in [0,\infty)$ we consider the following trinomials with non-zero real coefficients
\begin{equation}\label{eq:defABC}
\begin{split}
\mathscr{A}(r)&:=|A|r^{n-k}-|B|r^{m-k}-|C|,\\
\mathscr{B}(r)&:=-|A|r^{n-k}+|B|r^{m-k}-|C|,\\
\mathscr{C}(r)&:=-|A|r^{n-k}-|B|r^{m-k} + |C|.
\end{split}
\end{equation}
The triangle inequality for the lengths of the sides of a given triangle yields
\[
\begin{split}
\mathbb{T}&=\left\{r>0:\,\mathscr{A}(r)< 0,\,\mathscr{B}(r)< 0\,\textrm{ and }\, \mathscr{C}(r)< 0\right\}.
\end{split}
\]
By the Intermediate Value Theorem and
Descartes' rule of signs,
there exists a unique positive number $\fa$
such that $\mathscr{A}(\fa)=0$. Analogously, there exists a unique positive number $\fc$
such that $\mathscr{C}(\fc)=0$.
Moreover, $\mathscr{A}(r)<0$ for all $r\in(0,\fa)$, $\mathscr{A}(r)>0$ for all $r\in(\fa,\infty)$, $\mathscr{C}(r)>0$ for all $r\in(0,\fc)$ and $\mathscr{C}(r)<0$ for all $r\in(\fc,\infty)$, since $\mathscr{A}(0)=-|C|<0$ and $\mathscr{C}$ is strictly decreasing with $\mathscr{C}(0)=|C|>0$.
The function $\mathscr{B}$ attains its global maximum over $[0,\infty)$ only at
\begin{equation}\label{eq:r0b}
r_0:=\left(\frac{|B|(m-k)}{|A|(n-k)}\right)^{\frac{1}{n-m}}.
\end{equation}
By the triangle classification in Theorem~2.7 of~\cite{Barrera}, applied to the exponents $n-k$ and $m-k$, we have that $\mathbb{T}$ has one of the following three shapes:
\begin{itemize}
\item[(i)] $\mathbb{T}=(\fc,\fa)$ when $\mathscr{B}(r_0)<0$.
\item[(ii)] $\mathbb{T}=(\fc,\fb)\cup (\fb,\fa)$ when $\mathscr{B}(r_0)=0$, where $\fb$ is the unique positive root of $\mathscr{B}$, that is, $\fb=r_0$.
\item[(iii)] $\mathbb{T}=(\fc,\fb_1)\cup (\fb_2,\fa)$ when $\mathscr{B}(r_0)>0$, where $\fb_1<\fb_2$ are the positive roots of $\mathscr{B}$. Here, we use again Descartes' rule of signs to ensure that there are no more than two positive roots. We point out that $\fb_1<r_0<\fb_2$.
\end{itemize}
In shapes (ii) and (iii) we have
\[
\fc<\fb_1\leq r_0\leq\fb_2<\fa,
\]
where $\fb_1=\fb_2=\fb$ in shape (ii). Indeed, for each $s\in\{\fb_1,\fb_2\}$, $\mathscr{B}(s)=0$ gives
\[
|B|s^{m-k}=|A|s^{n-k}+|C|,
\]
hence
\[
\mathscr{C}(s)=-2|A|s^{n-k}<0
\]
and $\mathscr{A}(s)=-2|C|<0$, which yields $\fc<s<\fa$.

\begin{figure}[ht!]
\centering
\begin{tikzpicture}[scale=1.0, line cap=round, line join=round]

\coordinate (A) at (0,0);
\coordinate (B) at (5,0);
\coordinate (C) at (1.2,4);

\pic[draw, thick, fill=gray!20, angle radius=8mm, angle eccentricity=1.7, "$w_2(r)$"]{angle = B--A--C};
\pic[draw, thick, fill=gray!20, angle radius=8mm, angle eccentricity=2.05, "$w_1(r)$"]{angle = C--B--A};

\draw[thick] (A) -- (B) -- (C) -- cycle;
\path (A) -- node[below=2pt] {$|C|r^k$} (B);
\path (B) -- node[above right] {$|B|r^m$} (C);
\path (C) -- node[left=3pt] {$|A|r^n$} (A);

\end{tikzpicture}
\caption{Bohl's triangle associated to~\eqref{eq:H11}, with side lengths $|A|r^n$, $|B|r^m$ and $|C|r^k$. The angles $w_1(r)$ and $w_2(r)$ are opposite to the sides of lengths $|A|r^n$ and $|B|r^m$, respectively. The same triangle is used for~\eqref{eq:H2} and~\eqref{eq:H3}.}
\label{fig:triangle-H1}
\end{figure}
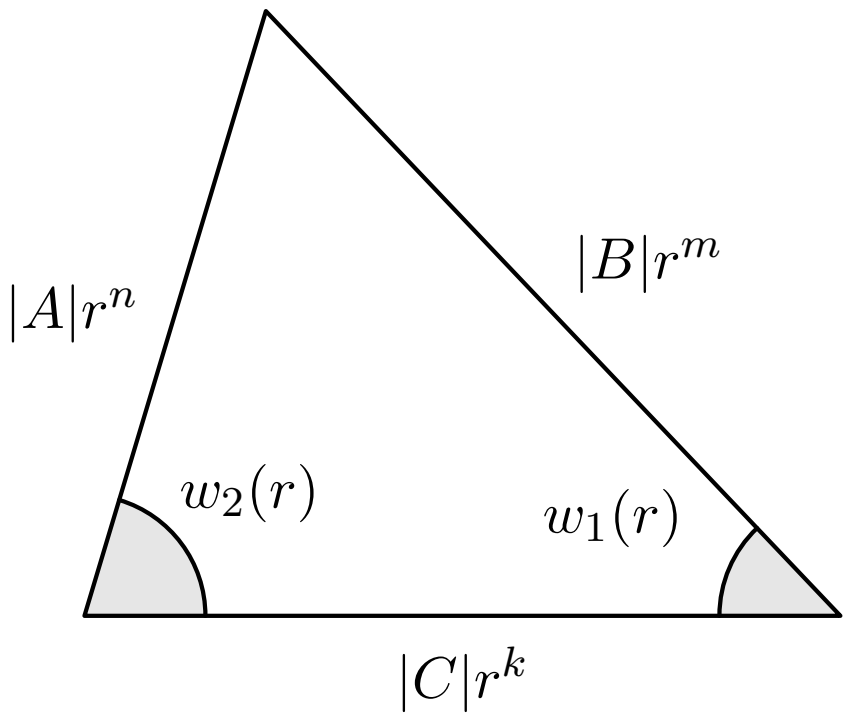

For $r\in\mathbb{T}$ we denote by $w_1(r)$ and $w_2(r)$ the interior angles of the triangle with side lengths $|A|r^{n-k}$, $|B|r^{m-k}$ and $|C|$ that are opposite to the sides of lengths $|A|r^{n-k}$ and $|B|r^{m-k}$, respectively, and by $\Delta(r)$ the area of this triangle. Since the triangle with side lengths $|A|r^{n}$, $|B|r^{m}$ and $|C|r^k$ is obtained by the dilation of factor $r^k$, it has the same angles, see Figure~\ref{fig:triangle-H1}. For $r\in\mathbb{T}$ we have $w_1(r)\in(0,\pi)$, $w_2(r)\in(0,\pi)$ and $\Delta(r)>0$, and the maps $\mathbb{T}\ni r\mapsto w_1(r)$ and $\mathbb{T}\ni r\mapsto w_2(r)$ are smooth.

\begin{remark}\label{rem:origin}
Let $j\in\{1,2,3\}$. Since $n>m>k$, it follows that
\[
\lim_{\z\to0}\frac{|\mathscr{H}_j(\z)|}{|\z|^k}=|C|\neq0.
\]
For this reason, the root $\z=0$ is counted $k$ times. By Lemma~\ref{lem:nosol}, there is no non-zero root of $\mathscr{H}_j$ with modulus strictly less than $\fc$. Hence $(\#\mathscr{H}_j)_r=k$ for all $r\in(0,\fc]$.
\end{remark}

We denote by $\overline{\mathbb{T}}$ the closure of $\mathbb{T}$ with respect to the standard topology of the real line.
For a given set $K \subset \mathbb{R}$ we denote by
\[
\CardZ(K):=\textrm{cardinality of the set } K\cap \mathbb{Z},
\]
where $\mathbb{Z}$ is the set of integers.
For $x,y\in\mathbb{R}$ we write
\begin{equation}\label{eq:congruence}
x\equiv y\qquad\textrm{ when }\qquad x-y\in2\pi\mathbb{Z}.
\end{equation}

Now, we state the corresponding Bohl's Theorem for general harmonic trinomials.

\subsection{Conjugation in the lower degree term}\label{sub:H1}
Let $\mathscr{H}_1$ be the harmonic trinomial given in~\eqref{eq:H11}.
Assume that $\gc(n+k,m+k)=1$, see Proposition~\ref{prop:gcd} for the general case.

Define the pivot terms
\begin{equation}\label{eq:defP1}
P_1:=\frac{(m+k)(\alpha-\gamma-\pi)-(n+k)(\beta-\gamma-\pi)}{2\pi}
\end{equation}
and
\begin{equation}\label{eq:defomega1}
\Omega_1(r):=\frac{(n+k)w_1(r)+(m+k)w_2(r)}{2\pi},\quad r\in \mathbb{T}.
\end{equation}
We extend continuously $\Omega_1$ to $[0,\infty)$ (according to the shape of $\mathbb{T}$) as follows
\begin{equation}\label{eq:omegaext}
\Omega_1(r):=
\begin{cases}
0 & \textrm{ for }\quad r\in [0,\fc],\\
\frac{n+k}{2} & \textrm{ for }\quad r\in [\fa,\infty),\\
\frac{m+k}{2} & \textrm{ for }\quad r\in [\fb_1,\fb_2] \textrm{ or } r=\fb,
\end{cases}
\end{equation}
where we retain the notation $\Omega_1$ for the extension.
The extension is continuous on $[0,\infty)$, since
\[
(w_1(r),w_2(r))\to(0,0)\ \textrm{ as } r\to\fc^{+},\qquad (w_1(r),w_2(r))\to(\pi,0)\ \textrm{ as } r\to\fa^{-},
\]
and $(w_1(r),w_2(r))\to(0,\pi)$ as $r$ tends to $\fb$, $\fb_1$ or $\fb_2$ within $\mathbb{T}$.
By Lemma~\ref{lem:deriH1}, the monotonicity of $\Omega_1$ is determined by the sign of the function $f_1:[0,\infty)\to\mathbb{R}$ given in~\eqref{ec:rdef}.
We start by observing that
\begin{equation}\label{eq:countouter}
(\# \mathscr{H}_1)_r=
\begin{cases}
0 & \textrm{ for }\quad r=0,\\
k & \textrm{ for }\quad r\in (0,\fc],\\
(\# \mathscr{H}_1)_{\fa}+
\mathbbm{1}_{\{
P_1+\frac{n+k}{2}\,
\textrm{ is an integer}\}}
& \textrm{ for }\quad r\in (\fa,\infty),
\end{cases}
\end{equation}
see Remark~\ref{rem:origin}, Lemma~\ref{lem:nosol} and Lemma~\ref{lem:degen}.
In addition to $r_0$ given in~\eqref{eq:r0b}, we define
\begin{equation}\label{eq:r0r1}
r_1:=\left(\frac{|B|}{|A|}\right)^{\frac{1}{n-m}},
\end{equation}
and
\begin{equation}\label{eq:defcrit}
r_*:=\left(\frac{|B|^2 m(m-k)}{|A|^2 n(n-k)}\right)^{\frac{1}{2(n-m)}}.
\end{equation}

Lemma~\ref{lem:general} gives the sign of the function $f_1$.
\begin{lemma}[The sign of the function $f_1$]
\label{lem:general}
Assume Hypothesis~\ref{hyp:standing}. Let $r_0$, $r_1$ and $r_*$ be as in~\eqref{eq:r0b},~\eqref{eq:r0r1} and~\eqref{eq:defcrit}, and let $f_1:[0,\infty)\to\mathbb{R}$ be given in~\eqref{ec:rdef}. Then the following statements hold.
\begin{itemize}
\item[(i)] $r_0<r_*<r_1<\fa$.
\item[(ii)] $f_1$ is strictly decreasing on $[0,r_*]$ and strictly increasing on $[r_*,\infty)$. In addition,
\[
f_1(0)=(nm-k^2)|C|^2>0
\]
and $f_1(r_1)>0$.
\item[(iii)] If $f_1(r_*)\geq 0$, then $f_1(r)>0$ for all $r\in[0,\infty)\setminus\{r_*\}$. If $f_1(r_*)<0$, then $f_1$ has exactly two positive roots $s_0$ and $s_1$, which satisfy $s_0<r_*<s_1<r_1$, and $f_1(r)<0$ for all $r\in(s_0,s_1)$, whereas $f_1(r)>0$ for all $r\in[0,s_0)\cup(s_1,\infty)$.
\item[(iv)]
\[
f_1(r_0)=(nm-k^2)\mathscr{A}(r_0)\mathscr{B}(r_0).
\]
In particular, $f_1(r_0)>0$ in shape (i), $f_1(r_0)=0$ in shape (ii), and $f_1(r_0)<0$ in shape (iii).
\item[(v)] $f_1(r)>0$ for all $r\in\mathbb{T}$ satisfying $r\leq r_0$ or $r\geq r_1$.
\item[(vi)] $f_1(\fc)>0$. In shapes (ii) and (iii), for each $s\in\{\fb,\fb_1,\fb_2\}$ it follows that
\begin{equation}\label{eq:f1atb}
f_1(s)=s^{2(m-k)}\big((n-k)|A|s^{n-m}-(m-k)|B|\big)\big((n+k)|A|s^{n-m}-(m+k)|B|\big).
\end{equation}
In particular, $f_1(\fb_1)>0$ in shape (iii), and in shape (iii) we have $f_1(\fb_2)<0$ if and only if $(n+k)|A|\fb_2^{n-m}<(m+k)|B|$.
\end{itemize}
\end{lemma}

The proof of Lemma~\ref{lem:general} is given in Appendix~\ref{ap:H1}.

\begin{remark}\label{rem:positions}
In shape (iii) the function $f_1$ has exactly two positive roots $s_0<s_1$, and
\[
\fb_1<s_0<r_0<r_*<s_1<r_1<\fa.
\]
Indeed, $f_1(r_0)<0$ by Lemma~\ref{lem:general}~(iv) and $r_0<r_*$, so that $f_1(r_*)<0$ by Lemma~\ref{lem:general}~(ii). Since $f_1(\fb_1)>0$ by Lemma~\ref{lem:general}~(vi) and $\fb_1<r_0$, the monotonicity of $f_1$ on $[0,r_*]$ gives $\fb_1<s_0<r_0$. The remaining inequalities are given in Lemma~\ref{lem:general}~(i) and~(iii). In shape (i) the inequality $\fc<r_0$ may fail. For instance, for $n=9$, $m=4$, $k=1$ and $A=B=C=1$ one has $r_0\approx 0.8219$ and $\fc\approx 0.8725$, see Subsection~\ref{sub:numerics}.
\end{remark}

Theorem~\ref{th:H1general} gives the count for every shape of $\mathbb T$. Its five explicit cases are as follows.
In shape (i), Theorem~\ref{th:H1} applies if $f_1(r)\geq0$ for every $r\in\mathbb T$ and Theorem~\ref{th:H1dip} applies otherwise. Theorem~\ref{th:H1nueva} covers shape (ii). In shape (iii), Theorem~\ref{th:H1nueva1} applies if $f_1(\fb_2)\geq0$ and Theorem~\ref{th:BohlH1neg} applies if $f_1(\fb_2)<0$. The total number of roots in each case is given in Corollary~\ref{cor:totalH1}.
In contrast to Theorem~\ref{th:bohlharm}, the counting formulas in Theorem~\ref{th:H1general}, Theorem~\ref{th:H2} and Theorem~\ref{th:H3} also hold when $r$ is one of the radii $\fb$, $\fb_1$, $\fb_2$ and $\fa$. As in~\eqref{eq:formula}, they count the roots whose modulus is one of the radii $\fc$, $\fb$, $\fb_1$ and $\fb_2$. For $r\in(\fa,\infty)$ they also count the root of modulus $\fa$ when it exists.

\begin{theorem}[Counting formula for $\mathscr{H}_1$ for every shape of $\mathbb{T}$]\label{th:H1general}
Assume Hypothesis~\ref{hyp:standing} and that $\gc(n+k,m+k)=1$. For $r\in(\fc,\fa]$ define
\[
N_1(r):=\#\left\{(s,\varepsilon)\in\big((\fc,r)\cap\mathbb{T}\big)\times\{-1,1\}:\ P_1+\varepsilon\,\Omega_1(s) \textrm{ is an integer}\right\},
\]
and let $D(r)$ be the number of elements of $\overline{\mathbb{T}}\setminus(\mathbb{T}\cup\{\fc,\fa\})$ that are strictly less than $r$, that is, $D(r)=0$ in shape (i), $D(r)=\mathbbm{1}_{\{r>\fb\}}$ in shape (ii), and
\[
D(r)=\mathbbm{1}_{\{r>\fb_1\}}+\mathbbm{1}_{\{r>\fb_2\}}
\]
in shape (iii). Then $N_1(r)$ is finite and
\begin{equation}\label{eq:countgeneral}
(\#\mathscr{H}_1)_r=k+\mathbbm{1}_{\{P_1 \textrm{ is an integer}\}}+N_1(r)+D(r)\,\mathbbm{1}_{\{P_1+\frac{m+k}{2} \textrm{ is an integer}\}}
\end{equation}
for all $r\in(\fc,\fa]$. In addition, for all $r\in(\fa,\infty)$ the number $(\#\mathscr{H}_1)_r$ is given by~\eqref{eq:countouter}.
\end{theorem}
The proof of Theorem~\ref{th:H1general} is given in Subsection~\ref{sec:H10}.

\begin{theorem}[Bohl-type formula for $\mathscr{H}_1$ when $\mathbb{T}=(\fc,\fa)$]\label{th:H1}
Assume Hypothesis~\ref{hyp:standing} and that $\gc(n+k,m+k)=1$.
Assume that $\mathbb{T}=(\fc,\fa)$ and that the function $f_1$ given in~\eqref{ec:rdef} is non-negative on $\mathbb{T}\cap(r_0,r_1)$, where $r_0$ and $r_1$ are defined in~\eqref{eq:r0b} and~\eqref{eq:r0r1}.
Then for all $r\in (\fc,\fa]$ it follows that
\begin{equation}\label{eq:count1}
(\# \mathscr{H}_1)_r=k+\CardZ((P_1-\Omega_1(r),P_1+\Omega_1(r))).
\end{equation}
Moreover, the total number of roots of~\eqref{eq:H11} is equal to $n+2k$. The assumptions on $\mathbb{T}$ and $f_1$ hold in particular when $f_1(r_*)\geq 0$, where $r_*$ is given in~\eqref{eq:defcrit}.
\end{theorem}
The proof of Theorem~\ref{th:H1} is given in Subsection~\ref{sec:H11}.

\begin{theorem}[Bohl-type formula for $\mathscr{H}_1$ when $\mathbb{T}=(\fc,\fb)\cup (\fb,\fa)$, $r_0=\fb$]\label{th:H1nueva}
Assume Hypothesis~\ref{hyp:standing} and that $\gc(n+k,m+k)=1$.
Assume that $\mathbb{T}=(\fc,\fb)\cup (\fb,\fa)$. Then $f_1(\fb)=0$, and the function $f_1$ has exactly one root $s_1$ in $(\fb,\infty)$. Moreover, $s_1\in(r_*,r_1)\subset(\fb,\fa)$, $f_1(r)<0$ for all $r\in(\fb,s_1)$ and $f_1(r)>0$ for all $r\in(\fc,\fb)\cup(s_1,\fa)$. In addition, the following statements hold.
\begin{itemize}
\item[(a)] For all $r\in(\fc,\fb]$ it follows that
\[
(\# \mathscr{H}_1)_r=k+\CardZ((P_1-\Omega_1(r),P_1+\Omega_1(r))).
\]
In particular, if $r=\fb$ and $P_1+\Omega_1(r)$ is an integer, it follows that
\[
(\# \mathscr{H}_1)_r=k+\CardZ((P_1-\Omega_1(r),P_1+\Omega_1(r)))=2k+m-1.
\]
\item[(b)] For all $r\in(\fb,s_1]$ it follows that
\[
(\# \mathscr{H}_1)_r=2k+m+\CardZ\left(\left(P_1+\Omega_1(r),P_1+\tfrac{m+k}{2}\right)\right)+\CardZ\left(\left(P_1-\tfrac{m+k}{2},P_1-\Omega_1(r)\right)\right).
\]
\item[(c)] For all $r\in(s_1,\fa]$ it follows that
\[
\begin{split}
(\# \mathscr{H}_1)_r&=(\# \mathscr{H}_1)_{s_1}+\mathbbm{1}_{\{P_1+\Omega_1(s_1) \textrm{ is an integer}\}}+\mathbbm{1}_{\{P_1-\Omega_1(s_1) \textrm{ is an integer}\}}\\
&\quad+\CardZ((P_1+\Omega_1(s_1),P_1+\Omega_1(r)))+\CardZ((P_1-\Omega_1(r),P_1-\Omega_1(s_1))),
\end{split}
\]
where $(\# \mathscr{H}_1)_{s_1}$ is given in~(b).
\end{itemize}
\end{theorem}
The proof of Theorem~\ref{th:H1nueva} is given in Subsection~\ref{sec:H12}.
Under the assumptions of Theorem~\ref{th:H1nueva}, singular non-zero roots can occur. Indeed, when $P_1+\frac{m+k}{2}$ is an integer, the root $\z_0$ of $\mathscr{H}_1$ of modulus $\fb$ is singular, since the two analytic terms have opposite arguments and
\[
|h'(\z_0)|=\fb^{k-1}\big|n|A|\fb^{n-k}-m|B|\fb^{m-k}\big|
=k|C|\fb^{k-1}=|g'(\z_0)|.
\]
Here we use $(n-k)|A|\fb^{n-k}=(m-k)|B|\fb^{m-k}$ and $\mathscr{B}(\fb)=0$.

\begin{theorem}[Bohl-type formula for $\mathscr{H}_1$ when $\mathbb{T}=(\fc,\fb_1)\cup (\fb_2,\fa)$ and $f_1(\fb_2)\geq 0$]\label{th:H1nueva1}
Assume Hypothesis~\ref{hyp:standing} and that $\gc(n+k,m+k)=1$.
Assume that $\mathbb{T}=(\fc,\fb_1)\cup (\fb_2,\fa)$ with $\fb_1<\fb_2$.
In addition, assume that $f_1(\fb_2)\geq 0$, where $f_1$ is given in~\eqref{ec:rdef}, that is, $(n+k)|A|\fb_2^{n-m}\geq(m+k)|B|$, see Lemma~\ref{lem:general}~(vi).
Then for all $r\in (\fc,\fb_1]\cup(\fb_2,\fa]$ it follows that
\begin{equation}\label{eq:ffg}
(\# \mathscr{H}_1)_r=k+\CardZ((P_1-\Omega_1(r),P_1+\Omega_1(r))).
\end{equation}
For all $r\in(\fb_1,\fb_2]$ it follows that $(\# \mathscr{H}_1)_r=2k+m$.
If $r=\fb_1$ and $P_1+\Omega_1(r)$ is an integer, it follows that
\[
\begin{split}
(\# \mathscr{H}_1)_r&=k+\CardZ((P_1-\Omega_1(r),P_1+\Omega_1(r)))\\
&=k+(m+k-1)=2k+m-1.
\end{split}
\]
Moreover, the total number of roots of~\eqref{eq:H11} is equal to $n+2k$.
\end{theorem}
The proof of Theorem~\ref{th:H1nueva1} is given in Subsection~\ref{sec:H13}.

\begin{remark}
For any shape of $\mathbb{T}$ there are harmonic trinomials of the form~\eqref{eq:H11} such that $f_1$ takes negative values on $\mathbb{T}$.
In fact, numerically one can verify the following.
\begin{itemize}
\item[(1)] For $\mathbb{T}=(\fc,\fa)$, the function $f_1$ takes negative values on $\mathbb{T}$ when $n=8$, $m=4$, $k=1$, $|A|=1.8$, $|B|=2.24$ and $|C|=0.8$, see Table~\ref{tb:1}.
\item[(2)] For $\mathbb{T}=(\fc,\fb)\cup (\fb,\fa)$, the function $f_1$ takes negative values on $\mathbb{T}$ for every choice of $A$, $B$ and $C$, see Theorem~\ref{th:H1nueva}. For instance, $n=8$, $m=4$, $k=1$, $|A|=1$, $|B|=2$ and
\[
|C|=2(6/7)^{3/4}-(6/7)^{7/4}\approx 1.018080,
\]
for which $r_0=(6/7)^{1/4}$ and $\mathscr{B}(r_0)=0$.
\item[(3)] For $\mathbb{T}=(\fc,\fb_1)\cup (\fb_2,\fa)$, the function $f_1$ takes negative values on $\mathbb{T}$ when $n=7$, $m=6$, $k=3$, $|A|=3.5042$, $|B|=3.9575$ and $|C|=0.4183$, for which $\fb_1\approx 0.6142$, $\fb_2\approx 1.0153$ and $f_1(\fb_2)\approx -0.101$.
\end{itemize}
Item~(2) is proved in Theorem~\ref{th:H1nueva}, see Subsection~\ref{sec:H12}. The numerical values in items~(1) and~(3) are obtained as in Subsection~\ref{sub:numerics}.
\end{remark}

\begin{theorem}[Bohl-type formula for $\mathscr{H}_1$ when $\mathbb{T}=(\fc,\fa)$, $f_1(r_*)<0$ and $\fc<r_*$]\label{th:H1dip}
Assume Hypothesis~\ref{hyp:standing} and that $\gc(n+k,m+k)=1$.
Assume that $\mathbb{T}=(\fc,\fa)$ and that $f_1$ takes negative values on $\mathbb{T}$, where $f_1$ is given in~\eqref{ec:rdef}. This assumption holds if and only if $\mathbb{T}=(\fc,\fa)$, $f_1(r_*)<0$ and $\fc<r_*$, where $r_*$ is given in~\eqref{eq:defcrit}.
Then the roots $s_0<s_1$ of $f_1$ given in Lemma~\ref{lem:general}~(iii) satisfy $\fc<s_0<s_1<\fa$, $f_1(r)<0$ for all $r\in(s_0,s_1)$ and $f_1(r)>0$ for all $r\in(\fc,s_0)\cup(s_1,\fa)$. In addition, the following statements hold.
\begin{itemize}
\item[(a)] For all $r\in(\fc,s_0]$ it follows that
\[
(\# \mathscr{H}_1)_r=k+\CardZ((P_1-\Omega_1(r),P_1+\Omega_1(r))).
\]
\item[(b)] For all $r\in(s_0,s_1]$ it follows that
\[
\begin{split}
(\# \mathscr{H}_1)_r&=(\# \mathscr{H}_1)_{s_0}+\mathbbm{1}_{\{P_1+\Omega_1(s_0) \textrm{ is an integer}\}}+\mathbbm{1}_{\{P_1-\Omega_1(s_0) \textrm{ is an integer}\}}\\
&\quad+\CardZ((P_1+\Omega_1(r),P_1+\Omega_1(s_0)))+\CardZ((P_1-\Omega_1(s_0),P_1-\Omega_1(r))),
\end{split}
\]
where $(\# \mathscr{H}_1)_{s_0}$ is given in~(a).
\item[(c)] For all $r\in(s_1,\fa]$ it follows that
\[
\begin{split}
(\# \mathscr{H}_1)_r&=(\# \mathscr{H}_1)_{s_1}+\mathbbm{1}_{\{P_1+\Omega_1(s_1) \textrm{ is an integer}\}}+\mathbbm{1}_{\{P_1-\Omega_1(s_1) \textrm{ is an integer}\}}\\
&\quad+\CardZ((P_1+\Omega_1(s_1),P_1+\Omega_1(r)))+\CardZ((P_1-\Omega_1(r),P_1-\Omega_1(s_1))),
\end{split}
\]
where $(\# \mathscr{H}_1)_{s_1}$ is given in~(b).
\end{itemize}
\end{theorem}
The proof of Theorem~\ref{th:H1dip} is given in Subsection~\ref{sec:H16}.

\begin{theorem}[Bohl-type formula for $\mathscr{H}_1$ when $\mathbb{T}=(\fc,\fb_1)\cup (\fb_2,\fa)$ and $f_1(\fb_2)<0$]\label{th:BohlH1neg}
Assume Hypothesis~\ref{hyp:standing} and that $\gc(n+k,m+k)=1$.
Assume that $\mathbb{T}=(\fc,\fb_1)\cup (\fb_2,\fa)$ with $\fb_1<\fb_2$.
Assume that $f_1(\fb_2)<0$, that is, $(n+k)|A|\fb_2^{n-m}<(m+k)|B|$, see Lemma~\ref{lem:general}~(vi).
Then $f_1$ has exactly one root $s_1$ in $(\fb_2,\infty)$, $s_1\in(\fb_2,r_1)\subset(\fb_2,\fa)$, $f_1(r)<0$ for all $r\in[\fb_2,s_1)$, and $f_1(r)>0$ for all $r\in(\fc,\fb_1)\cup(s_1,\fa)$. In addition, the following statements hold.
\begin{itemize}
\item[(a)] For all $r\in(\fc,\fb_1]$ it follows that
\[
(\# \mathscr{H}_1)_r=k+\CardZ((P_1-\Omega_1(r),P_1+\Omega_1(r))).
\]
\item[(b)] For all $r\in(\fb_1,\fb_2]$ it follows that $(\# \mathscr{H}_1)_r=2k+m$.
\item[(c)] For all $r\in(\fb_2,s_1]$ it follows that
\[
\begin{split}
(\# \mathscr{H}_1)_r&=2k+m+\mathbbm{1}_{\{P_1+\frac{m+k}{2} \textrm{ is an integer}\}}\\
&\quad+\CardZ\left(\left(P_1+\Omega_1(r),P_1+\tfrac{m+k}{2}\right)\right)+\CardZ\left(\left(P_1-\tfrac{m+k}{2},P_1-\Omega_1(r)\right)\right).
\end{split}
\]
\item[(d)] For all $r\in(s_1,\fa]$ it follows that
\[
\begin{split}
(\# \mathscr{H}_1)_r&=(\# \mathscr{H}_1)_{s_1}+\mathbbm{1}_{\{P_1+\Omega_1(s_1) \textrm{ is an integer}\}}+\mathbbm{1}_{\{P_1-\Omega_1(s_1) \textrm{ is an integer}\}}\\
&\quad+\CardZ((P_1+\Omega_1(s_1),P_1+\Omega_1(r)))+\CardZ((P_1-\Omega_1(r),P_1-\Omega_1(s_1))),
\end{split}
\]
where $(\# \mathscr{H}_1)_{s_1}$ is given in~(c).
\end{itemize}
\end{theorem}
The proof of Theorem~\ref{th:BohlH1neg} is presented in
Subsection~\ref{sec:H14}.

\begin{corollary}[Total number of roots of $\mathscr{H}_1$]\label{cor:totalH1}
Assume Hypothesis~\ref{hyp:standing} and that $\gc(n+k,m+k)=1$. The total number of roots of~\eqref{eq:H11} is given as follows.
\begin{itemize}
\item[(a)] Under the assumptions of Theorem~\ref{th:H1} or under the assumptions of Theorem~\ref{th:H1nueva1}, it is equal to $n+2k$.
\item[(b)] Under the assumptions of Theorem~\ref{th:H1dip}, it is equal to
\[
\begin{split}
&n+2k+2\,\CardZ((P_1+\Omega_1(s_1),P_1+\Omega_1(s_0)))+2\,\CardZ((P_1-\Omega_1(s_0),P_1-\Omega_1(s_1)))\\
&\quad+\mathbbm{1}_{\{P_1+\Omega_1(s_0) \textrm{ is an integer}\}}+\mathbbm{1}_{\{P_1-\Omega_1(s_0) \textrm{ is an integer}\}}\\
&\quad+\mathbbm{1}_{\{P_1+\Omega_1(s_1) \textrm{ is an integer}\}}+\mathbbm{1}_{\{P_1-\Omega_1(s_1) \textrm{ is an integer}\}}.
\end{split}
\]
\item[(c)] Under the assumptions of Theorem~\ref{th:H1nueva}, it is equal to
\[
\begin{split}
&n+2k+2\,\CardZ\left(\left(P_1+\Omega_1(s_1),P_1+\tfrac{m+k}{2}\right)\right)+2\,\CardZ\left(\left(P_1-\tfrac{m+k}{2},P_1-\Omega_1(s_1)\right)\right)\\
&\quad+\mathbbm{1}_{\{P_1+\Omega_1(s_1) \textrm{ is an integer}\}}+\mathbbm{1}_{\{P_1-\Omega_1(s_1) \textrm{ is an integer}\}}+\mathbbm{1}_{\{P_1+\frac{m+k}{2} \textrm{ is an integer}\}}.
\end{split}
\]
\item[(d)] Under the assumptions of Theorem~\ref{th:BohlH1neg}, it is equal to the number given in~(c), with $s_1$ given in Theorem~\ref{th:BohlH1neg}, plus $\mathbbm{1}_{\{P_1+\frac{m+k}{2} \textrm{ is an integer}\}}$.
\end{itemize}
In particular, the harmonic trinomial~\eqref{eq:H11} has at least $n+2k$ roots.
\end{corollary}
The proof of Corollary~\ref{cor:totalH1} is given in Subsection~\ref{sec:H17}.

\begin{remark}\label{rem:total}
In Theorem~\ref{th:H1nueva}, Theorem~\ref{th:H1dip} and Theorem~\ref{th:BohlH1neg} the total number of roots of~\eqref{eq:H11} is $(\#\mathscr{H}_1)_{\fa}+\mathbbm{1}_{\{P_1+\frac{n+k}{2} \textrm{ is an integer}\}}$, and it can be strictly larger than $n+2k$, see Corollary~\ref{cor:totalH1}. For instance, for $n=8$, $m=4$, $k=1$, $A=e^{0.3\ii}$, $B=2e^{1.1\ii}$ and $C=|C|e^{\ii\gamma}$ with
\[
|C|=2(6/7)^{3/4}-(6/7)^{7/4}
\]
and $\gamma=(8.4-\pi)/4\approx 1.314602$ chosen so that $P_1+\frac{m+k}{2}$ is an integer, one finds numerically $11$ roots, whereas $n+2k=10$. This agrees with Corollary~\ref{cor:totalH1}~(c), in which $\Omega_1(s_1)\approx 2.4769$, the two terms $\CardZ$ vanish and only the last indicator function is different from zero. For $n=8$, $m=4$, $k=1$, $A=1$, $B=2e^{\ii}$ and $C=1.021\,e^{3.072\,\ii}$ we have $\mathbb{T}=(\fc,\fa)$, $s_0\approx 0.9668$ and $s_1\approx 0.9940$, and the interval
\[
(P_1+\Omega_1(s_1),P_1+\Omega_1(s_0))\approx(4.9977,5.0029)
\]
contains the integer $5$, so that Corollary~\ref{cor:totalH1}~(b) gives $n+2k+2=12$ roots, which is also the number of roots found numerically. These numbers do not exceed the bound $k(k-1)+3n-2=22$ of Wilmshurst's conjecture, see Theorem~\ref{th:wilmshurst}. For $n=8$, $m=4$ and $k=1$ the first number in~\eqref{eq:wilmH1} is equal to $12$, so that for all non-zero complex numbers $A$, $B$ and $C$ the harmonic trinomial~\eqref{eq:H11} with $n=8$, $m=4$ and $k=1$ has at most $12$ roots, see Theorem~\ref{th:wilmshurst}~(a), and the second example attains this number.
The first claim follows from~\eqref{eq:countouter}. The examples are computed numerically, see Subsection~\ref{sub:numerics}.
\end{remark}

Table~\ref{tb:exH1} illustrates the results of Subsection~\ref{sub:H1}, and Table~\ref{tb:exLem} gives examples for Lemma~\ref{lem:general}. In these two tables we have $(n,m,k)=(3,2,1)$ and $|A|=1$. Then $\gc(n+k,m+k)=1$, $r_0=\frac{|B|}{2}$, $r_*=\frac{|B|}{\sqrt{3}}$, $r_1=|B|$ and
\[
\mathscr{B}(r_0)=\frac{|B|^2}{4}-|C|,\qquad f_1(r)=3r^4-2|B|^2r^2+5|C|^2.
\]
Hence $\mathbb{T}$ has shape (i), (ii) or (iii) when $|B|^2<4|C|$, $|B|^2=4|C|$ or $|B|^2>4|C|$, respectively. By Lemma~\ref{lem:general}~(vi), in shape (iii) we have $f_1(\fb_2)\geq0$ if and only if $4\fb_2\geq3|B|$. For instance, $B=1$ and $C=3/16$ give $\fb_1=1/4$, $\fb_2=3/4$ and $f_1(\fb_2)=0$.

\begin{table}[p!]
\centering
\footnotesize
\renewcommand{\arraystretch}{1.07}
\setlength{\tabcolsep}{5pt}
\captionsetup{font=small,skip=5pt}
\begin{tabular}{@{}lccccccc@{}}
\toprule
Theorem & \ref{th:H1} & \ref{th:H1} & \ref{th:H1nueva} & \ref{th:H1nueva1} & \ref{th:H1dip} & \ref{th:H1dip} & \ref{th:BohlH1neg}\\
\midrule
$B$ & $1$ & $1$ & $2$ & $3$ & $1$ & $1$ & $1$\\
$C$ & $1$ & $-1$ & $1$ & $1$ & $0.255$ & $0.0102(24+7\ii)$ & $0.24$\\
Shape of $\mathbb{T}$ & (i) & (i) & (ii) & (iii) & (i) & (i) & (iii)\\
$f_1(r)<0$ for some $r\in\mathbb T$ & no & no & yes & no & yes & yes & yes\\
\midrule
$P_1$ & $0.5$ & $1$ & $0.5$ & $0.5$ & $0.5$ & $0.5452$ & $0.5$\\
$P_1+(m+k)/2$ & $2$ & $2.5$ & $2$ & $2$ & $2$ & $2.0452$ & $2$\\
$P_1+(n+k)/2$ & $2.5$ & $3$ & $2.5$ & $2.5$ & $2.5$ & $2.5452$ & $2.5$\\
$N_1(\fa)$ & $4$ & $2$ & $4$ & $2$ & $4$ & $6$ & $4$\\
$D(\fa)$ & $0$ & $0$ & $1$ & $2$ & $0$ & $0$ & $2$\\
\midrule
\multicolumn{8}{@{}l}{Radii}\\
\quad $\fc$ & $0.6180$ & $0.6180$ & $0.4142$ & $0.3028$ & $0.2106$ & $0.2106$ & $0.2000$\\
\quad $\fb_1$ & -- & -- & $1.0000$ & $0.3820$ & -- & -- & $0.4000$\\
\quad $\fb_2$ & -- & -- & $1.0000$ & $2.6180$ & -- & -- & $0.6000$\\
\quad $s_0$ & -- & -- & -- & -- & $0.5301$ & $0.5301$ & --\\
\quad $s_1$ & -- & -- & $1.2910$ & -- & $0.6210$ & $0.6210$ & $0.6755$\\
\quad $\fa$ & $1.6180$ & $1.6180$ & $2.4142$ & $3.3028$ & $1.2106$ & $1.2106$ & $1.2000$\\
\midrule
\multicolumn{8}{@{}l}{Number of roots $(\#\mathscr{H}_1)_r$}\\
\quad $r=\fb_1$ & -- & -- & $3$ (a) & $3$ & -- & -- & $3$ (a)\\
\quad $r=\fb_2$ & -- & -- & $3$ (a) & $4$ & -- & -- & $4$ (b)\\
\quad $r=s_0$ & -- & -- & -- & -- & $3$ (a) & $4$ (a) & --\\
\quad $r=s_1$ & -- & -- & $4$ (b) & -- & $3$ (b) & $5$ (b) & $5$ (c)\\
\quad $r=\fa$ & $5$ & $4$ & $6$ (c) & $5$ & $5$ (c) & $7$ (c) & $7$ (d)\\
\midrule
Total number of roots & $5$ & $5$ & $6$ & $5$ & $5$ & $7$ & $7$\\
Total in terms of $n$, $k$ & $n+2k$ & $n+2k$ & $n+2k+1$ & $n+2k$ & $n+2k$ & $n+2k+2$ & $n+2k+2$\\
Item of Corollary~\ref{cor:totalH1} & (a) & (a) & (c) & (a) & (b) & (b) & (d)\\
\bottomrule
\end{tabular}
\caption{Examples for the results of Subsection~\ref{sub:H1}. Each column is the harmonic trinomial $\z^3+B\z^2+C\overline{\z}$ with the given $B$ and $C$. The letters (a), (b), (c) and (d) after the numbers of roots are the items of the theorem in the first row. The values of $P_1$, $N_1(\fa)$ and $D(\fa)$ illustrate Theorem~\ref{th:H1general}. In shape (ii) we write $\fb_1=\fb_2=\fb$. A dash means that the radius does not occur in the theorem. The radii and the values of $P_1$ in the sixth column are rounded to four decimals, and the root $\z=0$ is counted $k=1$ times.}
\label{tb:exH1}

\vspace{4pt}
\begin{tabular}{@{}llccccc@{}}
\toprule
Item & $B$ & $1$ & $1$ & $2$ & $3$ & $1$\\
& $C$ & $1$ & $0.255$ & $1$ & $1$ & $0.24$\\
& Shape of $\mathbb{T}$ & (i) & (i) & (ii) & (iii) & (iii)\\
\midrule
(i) & $r_0$ & $0.5000$ & $0.5000$ & $1.0000$ & $1.5000$ & $0.5000$\\
(i) & $r_*$ & $0.5774$ & $0.5774$ & $1.1547$ & $1.7321$ & $0.5774$\\
(i) & $r_1$ & $1.0000$ & $1.0000$ & $2.0000$ & $3.0000$ & $1.0000$\\
(i) & $\fa$ & $1.6180$ & $1.2106$ & $2.4142$ & $3.3028$ & $1.2000$\\
\midrule
(iii) & $s_0$ & -- & $0.5301$ & $1.0000$ & $0.5404$ & $0.4587$\\
(iii) & $s_1$ & -- & $0.6210$ & $1.2910$ & $2.3891$ & $0.6755$\\
\midrule
(ii) & $f_1(0)$ & $5.0000$ & $0.3251$ & $5.0000$ & $5.0000$ & $0.2880$\\
(vi) & $f_1(\fc)$ & $4.6738$ & $0.2423$ & $3.7157$ & $3.3751$ & $0.2128$\\
(vi) & $f_1(\fb_1)$ & -- & -- & $0$ & $2.4377$ & $0.0448$\\
(iv), (v) & $f_1(r_0)$ & $4.6875$ & $0.0126$ & $0$ & $-20.3125$ & $-0.0245$\\
(iii) & $f_1(r_*)$ & $4.6667$ & $-0.0082$ & $-0.3333$ & $-22.0000$ & $-0.0453$\\
(vi) & $f_1(\fb_2)$ & -- & -- & $0$ & $22.5623$ & $-0.0432$\\
(ii), (v) & $f_1(r_1)$ & $6.0000$ & $1.3251$ & $21.0000$ & $86.0000$ & $1.2880$\\
\bottomrule
\end{tabular}
\caption{Examples for Lemma~\ref{lem:general}. Each column is the harmonic trinomial $\z^3+B\z^2+C\overline{\z}$ with the given $B$ and $C$, and the first column gives the item of Lemma~\ref{lem:general}. In shape (ii) we write $\fb_1=\fb_2=\fb$. A dash means that the radius does not exist. The numbers are rounded to four decimals.}
\label{tb:exLem}
\end{table}

\subsection{Conjugation in the middle degree term}\label{sub:H2}
Let $\mathscr{H}_2$ be the harmonic trinomial given in~\eqref{eq:H2}, and assume that $\gc(n-k,m+k)=1$, see Proposition~\ref{prop:gcd} for the general case. The pivot terms $P_2$ and $\Omega_2$ are given in~\eqref{eq:defP2} and~\eqref{eq:defomega2} of Subsection~\ref{sec:pivH2}. We extend $\Omega_2$ continuously to $\overline{\mathbb{T}}$ by
\begin{equation}\label{eq:omega2ext}
\Omega_2(\fc):=0,\qquad \Omega_2(\fa):=\frac{n-k}{2}\qquad\textrm{ and }\qquad \Omega_2(s):=-\frac{m+k}{2}\quad\textrm{ for }\quad s\in\{\fb,\fb_1,\fb_2\},
\end{equation}
which are the limits of $\Omega_2(r)$ as $r$ tends to these points within $\mathbb{T}$. Let $\rho_2$ be the unique positive root of the function $f_2$ given in Lemma~\ref{lem:deriH2}. By Lemma~\ref{lem:deriH2}, $\Omega_2$ is strictly decreasing on every interval contained in $\mathbb{T}\cap(0,\rho_2]$ and strictly increasing on every interval contained in $\mathbb{T}\cap[\rho_2,\infty)$. We recall that $D(r)$ is defined in Theorem~\ref{th:H1general}.

\begin{theorem}[Counting formula for $\mathscr{H}_2$ for every shape of $\mathbb{T}$]\label{th:H2}
Assume Hypothesis~\ref{hyp:standing} and that $\gc(n-k,m+k)=1$. For $r\in(\fc,\fa]$ define
\[
N_2(r):=\#\left\{(s,\varepsilon)\in\big((\fc,r)\cap\mathbb{T}\big)\times\{-1,1\}:\ P_2+\varepsilon\,\Omega_2(s) \textrm{ is an integer}\right\}.
\]
Then $N_2(r)$ is finite and
\begin{equation}\label{eq:countH2}
(\#\mathscr{H}_2)_r=k+\mathbbm{1}_{\{P_2 \textrm{ is an integer}\}}+N_2(r)+D(r)\,\mathbbm{1}_{\{P_2+\frac{m+k}{2} \textrm{ is an integer}\}}
\end{equation}
for all $r\in(\fc,\fa]$, while for all $r\in(\fa,\infty)$ it follows that
\[
(\#\mathscr{H}_2)_r=(\#\mathscr{H}_2)_{\fa}+\mathbbm{1}_{\{P_2+\frac{n-k}{2} \textrm{ is an integer}\}}.
\]
\end{theorem}
The proof of Theorem~\ref{th:H2} is given in Subsection~\ref{sec:prH2}. The number $N_2(r)$ is computed explicitly in Corollary~\ref{cor:H2} when $\mathbb{T}$ has shape (i), and in Corollary~\ref{cor:H2gap} when $\mathbb{T}$ has shape (ii) or shape (iii).

\begin{corollary}[Bohl-type formula for $\mathscr{H}_2$ when $\mathbb{T}=(\fc,\fa)$]\label{cor:H2}
Assume Hypothesis~\ref{hyp:standing} and that $\gc(n-k,m+k)=1$ and $\mathbb{T}=(\fc,\fa)$. The following statements hold.
\begin{itemize}
\item[(a)] If $\rho_2\leq\fc$, that is, $(n-k)|A|\fc^{n-m}\geq(m+k)|B|$, then for all $r\in(\fc,\fa]$ it follows that
\[
(\#\mathscr{H}_2)_r=k+\CardZ((P_2-\Omega_2(r),P_2+\Omega_2(r))).
\]
Moreover, the total number of roots of~\eqref{eq:H2} is equal to $n$.
\item[(b)] If $\rho_2>\fc$, that is, $(n-k)|A|\fc^{n-m}<(m+k)|B|$, then $\rho_2\in(\fc,\fa)$, and for all $r\in(\fc,\rho_2]$ it follows that
\[
(\#\mathscr{H}_2)_r=k+\CardZ((P_2-|\Omega_2(r)|,P_2+|\Omega_2(r)|)),
\]
while for all $r\in(\rho_2,\fa]$ it follows that
\[
\begin{split}
(\#\mathscr{H}_2)_r&=(\#\mathscr{H}_2)_{\rho_2}+\mathbbm{1}_{\{P_2+\Omega_2(\rho_2) \textrm{ is an integer}\}}+\mathbbm{1}_{\{P_2-\Omega_2(\rho_2) \textrm{ is an integer}\}}\\
&\quad+\CardZ((P_2+\Omega_2(\rho_2),P_2+\Omega_2(r)))+\CardZ((P_2-\Omega_2(r),P_2-\Omega_2(\rho_2))).
\end{split}
\]
Moreover, the total number of roots of~\eqref{eq:H2} is equal to
\begin{equation}\label{eq:totalH2dip}
\begin{split}
&n+2\,\CardZ((P_2-|\Omega_2(\rho_2)|,P_2+|\Omega_2(\rho_2)|))\\
&\quad+\mathbbm{1}_{\{P_2+\Omega_2(\rho_2) \textrm{ is an integer}\}}+\mathbbm{1}_{\{P_2-\Omega_2(\rho_2) \textrm{ is an integer}\}}.
\end{split}
\end{equation}
\end{itemize}
\end{corollary}
The proof of Corollary~\ref{cor:H2} is given in Subsection~\ref{sec:prcorH2}.

\begin{corollary}[Bohl-type formula for $\mathscr{H}_2$ when $\mathbb{T}\neq(\fc,\fa)$]\label{cor:H2gap}
Assume Hypothesis~\ref{hyp:standing} and that $\gc(n-k,m+k)=1$ and that $\mathbb{T}$ has shape (ii) or shape (iii). In shape (ii) we write $\fb_1=\fb_2=\fb$. The following statements hold.
\begin{itemize}
\item[(a)] For all $r\in(\fc,\fb_1]$ it follows that
\[
(\#\mathscr{H}_2)_r=k+\CardZ((P_2-|\Omega_2(r)|,P_2+|\Omega_2(r)|)).
\]
\item[(b)] In shape (iii), for all $r\in(\fb_1,\fb_2]$ it follows that $(\#\mathscr{H}_2)_r=2k+m$.
\item[(c)] For all $r\in(\fb_2,\fa]$ it follows that
\[
\begin{split}
(\#\mathscr{H}_2)_r&=2k+m+(D(r)-1)\,\mathbbm{1}_{\{P_2+\frac{m+k}{2} \textrm{ is an integer}\}}\\
&\quad+\CardZ\left(\left(P_2-\tfrac{m+k}{2},P_2+\Omega_2(r)\right)\right)+\CardZ\left(\left(P_2-\Omega_2(r),P_2+\tfrac{m+k}{2}\right)\right),
\end{split}
\]
where $D(r)=1$ in shape (ii) and $D(r)=2$ in shape (iii).
\item[(d)] The total number of roots of~\eqref{eq:H2} is equal to $n+2m+2k$ in shape (iii), and to
\[
n+2m+2k-\mathbbm{1}_{\{P_2+\frac{m+k}{2} \textrm{ is an integer}\}}
\]
in shape (ii).
\end{itemize}
\end{corollary}
The proof of Corollary~\ref{cor:H2gap} is given in Subsection~\ref{sec:prH2gap}.
For $A=1$ and fixed $B\ne0$, Corollary~\ref{cor:H2gap}~(b) and~(d) and Proposition~\ref{prop:gcd} give the numbers of roots in the two groups associated with the limiting scales in Theorem~5~(ii) of~\cite{Geleta2026}. As $|C|\to 0^+$, exactly $m+k$ non-zero roots tend to $0$ and the moduli of the other $n+m$ tend to $|B|^{\frac{1}{n-m}}$.
Indeed, for sufficiently small $|C|>0$ we have $\mathscr{B}(r_0)>0$. As $|C|\to0^+$, the two positive solutions of
\[
r^{m-k}(|B|-r^{n-m})=|C|
\]
tend to $0$ and $r_1$, respectively, by strict monotonicity on either side of $r_0$. Likewise, $\fa\to r_1$ by~\eqref{eq:defABC}. Thus the $m+k$ non-zero roots in the inner group have moduli at most $\fb_1$, and the remaining $n+m$ have moduli in $[\fb_2,\fa]$. Both assertions about the moduli are uniform in the argument $\gamma$ of $C$.

\begin{corollary}[Minimum and maximum of the total number of roots of $\mathscr{H}_2$]\label{cor:totalH2}
Assume Hypothesis~\ref{hyp:standing}. Then the total number of roots of~\eqref{eq:H2} is at least $n$ and at most $n+2m+2k$. For each fixed triple $n>m>k\geq1$ and fixed $A,C\ne0$, both bounds are attained as $|B|$ varies in $(0,\infty)$, independently of the argument $\beta$ of $B$. Moreover,
\begin{equation}\label{eq:wilmH2}
\begin{split}
m(m-1)+3n-2-(n+2m+2k)&=(m-1)(m-2)+2(n-m-1)+2(m-1-k)\\
&\geq 0,
\end{split}
\end{equation}
and the equality in~\eqref{eq:wilmH2} holds if and only if $n=3$, $m=2$ and $k=1$.
\end{corollary}
Corollary~\ref{cor:totalH2} does not require any assumption on $\gc(n-k,m+k)$. The proof of Corollary~\ref{cor:totalH2} is given in Subsection~\ref{sec:prtotalH2}.

With the same coefficients and exponents, the harmonic trinomials~\eqref{eq:H11} and~\eqref{eq:H2} can have different total numbers of roots. They have $n+2k$ and $n$ roots, respectively, when $\Omega_1$ and $\Omega_2$ are increasing on $\mathbb{T}=(\fc,\fa)$, see Theorem~\ref{th:H1} and Corollary~\ref{cor:H2}~(a), and they have $n+2k$ and $n+2m+2k$ roots, respectively, in shape (iii) with $f_1(\fb_2)\geq 0$, see Theorem~\ref{th:H1nueva1} and Corollary~\ref{cor:H2gap}~(d).

Table~\ref{tb:exH2} illustrates the results of Subsection~\ref{sub:H2}. As in Table~\ref{tb:exH1}, we have $(n,m,k)=(3,2,1)$ and $|A|=1$, and the shape of $\mathbb{T}$ is determined in the same way. Then $\gc(n-k,m+k)=1$ and the function $f_2$ given in Lemma~\ref{lem:deriH2} is
\[
f_2(r)=6r^4-|B|^2r^2-2|C|^2.
\]
By Lemma~\ref{lem:deriH2}, we have $\rho_2\leq\fc$ if and only if $f_2(\fc)\geq0$. For $B=1$ and $C=15/4$ we have $\rho_2=\fc=3/2$.

\begin{table}[ht!]
\centering
\footnotesize
\renewcommand{\arraystretch}{1.12}
\setlength{\tabcolsep}{5pt}
\captionsetup{font=small,skip=5pt}
\begin{tabular}{@{}lccccc@{}}
\toprule
Corollary & \ref{cor:H2} (a) & \ref{cor:H2} (b) & \ref{cor:H2} (b) & \ref{cor:H2gap} & \ref{cor:H2gap}\\
\midrule
$B$ & $1$ & $1$ & $1$ & $2$ & $3$\\
$C$ & $6$ & $1$ & $-1$ & $1$ & $1$\\
Shape of $\mathbb{T}$ & (i) & (i) & (i) & (ii) & (iii)\\
$f_2(\fc)$ & $20.0000$ & $-1.5066$ & $-1.5066$ & $-2.5097$ & $-2.7746$\\
\midrule
$P_2$ & $-2.5$ & $-2.5$ & $-5$ & $-2.5$ & $-2.5$\\
$P_2+(m+k)/2$ & $-1$ & $-1$ & $-3.5$ & $-1$ & $-1$\\
$P_2+(n-k)/2$ & $-1.5$ & $-1.5$ & $-4$ & $-1.5$ & $-1.5$\\
$N_2(\fa)$ & $2$ & $2$ & $2$ & $6$ & $6$\\
$D(\fa)$ & $0$ & $0$ & $0$ & $1$ & $2$\\
\midrule
\multicolumn{6}{@{}l}{Radii}\\
\quad $\fc$ & $2.0000$ & $0.6180$ & $0.6180$ & $0.4142$ & $0.3028$\\
\quad $\fb_1$ & -- & -- & -- & $1.0000$ & $0.3820$\\
\quad $\fb_2$ & -- & -- & -- & $1.0000$ & $2.6180$\\
\quad $\rho_2$ & $1.8837$ & $0.8165$ & $0.8165$ & $1.0000$ & $1.3025$\\
\quad $\fa$ & $3.0000$ & $1.6180$ & $1.6180$ & $2.4142$ & $3.3028$\\
\midrule
\multicolumn{6}{@{}l}{Number of roots $(\#\mathscr{H}_2)_r$}\\
\quad $r=\fb_1$ & -- & -- & -- & $3$ (a) & $3$ (a)\\
\quad $r=\fb_2$ & -- & -- & -- & $3$ (a) & $4$ (b)\\
\quad $r=\rho_2$ & -- & $1$ (b) & $2$ (b) & -- & --\\
\quad $r=\fa$ & $3$ (a) & $3$ (b) & $4$ (b) & $8$ (c) & $9$ (c)\\
\midrule
Total number of roots & $3$ (a) & $3$ (b) & $5$ (b) & $8$ (d) & $9$ (d)\\
Total in terms of $n$, $m$, $k$ & $n$ & $n$ & $n+2$ & $n+2m+2k-1$ & $n+2m+2k$\\
Corollary~\ref{cor:totalH2} & minimum & minimum & -- & -- & maximum\\
\bottomrule
\end{tabular}
\caption{Examples for the results of Subsection~\ref{sub:H2}. Each column is the harmonic trinomial $\z^3+B\overline{\z}^2+C\z$ with the given $B$ and $C$. The letters (a), (b), (c) and (d) after the numbers of roots are the items of the corollary in the first row. The values of $P_2$, $N_2(\fa)$ and $D(\fa)$ illustrate Theorem~\ref{th:H2}. In shape (ii) we write $\fb_1=\fb_2=\fb$. A dash means that the entry does not occur in the corollary. The decimal numbers are rounded to four decimals, and the root $\z=0$ is counted $k=1$ times.}
\label{tb:exH2}
\end{table}

\subsection{Conjugation in the upper degree term}\label{sub:H3}
Let $\mathscr{H}_3$ be the harmonic trinomial given in~\eqref{eq:H3}, and assume that $\gc(n+k,m-k)=1$, see Proposition~\ref{prop:gcd} for the general case. The pivot terms $P_3$ and $\Omega_3$ are given in~\eqref{eq:defP3} and~\eqref{eq:defomega3} of Subsection~\ref{sec:pivH3}. We extend $\Omega_3$ continuously to $\overline{\mathbb{T}}$ by
\begin{equation}\label{eq:omega3ext}
\Omega_3(\fc):=0,\qquad \Omega_3(\fa):=\frac{n+k}{2}\qquad\textrm{ and }\qquad \Omega_3(s):=-\frac{m-k}{2}\quad\textrm{ for }\quad s\in\{\fb,\fb_1,\fb_2\}.
\end{equation}
Let $f_3$ and $r_{3,*}$ be given in Lemma~\ref{lem:deriH3} and Lemma~\ref{lem:f3sign}. When $f_3(r_{3,*})<0$, let $\sigma_0<\sigma_1$ be the positive roots of $f_3$ given in Lemma~\ref{lem:f3sign}. By Lemma~\ref{lem:deriH3} and Lemma~\ref{lem:f3sign}, the function $\Omega_3$ is strictly monotone on every interval contained in $\mathbb{T}$ when $f_3(r_{3,*})\geq 0$, and on every interval contained in $\mathbb{T}\setminus\{\sigma_0,\sigma_1\}$ when $f_3(r_{3,*})<0$.

\begin{theorem}[Counting formula for $\mathscr{H}_3$ for every shape of $\mathbb{T}$]\label{th:H3}
Assume Hypothesis~\ref{hyp:standing} and that $\gc(n+k,m-k)=1$. For $r\in(\fc,\fa]$ define
\[
N_3(r):=\#\left\{(s,\varepsilon)\in\big((\fc,r)\cap\mathbb{T}\big)\times\{-1,1\}:\ P_3+\varepsilon\,\Omega_3(s) \textrm{ is an integer}\right\}.
\]
Then $N_3(r)$ is finite and
\begin{equation}\label{eq:countH3}
(\#\mathscr{H}_3)_r=k+\mathbbm{1}_{\{P_3 \textrm{ is an integer}\}}+N_3(r)+D(r)\,\mathbbm{1}_{\{P_3+\frac{m-k}{2} \textrm{ is an integer}\}}
\end{equation}
for all $r\in(\fc,\fa]$, while for all $r\in(\fa,\infty)$ it follows that
\[
(\#\mathscr{H}_3)_r=(\#\mathscr{H}_3)_{\fa}+\mathbbm{1}_{\{P_3+\frac{n+k}{2} \textrm{ is an integer}\}}.
\]
\end{theorem}
The proof of Theorem~\ref{th:H3} is given in Subsection~\ref{sec:prH3}. The number $N_3(r)$ is computed with Lemma~\ref{lem:piece} on each interval of strict monotonicity of $\Omega_3$, counting separately the pairs $(s,\varepsilon)$ in which $s$ is a root of $f_3$, in the same way as $N_1(r)$ in Theorem~\ref{th:H1dip} and $N_2(r)$ in Corollary~\ref{cor:H2} and Corollary~\ref{cor:H2gap}.

\begin{corollary}[Bohl-type formula for $\mathscr{H}_3$ when $\mathbb{T}=(\fc,\fa)$ and $f_3(r)\geq 0$ for all $r\in\mathbb{T}$]\label{cor:H3}
Assume Hypothesis~\ref{hyp:standing} and that $\gc(n+k,m-k)=1$, $\mathbb{T}=(\fc,\fa)$ and $f_3(r)\geq 0$ for all $r\in\mathbb{T}$. Then for all $r\in(\fc,\fa]$ it follows that
\[
(\#\mathscr{H}_3)_r=k+\CardZ((P_3-\Omega_3(r),P_3+\Omega_3(r))).
\]
Moreover, the total number of roots of~\eqref{eq:H3} is equal to $n+2k$. The assumption $f_3(r)\geq 0$ for all $r\in\mathbb{T}$ holds in particular when $f_3(r_{3,*})\geq 0$.
\end{corollary}
The proof of Corollary~\ref{cor:H3} is given in Subsection~\ref{sec:prcorH3}.
The total number of roots of~\eqref{eq:H3} for every shape of $\mathbb{T}$ is given in Lemma~\ref{lem:totalH3}.

\begin{proposition}[The general greatest common divisors]\label{prop:gcd}
Assume Hypothesis~\ref{hyp:standing}. For each $j\in\{1,2,3\}$ let $d$ be given in the row $j$ of the following table. Then the results in this row hold without the assumption $d=1$ after the modifications (i)--(iii).
\begin{center}
\normalfont\small
\begin{tabular}{@{}clll@{}}
\toprule
$j$ & \multicolumn{1}{c}{$d$} & \multicolumn{1}{c}{Results} & \multicolumn{1}{c}{Numbers not modified}\\
\midrule
$1$ & $\gc(n+k,m+k)$ & Theorems~\ref{th:H1general}, \ref{th:H1}, \ref{th:H1nueva}, \ref{th:H1nueva1}, \ref{th:H1dip}, \ref{th:BohlH1neg}, Corollary~\ref{cor:totalH1} & $2k+m$, $n+2k$\\
$2$ & $\gc(n-k,m+k)$ & Theorem~\ref{th:H2}, Corollaries~\ref{cor:H2}, \ref{cor:H2gap} & $n$, $2k+m$, $n+2m+2k$\\
$3$ & $\gc(n+k,m-k)$ & Theorem~\ref{th:H3}, Corollary~\ref{cor:H3}, Lemma~\ref{lem:totalH3} & $n+2k$, $n+2m$\\
\bottomrule
\end{tabular}
\end{center}
\begin{itemize}
\setlength{\itemsep}{0pt}\setlength{\parskip}{0pt}
\item[(i)] For all $x,y\in\mathbb{R}$ we replace
\[
\begin{aligned}
\textrm{``}P_j+x\textrm{ is an integer''}&\quad\textrm{ by }\quad\textrm{``}(P_j+x)/d\textrm{ is an integer''},\\
\CardZ((x,y))&\quad\textrm{ by }\quad\CardZ((x/d,y/d)).
\end{aligned}
\]
\item[(ii)] Each indicator and each integer count is multiplied by $d$ exactly once. In particular, $N_j(r)$ becomes $d$ times the number of pairs satisfying the scaled condition.
\item[(iii)] The origin still contributes $k$, and $D(r)$ and the numbers in the last column are not modified. For $j=1$ the number $2k+m-1$ becomes $2k+m-d$.
\end{itemize}
\end{proposition}

The proof of Proposition~\ref{prop:gcd} is given in Subsection~\ref{sec:prgcd}.
For instance, under the assumptions of Theorem~\ref{th:H1} without $\gc(n+k,m+k)=1$, Proposition~\ref{prop:gcd} with $d=\gc(n+k,m+k)$ gives
\[
(\#\mathscr{H}_1)_r=k+d\,\CardZ\left(\left(\tfrac{P_1-\Omega_1(r)}{d},\tfrac{P_1+\Omega_1(r)}{d}\right)\right)
\]
for all $r\in(\fc,\fa]$, and the total number of roots of~\eqref{eq:H11} is equal to $n+2k$.

Table~\ref{tb:exH3} illustrates the results of Subsection~\ref{sub:H3}, and Table~\ref{tb:exgcd} gives examples for Proposition~\ref{prop:gcd}. In Table~\ref{tb:exH3} we have $(n,m,k)=(3,2,1)$ and $|A|=1$, and the shape of $\mathbb{T}$ is determined as in Table~\ref{tb:exH1}. Then $\gc(n+k,m-k)=1$ and the function $f_3$ given in Lemma~\ref{lem:deriH3} is $f_3(r)=7r^4-2|B|^2r^2+|C|^2$.
For $B=1$ and $C=5/16$ we have $\fc=1/4=\sigma_0$, since $f_3(1/4)=0$ and $f_3$ is strictly decreasing on $[0,1/\sqrt{7}]$.

\begin{table}[ht!]
\centering
\footnotesize
\renewcommand{\arraystretch}{1.12}
\setlength{\tabcolsep}{5pt}
\captionsetup{font=small,skip=5pt}
\begin{tabular}{@{}lcccc@{}}
\toprule
Total number of roots given in & Corollary~\ref{cor:H3} & Lemma~\ref{lem:totalH3} (b) & Lemma~\ref{lem:totalH3} (c) & Lemma~\ref{lem:totalH3} (c)\\
\midrule
$B$ & $1$ & $1$ & $2$ & $3$\\
$C$ & $1$ & $-0.35$ & $1$ & $1$\\
Shape of $\mathbb{T}$ & (i) & (i) & (ii) & (iii)\\
$f_3(r)<0$ for some $r\in\mathbb T$ & no & yes & yes & yes\\
\midrule
$P_3$ & $-2.5$ & $-5$ & $-2.5$ & $-2.5$\\
$P_3+(m-k)/2$ & $-2$ & $-4.5$ & $-2$ & $-2$\\
$P_3+(n+k)/2$ & $-0.5$ & $-3$ & $-0.5$ & $-0.5$\\
$N_3(\fa)$ & $4$ & $6$ & $4$ & $4$\\
$D(\fa)$ & $0$ & $0$ & $1$ & $2$\\
\midrule
\multicolumn{5}{@{}l}{Radii}\\
\quad $\fc$ & $0.6180$ & $0.2746$ & $0.4142$ & $0.3028$\\
\quad $\fb_1$ & -- & -- & $1.0000$ & $0.3820$\\
\quad $\fb_2$ & -- & -- & $1.0000$ & $2.6180$\\
\quad $\sigma_0$ & -- & $0.2982$ & $0.3780$ & $0.2383$\\
\quad $\sigma_1$ & -- & $0.4436$ & $1.0000$ & $1.5858$\\
\quad $\fa$ & $1.6180$ & $1.2746$ & $2.4142$ & $3.3028$\\
\midrule
\multicolumn{5}{@{}l}{Number of roots $(\#\mathscr{H}_3)_r$}\\
\quad $r=\fb_1$ & -- & -- & $1$ & $1$\\
\quad $r=\fb_2$ & -- & -- & $1$ & $2$\\
\quad $r=\sigma_0$ & -- & $2$ & -- & --\\
\quad $r=\sigma_1$ & -- & $4$ & -- & --\\
\quad $r=\fa$ & $5$ & $8$ & $6$ & $7$\\
\midrule
Total number of roots & $5$ & $9$ & $6$ & $7$\\
Total in terms of $n$, $m$, $k$ & $n+2k$ & $n+2k+4$ & $n+2m-1$ & $n+2m$\\
\bottomrule
\end{tabular}
\caption{Examples for the results of Subsection~\ref{sub:H3}. Each column is the harmonic trinomial $\overline{\z}^3+B\z^2+C\z$ with the given $B$ and $C$. The numbers of roots $(\#\mathscr{H}_3)_r$ are those of Theorem~\ref{th:H3}. In shape (ii) we write $\fb_1=\fb_2=\fb$. A dash in the rows of the radii means that the radius does not exist, and a dash in the rows of the numbers of roots means that the radius does not exist or that $\Omega_3$ does not change its monotonicity at it within $\mathbb{T}$. The radii are rounded to four decimals, and the root $\z=0$ is counted $k=1$ times.}
\label{tb:exH3}
\end{table}

\begin{table}[ht!]
\centering
\footnotesize
\renewcommand{\arraystretch}{1.12}
\setlength{\tabcolsep}{5pt}
\captionsetup{font=small,skip=5pt}
\begin{tabular}{@{}lccc@{}}
\toprule
& $\mathscr{H}_1$ in~\eqref{eq:H11} & $\mathscr{H}_2$ in~\eqref{eq:H2} & $\mathscr{H}_3$ in~\eqref{eq:H3}\\
\midrule
Trinomial & $\z^5+\z^3+\overline{\z}$ & $\z^5+\overline{\z}^3+\z$ & $\overline{\z}^5+\z^3+\z$\\
$d$ & $\gc(6,4)=2$ & $\gc(4,4)=4$ & $\gc(6,2)=2$\\
$P_j$ & $1$ & $-4$ & $-4$\\
$(\#\mathscr{H}_j)_{\fa}$ & $5$ & $13$ & $7$\\
Total number of roots & $7$ & $13$ & $7$\\
Total in terms of $n$, $k$, $d$ & $n+2k$ & $n+2d$ & $n+2k$\\
\bottomrule
\end{tabular}
\caption{Examples for Proposition~\ref{prop:gcd} with $(n,m,k)=(5,3,1)$. In the three cases $\mathbb{T}$ has shape (i), $d$ is larger than one, and the root $\z=0$ is counted $k=1$ times.}
\label{tb:exgcd}
\end{table}

For $\mathscr{H}_1$, if $s\in\mathbb{T}$, $\varepsilon\in\{-1,1\}$, $\gc(n+k,m+k)=1$ and $P_1+\varepsilon\Omega_1(s)$ is an integer, the root is explicit. The root of modulus $s$ and type $\varepsilon$, see Proposition~\ref{prop:unoH1}, is $s e^{\ii\phi}$ with
\[
\phi=\lambda\big(\pi-\varepsilon w_2(s)-(\alpha-\gamma)\big)+\mu\big(\pi+\varepsilon w_1(s)-(\beta-\gamma)\big),
\]
where $\lambda,\mu\in\mathbb{Z}$ satisfy $\lambda(n+k)+\mu(m+k)=1$, see~\eqref{eq:system1} and the proof of Lemma~\ref{lem:congr}~(a).

\subsection{Upper bounds, exact maxima and the bound of Wilmshurst's conjecture}\label{sub:wilmshurst}
In Subsection~\ref{sub:wilmshurst} no assumption on the greatest common divisors is made. We recall that the root $\z=0$ is counted $k$ times, see Remark~\ref{rem:origin}, so that every upper bound for the total number of roots is also an upper bound for the number of distinct roots.

\begin{theorem}[Upper bounds for the total number of roots of $\mathscr{H}_1$, $\mathscr{H}_2$ and $\mathscr{H}_3$]\label{th:wilmshurst}
Assume Hypothesis~\ref{hyp:standing}. Then the following statements hold.
\begin{itemize}
\item[(a)] Let $d:=\gc(n+k,m+k)$ and
\begin{equation}\label{eq:kappa1}
\begin{gathered}
\vartheta_1:=\arcsin\left(\frac{k(n-m)}{nm-k^2}\right),\qquad a_1:=\frac{m-k}{n-k},\\
\kappa_1:=\frac{1}{2\pi}\left((m+k)\vartheta_1-(n-m)
\arctan\left(\frac{a_1\sin(\vartheta_1)}{1-a_1\cos(\vartheta_1)}\right)\right).
\end{gathered}
\end{equation}
Then $0<\kappa_1<\frac{k}{2}$, and the total number of roots of~\eqref{eq:H11} is at most
\begin{equation}\label{eq:wilmH1}
n+2k+2d\left\lceil\frac{2\kappa_1}{d}\right\rceil\leq 3n+2k-4\leq k(k-1)+3n-2.
\end{equation}
\item[(b)] The total number of roots of~\eqref{eq:H2} is at most
\[
n+2m+2k\leq m(m-1)+3n-2.
\]
\item[(c)] Let $d:=\gc(n+k,m-k)$ and
\begin{equation}\label{eq:kappa3}
\kappa_3:=\frac{k}{\pi}\arcsin\left(\frac{m-k}{n-k}\right).
\end{equation}
Then the total number of roots of~\eqref{eq:H3} is at most
\begin{equation}\label{eq:wilmH3}
n+2m+2d\left\lceil\frac{2\kappa_3}{d}\right\rceil\leq n+4m-2\leq m(m-1)+3n-2.
\end{equation}
\end{itemize}
In particular, the total number of roots of each of the harmonic trinomials~\eqref{eq:H11},~\eqref{eq:H2} and~\eqref{eq:H3} does not exceed the bound of Wilmshurst's conjecture, which is $k(k-1)+3n-2$ for~\eqref{eq:H11} and $m(m-1)+3n-2$ for~\eqref{eq:H2} and~\eqref{eq:H3}.
\end{theorem}
In Wilmshurst's conjecture for $h+\overline{g}$, the degree of $g$ is equal to $k$ for~\eqref{eq:H11} and to $m$ for~\eqref{eq:H2} and for the complex conjugate of~\eqref{eq:H3}.
The proof of Theorem~\ref{th:wilmshurst} is given in Section~\ref{sec:wilmshurst}.

\begin{corollary}[Sharp uniform bound]\label{cor:uniform}
For every integer $n\geq3$, the maximum total number of roots of~\eqref{eq:H11}, \eqref{eq:H2} and~\eqref{eq:H3} taken over the three families, all integers $n>m>k\geq1$ with $n$ fixed and all $A,B,C\in\mathbb C\setminus\{0\}$, with the origin counted $k$ times and each non-zero root counted once, is $5n-6$.
\end{corollary}
The proof of Corollary~\ref{cor:uniform} is given in Subsection~\ref{sec:pruniform}.

The harmonic trinomial $\z^n+3\overline{\z}^{\,n-1}+\z^{n-2}$, which attains the maximum in Corollary~\ref{cor:uniform}, has $5n-6-(n-3)=4n-3$ distinct roots.

\begin{theorem}[Exact maxima for $\mathscr{H}_1$ and $\mathscr{H}_3$]\label{th:maxima}
Assume Hypothesis~\ref{hyp:standing}. Then the following statements hold.
\begin{itemize}
\item[(a)] Let $d:=\gc(n+k,m+k)$. For all non-zero complex numbers $A$ and $C$ there exists a non-zero complex number $B$ such that~\eqref{eq:H11} has at least $n+2k+2d$ roots. In particular, if $2\kappa_1\leq d$, where $\kappa_1$ is given in~\eqref{eq:kappa1}, then the maximum of the total number of roots of~\eqref{eq:H11} over all non-zero complex numbers $A$, $B$ and $C$ is equal to
\[
n+2k+2\,\gc(n+k,m+k).
\]
The condition $2\kappa_1\leq d$ holds when $d\geq k$, and in particular when $k=1$.
\item[(b)] Let
\begin{equation}\label{eq:tau3}
\tau_3:=(m-k)\sqrt{\frac{k}{(n-m)(n^2-mk)}}+\sqrt{\frac{k(n-k)}{m(n-m)}}.
\end{equation}
If $\tau_3\leq 1$, then the maximum of the total number of roots of~\eqref{eq:H3} over all non-zero complex numbers $A$, $B$ and $C$ is equal to $n+2m$, and it is attained whenever $\mathbb{T}$ has shape (iii).
\end{itemize}
\end{theorem}
The proof of Theorem~\ref{th:maxima} is given in Subsection~\ref{sec:prmaxima}. When $\tau_3\leq 1$, the first number in~\eqref{eq:wilmH3} is not attained, since it is larger than $n+2m$. The condition $\tau_3\leq 1$ holds for $m=2$, $k=1$ and all $n\geq 5$, since for these exponents
\[
\tau_3=\frac{1}{\sqrt{(n-2)(n^2-2)}}+\sqrt{\frac{n-1}{2(n-2)}}
\]
is decreasing in $n$ and less than $0.94$ for $n=5$. It does not hold for $(n,m,k)=(3,2,1)$ and $(n,m,k)=(4,2,1)$.

For the $120$ triples with $n\leq10$, the condition $2\kappa_1\leq d$ in Theorem~\ref{th:maxima}~(a) holds for $105$ triples, including $(7,4,3)$. When $2\kappa_1>d$, the first number in~\eqref{eq:wilmH1} can also be attained. For $(n,m,k)=(9,5,4)$ we have $d=1$ and $2\kappa_1\approx1.5066$, so that this number is equal to $21$. It is attained by $\z^9+4\z^5+3\overline{\z}^{\,4}$. Indeed, $\mathscr{B}(r)=-r^5+4r-3$ is positive at $9/10$ and vanishes at $\fb_2=1$, $f_1(1)=-23$, $P_1=2$ and $\Omega_1(s_1)\leq\Omega_1(6/5)\approx3.9878$, so that $\Omega_1(s_1)<4<\frac{m+k}{2}$. Hence each of the two open intervals in Corollary~\ref{cor:totalH1}~(d) contains an integer, which gives at least $17+4$ roots.

\paragraph{Two exact counts.}
For $(n,m,k)=(7,4,3)$, we have $d=\gc(10,7)=1$ in~\eqref{eq:wilmH1} and $\vartheta_1=\arcsin(9/19)<1/2$, since $\sin(1/2)\geq1/2-1/48>9/19$. Moreover,
\[
\frac{a_1\sin(\vartheta_1)}{1-a_1\cos(\vartheta_1)}
=\frac{9}{76-2\sqrt{70}}>\frac{3}{20}>\tan(1/8),
\]
where the last inequality follows from $\sin(1/8)<1/8$ and $\cos(1/8)>1-1/128$. Thus $2\pi\kappa_1<7/2-3/8=25/8<\pi$. Theorem~\ref{th:maxima}~(a) gives the maximum $15$. It is attained by
\[
\mathscr H_1(\z)=\z^7+2\z^4+\overline{\z}^{\,3}.
\]
Indeed, $\mathscr B(r)=-r^4+2r-1$ is positive at $3/4$ and vanishes at $\fb_2=1$. Since $f_1(1)=-8$ and $P_1=3/2$, the two contributions at $P_1+7/2=5$ in Corollary~\ref{cor:totalH1}~(d) give at least $13+2$ roots.

For $(n,m,k)=(4,3,2)$, we have $d=\gc(6,1)=1$ in~\eqref{eq:wilmH3} and $\kappa_3=1/3$, so the upper bound is $12$. We consider
\[
\mathscr H_3(\z)=-\overline{\z}^{\,4}+\z^3+\tfrac15\z^2.
\]
Here $\mathscr B(1/2)>0$, $P_3=-3$ and $\fc=(3/\sqrt5-1)/2>1/6$. Hence $\fc<\sigma_0$ by Lemma~\ref{lem:totalH3}~(c). By Lemma~\ref{lem:windowH3} and Lemma~\ref{lem:totalH3}~(c), $0<\Omega_3(\sigma_0)<1/3$. Thus the interval in~\eqref{eq:totalH3c2} contains just $-3$ and neither endpoint is an integer. The numbers~\eqref{eq:totalH3c1} and~\eqref{eq:totalH3c2} give $10+2=12$ roots, attaining the bound.

\begin{remark}[The bound of Wilmshurst's conjecture is attained]\label{rem:sharp}
For $n=3$, $m=2$ and $k=1$ the bound of Wilmshurst's conjecture is equal to $7$ for~\eqref{eq:H11} and to $9=n^2$ for~\eqref{eq:H2} and~\eqref{eq:H3}, and it is attained by harmonic trinomials of the three forms.
\begin{itemize}
\item[(1)] The harmonic trinomial $\z^3+\z^2+\frac{6}{25}\overline{\z}$ has exactly $7$ roots. Indeed, $\fc=\frac{1}{5}$, $\fb_1=\frac{2}{5}$, $\fb_2=\frac{3}{5}$ and $\fa=\frac{6}{5}$, so that $\mathbb{T}$ has shape (iii). In addition,
\[
(n+k)|A|\fb_2^{n-m}=\tfrac{12}{5}<3=(m+k)|B|,\qquad P_1=\tfrac{1}{2}\qquad\textrm{ and }\qquad P_1+\tfrac{m+k}{2}=2.
\]
For the root $s_1$ of $f_1$ given in Theorem~\ref{th:BohlH1neg}, Lemma~\ref{lem:windowH1} and $\kappa_1<\frac{k}{2}=\frac{1}{2}$ yield $1<\Omega_1(s_1)<\frac{3}{2}$. Hence neither of the numbers $P_1\pm\Omega_1(s_1)$ is an integer and the open intervals $(P_1+\Omega_1(s_1),2)$ and $(-1,P_1-\Omega_1(s_1))$ contain no integer, and Corollary~\ref{cor:totalH1}~(d) gives $n+2k+2=7$ roots. Three of them are the real numbers $0$, $-\frac{2}{5}$ and $-\frac{3}{5}$.
\item[(2)] The harmonic trinomial $\z^3+\overline{\z}^2+\frac{6}{25}\z$ has exactly $9$ roots by Corollary~\ref{cor:H2gap}~(d), since its triangle domain is the set $\mathbb{T}$ of item~(1).
\item[(3)] The harmonic trinomial $\overline{\z}^3+\z^2-\frac{7}{20}\z$ has exactly $9$ roots. Indeed, $\mathbb{T}=(\fc,\fa)$ with $\fc\approx 0.2746$ and $\fa\approx 1.2746$, $P_3=-5$, $\sigma_0\approx 0.2982$, $\sigma_1\approx 0.4436$,
\[
\Omega_3(\sigma_0)\approx 0.0088\qquad\textrm{ and }\qquad\Omega_3(\sigma_1)\approx -0.0096.
\]
To check the signs, we use $\sigma_0^2=(20-\sqrt{57})/140$ and $\sigma_1^2=(20+\sqrt{57})/140$. The Law of Cosines and $7.5498<\sqrt{57}<7.5499$ give, for $i=0,1$, $\cos(w_1(\sigma_i))>9/10$ and, by the double-angle formula,
\[
\begin{aligned}
\cos(4w_1(\sigma_0))&< 0.63 < 0.66 < \cos(w_2(\sigma_0)),\\
\cos(4w_1(\sigma_1))&> -0.21 > -0.25 > \cos(w_2(\sigma_1)).
\end{aligned}
\]
Since $0<4w_1(\sigma_i)<\pi$, we obtain $\Omega_3(\sigma_0)>0>\Omega_3(\sigma_1)$.
Hence the integer $-5$ belongs to both open intervals in~\eqref{eq:totalH3b2}, and Lemma~\ref{lem:totalH3}~(b) gives $n+2k+4=9$ roots. This number is also obtained as follows. The real roots are $0$ and $\frac{1}{2}(-1\pm\sqrt{12/5})$. A number $x+\ii y$ with $x\in\mathbb{R}$ and $y\in\mathbb{R}\setminus\{0\}$ is a root if and only if
\[
y^2=3x^2-2x+\tfrac{7}{20}\qquad\textrm{ and }\qquad 160x^3-80x^2-12x+7=0.
\]
This cubic polynomial has three real roots, since its discriminant, which is equal to $1848320$, is positive. Since $3x^2-2x+\frac{7}{20}>0$ for all $x\in\mathbb{R}$, we obtain six non-real roots.
\end{itemize}
For $k=1$ the maximum in Theorem~\ref{th:maxima}~(a) is equal to $n+2+2\,\gc(n+1,m+1)$. For $k=1$ the bound $3n-2$ holds for every harmonic polynomial $h+\overline{g}$ such that $h$ has degree $n>1$ and $g$ has degree one~\cite{KhavinsonSwiatek}, and it is attained for every $n>1$~\cite{Geyer}. For instance, the harmonic trinomial $\z^5+\z^2+\frac{7}{16}\overline{\z}$ has exactly $13=3n-2$ roots. Indeed, $\mathbb{T}$ has shape (iii) with $\fb_1=\frac{1}{2}$ and $\fb_2\approx 0.7442$ (the function $r-r^4-7/16$ changes sign between $7/10$ and $3/4$, so $7/10<\fb_2<3/4$), $\gc(n+k,m+k)=3$,
\[
(n+k)|A|\fb_2^{n-m}=6\fb_2^3<6(3/4)^3<3=(m+k)|B|\qquad\textrm{ and }\qquad P_1+\tfrac{m+k}{2}=3,
\]
and Corollary~\ref{cor:totalH1}~(d), modified as in Proposition~\ref{prop:gcd}, gives at least $n+2k+6=13$ roots, which is also the upper bound $3n-2$. See also Subsection~\ref{sub:numerics}.
\end{remark}

\subsection{Numerical values}\label{sub:numerics}
The numerical values in Section~\ref{sec:intro} are computed as follows. The radii $\fc$, $\fb_1$, $\fb_2$ and $\fa$ and the roots of $f_j$, $j\in\{1,2,3\}$, are computed by bisection, and the angles are computed by the Law of Cosines~\eqref{eq:cosines}, with the values~\eqref{eq:omegaext},~\eqref{eq:omega2ext} and~\eqref{eq:omega3ext} at the degenerate radii. It suffices to stop each bisection at a bracket shorter than $10^{-12}$ and to regard numbers within $10^{-9}$ of an integer as integers. The numbers of roots are given by Theorem~\ref{th:H1general}, Theorem~\ref{th:H2} and Theorem~\ref{th:H3}, with Proposition~\ref{prop:gcd} when the relevant greatest common divisor is larger than one, and they are compared with the roots computed in double precision by Newton's method for harmonic functions~\cite{SeteZur}.

The initial points $\z$ have $40$ moduli in geometric progression from $0.9\,\fc$ to $1.1\,\fa$ and, for each modulus, $120$ equally spaced arguments in $[0,2\pi)$ starting at $0$. We perform $500$ iterations with step length at most $0.2|\z|$, where $\z$ is the current point of the iteration, and we keep the points $\z$ with
\[
|\mathscr{H}_j(\z)|<10^{-11}(|A||\z|^n+|B||\z|^m+|C||\z|^k).
\]
Two points $\z$ and $\mathtt{w}$ with $|\z-\mathtt{w}|<10^{-4}\max\{|\z|,|\mathtt{w}|\}$ are identified, and the root $\z=0$ is added with weight $k$. With these settings, the numbers of roots agree in all the examples of Section~\ref{sec:intro}. For the first example of Remark~\ref{rem:total}, the root of modulus $\fb$ is singular, and Newton's method converges slowly to it. The comparison is a numerical check, and no proof depends on it.

\section{Proofs of the results for \texorpdfstring{$\mathscr{H}_1$}{H1}}\label{sec:proofsH1}
In Section~\ref{sec:proofsH1} we prove the results of Subsection~\ref{sub:H1} for the harmonic trinomial~\eqref{eq:H11}. We recall that the pivot terms $P_1$ and $\Omega_1$ are given in~\eqref{eq:defP1} and~\eqref{eq:defomega1}, and that $\Omega_1$ is extended continuously by~\eqref{eq:omegaext}.

The proofs have three steps. First, we compute the derivative of $\Omega_1$ and show that it has the sign of the function $f_1$, see Lemma~\ref{lem:deriH1}. Second, we count the integers attained by a strictly monotone function on an interval, see Lemma~\ref{lem:piece}. Third, we combine these two facts with the description of the roots of~\eqref{eq:H11} on each circle centered at the origin, which is given in Appendix~\ref{ap:H1}. This yields Theorem~\ref{th:H1general}, which holds for every shape of $\mathbb{T}$. The explicit formulas of Theorem~\ref{th:H1}, Theorem~\ref{th:H1nueva}, Theorem~\ref{th:H1nueva1}, Theorem~\ref{th:H1dip} and Theorem~\ref{th:BohlH1neg} are then obtained by counting on each interval of monotonicity of $\Omega_1$, and Corollary~\ref{cor:totalH1} follows from these formulas with $r=\fa$ and from~\eqref{eq:countouter}.

\subsection{Computations of the pivot terms for \texorpdfstring{$\mathscr{H}_1$}{H1}}\label{sec:pivH1}
The pivot term $\Omega_1$ is a linear combination of the angles $w_1$ and $w_2$. We therefore start with the derivatives of these angles, which are also used for~\eqref{eq:H2} and~\eqref{eq:H3}, and then we deduce the derivative of $\Omega_1$.

\begin{lemma}[Derivatives of the angles]\label{lem:angles}
Assume Hypothesis~\ref{hyp:standing}. For all $r\in\mathbb{T}$ it follows that
\[
\begin{split}
\tfrac{\ud}{\ud r}w_1(r)&=\frac{(2n-m-k)|A|^2r^{2(n-k)}+(k-m)|B|^2r^{2(m-k)}+(m-k)|C|^2}{4r\Delta(r)},\\
\tfrac{\ud}{\ud r}w_2(r)&=\frac{(k-n)|A|^2r^{2(n-k)}+(2m-n-k)|B|^2r^{2(m-k)}+(n-k)|C|^2}{4r\Delta(r)},
\end{split}
\]
where $\Delta(r)$ is the area defined in Subsection~\ref{sub:main}.
\end{lemma}

\begin{proof}
Let $r\in\mathbb{T}$. By the Law of Cosines
\begin{equation}\label{eq:cosines}
\begin{split}
\cos(w_1(r))&= \frac{|C|^2+|B|^2r^{2(m-k)}-|A|^2 r^{2(n-k)}}{2|B||C|r^{m-k}},\\
\cos(w_2(r))&= \frac{|C|^2+|A|^2r^{2(n-k)} -|B|^2 r^{2(m-k)}}{2|A||C|r^{n-k}}.
\end{split}
\end{equation}
Differentiating~\eqref{eq:cosines} with respect to $r$ we obtain
\[
-\sin(w_1(r))\tfrac{\ud}{\ud r}w_1(r)=\frac{(m-k)|B|^2r^{2(m-k)}-(m-k)|C|^2-(2n-m-k)|A|^2r^{2(n-k)}}{2r|B||C|r^{m-k}}
\]
and
\[
-\sin(w_2(r))\tfrac{\ud}{\ud r}w_2(r)=\frac{(n-k)|A|^2r^{2(n-k)}-(n-k)|C|^2-(2m-n-k)|B|^2r^{2(m-k)}}{2r|A||C|r^{n-k}}.
\]
Since
\[
|B||C|r^{m-k}\sin(w_1(r))=|A||C|r^{n-k}\sin(w_2(r))=2\Delta(r)>0,
\]
the claim follows.
\end{proof}

\begin{lemma}\label{lem:deriH1}
Assume Hypothesis~\ref{hyp:standing}. For all $r\in\mathbb{T}$ it follows that
\[
\tfrac{\ud}{\ud r}\Omega_1(r)=\frac{f_1(r)}{4\pi r\Delta(r)},
\]
where $f_1$ is given in~\eqref{ec:rdef} and $\Delta(r)$ is defined in Subsection~\ref{sub:main}. In particular, $\Omega_1$ is strictly increasing on every interval contained in $\mathbb{T}$ on which $f_1(r)\geq 0$ for every $r$ in the interval, with equality at only finitely many points, and strictly decreasing on every interval contained in $\mathbb{T}$ on which $f_1(r)\leq 0$ for every $r$ in the interval, with equality at only finitely many points.
\end{lemma}

\begin{proof}
By Lemma~\ref{lem:angles}, $4r\Delta(r)\big((n+k)\tfrac{\ud}{\ud r}w_1(r)+(m+k)\tfrac{\ud}{\ud r}w_2(r)\big)$ is a linear combination of $|A|^2r^{2(n-k)}$, $|B|^2r^{2(m-k)}$ and $|C|^2$ with coefficients
\[
\begin{split}
(n+k)(2n-m-k)+(m+k)(k-n)&=2n(n-m),\\
(n+k)(k-m)+(m+k)(2m-n-k)&=-2m(n-m),\\
(n+k)(m-k)+(m+k)(n-k)&=2(nm-k^2).
\end{split}
\]
Dividing by $2\pi$ we obtain the claim.
\end{proof}

\subsection{Counting on intervals of monotonicity}
We use the elementary facts~\eqref{eq:factL},~\eqref{eq:factsplit} and~\eqref{eq:factincl}.
For any $x\in\mathbb{R}$ and any positive integer $L$ we have
\begin{equation}\label{eq:factL}
\CardZ\left(\left(x-\tfrac{L}{2},x+\tfrac{L}{2}\right)\right)+\mathbbm{1}_{\{x+\frac{L}{2} \textrm{ is an integer}\}}=L,
\end{equation}
since the half-open interval $(x-L/2,x+L/2]$ contains exactly $L$ integers.
For any $x\in\mathbb{R}$ and any $y>0$ we have
\begin{equation}\label{eq:factsplit}
\CardZ((x-y,x))+\mathbbm{1}_{\{x \textrm{ is an integer}\}}+\CardZ((x,x+y))=\CardZ((x-y,x+y)).
\end{equation}
For any bounded sets $K_1\subset\mathbb{R}$ and $K_2\subset\mathbb{R}$ we have
\begin{equation}\label{eq:factincl}
\CardZ(K_1)+\CardZ(K_2)=\CardZ(K_1\cup K_2)+\CardZ(K_1\cap K_2).
\end{equation}

\begin{lemma}[Counting on an interval of monotonicity]\label{lem:piece}
Let $u<v$ and $P$ be real numbers, and let $\Omega:[u,v]\to\mathbb{R}$ be a continuous and strictly monotone function. Then for each $\varepsilon\in\{-1,1\}$ the number
\[
\#\left\{s\in(u,v): P+\varepsilon\Omega(s) \textrm{ is an integer}\right\}
\]
is equal to the number of integers in the open interval with endpoints $P+\varepsilon\Omega(u)$ and $P+\varepsilon\Omega(v)$.
\end{lemma}

\begin{proof}
The map
\[
[u,v]\ni s\mapsto P+\varepsilon\Omega(s)
\]
is continuous and strictly monotone. Hence it is a bijection from $(u,v)$ onto the open interval with endpoints $P+\varepsilon\Omega(u)$ and $P+\varepsilon\Omega(v)$, and the number of $s\in(u,v)$ for which $P+\varepsilon\Omega(s)$ is an integer equals the number of integers in this interval.
\end{proof}
In Section~\ref{sec:proofsH1} we apply Lemma~\ref{lem:piece} with $P=P_1$ and with $\Omega=\Omega_1$ extended by~\eqref{eq:omegaext}, on intervals $[u,v]$ such that $(u,v)\subset\mathbb{T}$.

\subsection{Proof of Theorem~\ref{th:H1general}}\label{sec:H10}
By Lemma~\ref{lem:nosol} the modulus $s$ of every non-zero root of~\eqref{eq:H11} belongs to $\overline{\mathbb{T}}$, that is, either $s\in\mathbb{T}$ or $s$ is one of the points $\fc$, $\fa$, $\fb$, $\fb_1$, $\fb_2$ where the triangle degenerates.

Fix $r\in(\fc,\fa]$. Let $s\in\mathbb{T}$. By Proposition~\ref{prop:unoH1} and Proposition~\ref{prop:dosH1}, for each $\varepsilon\in\{-1,1\}$ there is exactly one root of~\eqref{eq:H11} of modulus $s$ and type $\varepsilon$ when $P_1+\varepsilon\Omega_1(s)$ is an integer, there is none otherwise, and roots of different types are different. Hence the number of non-zero roots with modulus in $(\fc,r)\cap\mathbb{T}$ is $N_1(r)$.

Let $s\in\overline{\mathbb{T}}\setminus\mathbb{T}$. By Lemma~\ref{lem:degen} there is a root of modulus $s$ if and only if $P_1+\Omega_1(s)$ is an integer, and then it is unique. By~\eqref{eq:omegaext} we have $\Omega_1(\fc)=0$ and $\Omega_1(s)=\frac{m+k}{2}$ for $s\in\{\fb,\fb_1,\fb_2\}$. Hence there is a root of modulus $\fc$ if and only if $P_1$ is an integer, and the number of roots with modulus in $\{\fb,\fb_1,\fb_2\}\cap(0,r)$ is $D(r)\,\mathbbm{1}_{\{P_1+\frac{m+k}{2} \textrm{ is an integer}\}}$.

Adding the root $\z=0$, which is counted $k$ times (Remark~\ref{rem:origin}), we obtain~\eqref{eq:countgeneral} for all $r\in(\fc,\fa]$.

The number $N_1(r)$ is finite. Indeed, by Lemma~\ref{lem:general} the function $f_1$ has at most two positive roots, and by Lemma~\ref{lem:deriH1} the set $\mathbb{T}$ with the roots of $f_1$ removed is the union of at most four open intervals, and the function $\Omega_1$, extended by~\eqref{eq:omegaext}, is continuous and strictly monotone on the closure of each of them. By Lemma~\ref{lem:piece}, on each of these intervals the functions $s\mapsto P_1+\Omega_1(s)$ and $s\mapsto P_1-\Omega_1(s)$ take integer values finitely many times. Each root of $f_1$ in $\mathbb{T}$ contributes at most two pairs.

Finally, let $r\in(\fa,\infty)$. For $s>\fa$ we have $\mathscr{A}(s)>0$, so there is no root of modulus $s$ by Lemma~\ref{lem:nosol}. By Lemma~\ref{lem:degen} and $\Omega_1(\fa)=\frac{n+k}{2}$ there is a root of modulus $\fa$ if and only if $P_1+\frac{n+k}{2}$ is an integer, and then it is unique. This proves~\eqref{eq:countouter}.
\qedw

\subsection{Proof of Theorem~\ref{th:H1}}\label{sec:H11}
Assume $\mathbb{T}=(\fc,\fa)$ and $f_1(r)\geq 0$ for all $r\in\mathbb{T}\cap(r_0,r_1)$. By Lemma~\ref{lem:general}~(v) we have $f_1(r)\geq 0$ for all $r\in\mathbb{T}$, and $f_1$ has finitely many roots. By Lemma~\ref{lem:deriH1} and the continuity of $\Omega_1$ on $[0,\infty)$, the function $\Omega_1$ is strictly increasing on $[\fc,\fa]$, with $\Omega_1(\fc)=0$ and $\Omega_1(\fa)=\frac{n+k}{2}$.

Let $r\in(\fc,\fa]$. Lemma~\ref{lem:piece} with $u=\fc$ and $v=r$ gives
\[
N_1(r)=\CardZ((P_1,P_1+\Omega_1(r)))+\CardZ((P_1-\Omega_1(r),P_1)).
\]
Since $D(r)=0$, Theorem~\ref{th:H1general} and~\eqref{eq:factsplit} with $x=P_1$ and $y=\Omega_1(r)$ yield~\eqref{eq:count1}.

For $r>\fa$, \eqref{eq:countouter},~\eqref{eq:count1} with $r=\fa$ and~\eqref{eq:factL} with $x=P_1$ and $L=n+k$ yield
\[
(\#\mathscr{H}_1)_r=k+\CardZ\left(\left(P_1-\tfrac{n+k}{2},P_1+\tfrac{n+k}{2}\right)\right)+\mathbbm{1}_{\{P_1+\frac{n+k}{2} \textrm{ is an integer}\}}=n+2k.
\]

Assume now that $f_1(r_*)\geq 0$. If $\mathbb{T}$ had shape (ii) or (iii), then Lemma~\ref{lem:general}~(iv) would give $f_1(r_0)\leq 0$, and since $r_0<r_*$ and $f_1$ is strictly decreasing on $[0,r_*]$ we would obtain $f_1(r_*)<0$, a contradiction. Hence $\mathbb{T}=(\fc,\fa)$, and $f_1(r)\geq 0$ for all $r\in[0,\infty)$ by Lemma~\ref{lem:general}~(iii).
\qedw

\subsection{Proof of Theorem~\ref{th:H1nueva}}\label{sec:H12}
Assume that $\mathbb{T}=(\fc,\fb)\cup(\fb,\fa)$. Then $r_0=\fb$ and Lemma~\ref{lem:general}~(iv) gives $f_1(\fb)=0$. Since $\fb<r_*$ and $f_1$ is strictly decreasing on $[0,r_*]$, we obtain $f_1(r_*)<0$, and Lemma~\ref{lem:general}~(iii) gives $s_0=\fb$ and $s_1\in(r_*,r_1)$. Since $r_1<\fa$, we have $s_1\in(\fb,\fa)$. The sign of $f_1$ on $(\fc,\fb)$, $(\fb,s_1)$ and $(s_1,\fa)$ follows from Lemma~\ref{lem:general}~(iii). By Lemma~\ref{lem:deriH1} and the continuity of $\Omega_1$, the function $\Omega_1$ is strictly increasing on $[\fc,\fb]$, strictly decreasing on $[\fb,s_1]$ and strictly increasing on $[s_1,\fa]$, with $\Omega_1(\fb)=\frac{m+k}{2}$.

(a) Let $r\in(\fc,\fb]$. Then $D(r)=0$, and the proof of Theorem~\ref{th:H1} applies word by word. For $r=\fb$ and $P_1+\frac{m+k}{2}$ an integer,~\eqref{eq:factL} with $L=m+k$ gives
\[
k+\CardZ\left(\left(P_1-\tfrac{m+k}{2},P_1+\tfrac{m+k}{2}\right)\right)=k+m+k-1.
\]

(b) Let $r\in(\fb,s_1]$. Then $D(r)=1$ and, by Lemma~\ref{lem:piece} on $(\fc,\fb)$ and on $(\fb,r)$,
\[
N_1(r)=N_1(\fb)+\CardZ\left(\left(P_1+\Omega_1(r),P_1+\tfrac{m+k}{2}\right)\right)+\CardZ\left(\left(P_1-\tfrac{m+k}{2},P_1-\Omega_1(r)\right)\right).
\]
By~(a) we have
\[
k+\mathbbm{1}_{\{P_1 \textrm{ is an integer}\}}+N_1(\fb)=k+\CardZ\left(\left(P_1-\tfrac{m+k}{2},P_1+\tfrac{m+k}{2}\right)\right).
\]
Hence Theorem~\ref{th:H1general} and~\eqref{eq:factL} with $L=m+k$ yield~(b).

(c) Let $r\in(s_1,\fa]$. Then $s_1\in\mathbb{T}$, and Lemma~\ref{lem:piece} on $(s_1,r)$ gives
\[
\begin{split}
N_1(r)&=N_1(s_1)+\mathbbm{1}_{\{P_1+\Omega_1(s_1) \textrm{ is an integer}\}}+\mathbbm{1}_{\{P_1-\Omega_1(s_1) \textrm{ is an integer}\}}\\
&\quad+\CardZ((P_1+\Omega_1(s_1),P_1+\Omega_1(r)))+\CardZ((P_1-\Omega_1(r),P_1-\Omega_1(s_1))).
\end{split}
\]
Since $D(r)=D(s_1)=1$, Theorem~\ref{th:H1general} yields~(c).
\qedw

\subsection{Proof of Theorem~\ref{th:H1nueva1}}\label{sec:H13}
Assume that $\mathbb{T}=(\fc,\fb_1)\cup(\fb_2,\fa)$ and that $f_1(\fb_2)\geq 0$. By Lemma~\ref{lem:general}~(iv) we have $f_1(r_0)<0$, hence $f_1(r_*)<0$, and Remark~\ref{rem:positions} gives $\fb_1<s_0<r_0<\fb_2$. Since $f_1(r)<0$ for all $r\in(s_0,s_1)$ and $f_1(\fb_2)\geq 0$, we obtain $\fb_2\geq s_1$. Hence $f_1(r)>0$ for all $r\in(\fb_2,\fa)$, and $f_1(r)>0$ for all $r\in(\fc,\fb_1)$ by Lemma~\ref{lem:general}~(v). Therefore $\Omega_1$ is strictly increasing on $[\fc,\fb_1]$ and on $[\fb_2,\fa]$, with
\[
\Omega_1(\fb_1)=\Omega_1(\fb_2)=\frac{m+k}{2}.
\]

Let $r\in(\fc,\fb_1]$. Then $D(r)=0$ and the proof of Theorem~\ref{th:H1} applies.

Let $r\in(\fb_1,\fb_2]$. There is no root with modulus in $(\fb_1,\fb_2)$, since $\mathscr{B}(s)>0$ for every $s\in(\fb_1,\fb_2)$ (Lemma~\ref{lem:nosol}). Hence $N_1(r)=N_1(\fb_1)$ and $D(r)=1$, and Theorem~\ref{th:H1general}, the case $r=\fb_1$ and~\eqref{eq:factL} with $L=m+k$ give $(\#\mathscr{H}_1)_r=2k+m$.

Let $r\in(\fb_2,\fa]$. Then $D(r)=2$ and Lemma~\ref{lem:piece} on $(\fb_2,r)$ gives
\[
N_1(r)=N_1(\fb_1)+\CardZ\left(\left(P_1+\tfrac{m+k}{2},P_1+\Omega_1(r)\right)\right)+\CardZ\left(\left(P_1-\Omega_1(r),P_1-\tfrac{m+k}{2}\right)\right).
\]
Since $P_1-\frac{m+k}{2}$ and $P_1+\frac{m+k}{2}$ are both integers or both non-integers, the term
\[
2\,\mathbbm{1}_{\{P_1+\frac{m+k}{2} \textrm{ is an integer}\}}
\]
counts the integers among them, and Theorem~\ref{th:H1general} yields~\eqref{eq:ffg}. The total number of roots is computed as in the proof of Theorem~\ref{th:H1}.
\qedw

\subsection{Proof of Theorem~\ref{th:H1dip}}\label{sec:H16}
Assume that $\mathbb{T}=(\fc,\fa)$. Assume first that $f_1$ takes negative values on $\mathbb{T}$. By Lemma~\ref{lem:general}~(iii) we have $f_1(r_*)<0$ and $(s_0,s_1)\cap\mathbb{T}$ is non-empty, hence $\fc<s_1$. By Lemma~\ref{lem:general}~(vi) we have $f_1(\fc)>0$, so that $\fc\notin[s_0,s_1]$, and we obtain $\fc<s_0<r_*$. Conversely, assume that $f_1(r_*)<0$ and $\fc<r_*$. Then $f_1(\fc)>0$ and the monotonicity of $f_1$ on $[0,r_*]$ give $\fc<s_0$, and Lemma~\ref{lem:general}~(i) and~(iii) give $s_1<r_1<\fa$, so that $f_1$ is negative on $(s_0,s_1)\subset\mathbb{T}$. In both cases we have $\fc<s_0<s_1<\fa$, and the sign of $f_1$ on $(\fc,s_0)$, $(s_0,s_1)$ and $(s_1,\fa)$ is given in Lemma~\ref{lem:general}~(iii). By Lemma~\ref{lem:deriH1} and the continuity of $\Omega_1$, the function $\Omega_1$ is strictly increasing on $[\fc,s_0]$, strictly decreasing on $[s_0,s_1]$ and strictly increasing on $[s_1,\fa]$. In addition, $D(r)=0$ for all $r\in(\fc,\fa]$.

(a) Let $r\in(\fc,s_0]$. Then the proof of Theorem~\ref{th:H1} applies.

(b) Let $r\in(s_0,s_1]$. Then $s_0\in(\fc,r)\cap\mathbb{T}$, and Lemma~\ref{lem:piece} on $(s_0,r)$ gives
\[
\begin{split}
N_1(r)&=N_1(s_0)+\mathbbm{1}_{\{P_1+\Omega_1(s_0) \textrm{ is an integer}\}}+\mathbbm{1}_{\{P_1-\Omega_1(s_0) \textrm{ is an integer}\}}\\
&\quad+\CardZ((P_1+\Omega_1(r),P_1+\Omega_1(s_0)))+\CardZ((P_1-\Omega_1(s_0),P_1-\Omega_1(r))).
\end{split}
\]
Hence Theorem~\ref{th:H1general} yields~(b).

(c) Let $r\in(s_1,\fa]$. Then the proof of Theorem~\ref{th:H1nueva}~(c) applies, with $D(r)=D(s_1)=0$.
\qedw

\subsection{Proof of Theorem~\ref{th:BohlH1neg}}\label{sec:H14}
Assume that $\mathbb{T}=(\fc,\fb_1)\cup(\fb_2,\fa)$ and $f_1(\fb_2)<0$. As in Subsection~\ref{sec:H13}, $f_1(r_*)<0$ and $\fb_1<s_0<r_0<\fb_2$. Since $f_1(\fb_2)<0$, we have $\fb_2\in(s_0,s_1)$, and Lemma~\ref{lem:general}~(iii) gives $s_1\in(\fb_2,r_1)\subset(\fb_2,\fa)$ together with the signs of $f_1$. Hence $\Omega_1$ is strictly increasing on $[\fc,\fb_1]$, strictly decreasing on $[\fb_2,s_1]$ and strictly increasing on $[s_1,\fa]$, with
\[
\Omega_1(\fb_1)=\Omega_1(\fb_2)=\frac{m+k}{2}.
\]
Items~(a) and~(b) are proved as in Subsection~\ref{sec:H13}. For~(c) and~(d) we argue as in the proof of Theorem~\ref{th:H1nueva}~(b) and~(c), with $D(r)=2$ for $\fb_2<r\leq\fa$ instead of $D(r)=1$.
\qedw

\subsection{Proof of Corollary~\ref{cor:totalH1}}\label{sec:H17}
By~\eqref{eq:countouter} the total number of roots of~\eqref{eq:H11} is equal to $(\#\mathscr{H}_1)_{\fa}+\mathbbm{1}_{\{P_1+\frac{n+k}{2} \textrm{ is an integer}\}}$. Item~(a) is contained in Theorem~\ref{th:H1} and Theorem~\ref{th:H1nueva1}. For all $r\in\mathbb{T}$ we have $0<\Omega_1(r)<\frac{n+k}{2}$, since $w_1(r)>0$, $w_2(r)>0$ and $w_1(r)+w_2(r)<\pi$.

(b) Under the assumptions of Theorem~\ref{th:H1dip} we have
\[
0<\Omega_1(s_1)<\Omega_1(s_0)<\tfrac{n+k}{2}.
\]
We apply~\eqref{eq:factincl} to the intervals $(P_1-\frac{n+k}{2},P_1-\Omega_1(s_1))$ and $(P_1-\Omega_1(s_0),P_1+\Omega_1(s_0))$, and then to their union $(P_1-\frac{n+k}{2},P_1+\Omega_1(s_0))$ and the interval $(P_1+\Omega_1(s_1),P_1+\frac{n+k}{2})$. We obtain
\begin{equation}\label{eq:inclH1}
\begin{split}
&\CardZ((P_1-\Omega_1(s_0),P_1+\Omega_1(s_0)))+\CardZ\left(\left(P_1+\Omega_1(s_1),P_1+\tfrac{n+k}{2}\right)\right)\\
&\quad+\CardZ\left(\left(P_1-\tfrac{n+k}{2},P_1-\Omega_1(s_1)\right)\right)\\
&\qquad=\CardZ\left(\left(P_1-\tfrac{n+k}{2},P_1+\tfrac{n+k}{2}\right)\right)+\CardZ((P_1+\Omega_1(s_1),P_1+\Omega_1(s_0)))\\
&\qquad\quad+\CardZ((P_1-\Omega_1(s_0),P_1-\Omega_1(s_1))).
\end{split}
\end{equation}
By Theorem~\ref{th:H1dip}~(a), (b) and~(c) with $r=s_0$, $r=s_1$ and $r=\fa$, respectively, the number $(\#\mathscr{H}_1)_{\fa}$ is the sum of $k$, of the left-hand side of~\eqref{eq:inclH1}, of the four indicator functions that appear in Corollary~\ref{cor:totalH1}~(b) and of
\[
\CardZ((P_1+\Omega_1(s_1),P_1+\Omega_1(s_0)))+\CardZ((P_1-\Omega_1(s_0),P_1-\Omega_1(s_1))).
\]
Hence~\eqref{eq:factL}, with $x=P_1$ and $L=n+k$, and~\eqref{eq:inclH1} yield~(b).

(c) Under the assumptions of Theorem~\ref{th:H1nueva} we have $0<\Omega_1(s_1)<\frac{m+k}{2}<\frac{n+k}{2}$. As in~(b), by~\eqref{eq:factincl} we obtain
\begin{equation}\label{eq:inclH1ii}
\begin{split}
&\CardZ\left(\left(P_1-\tfrac{m+k}{2},P_1+\tfrac{m+k}{2}\right)\right)+\CardZ\left(\left(P_1+\Omega_1(s_1),P_1+\tfrac{n+k}{2}\right)\right)\\
&\quad+\CardZ\left(\left(P_1-\tfrac{n+k}{2},P_1-\Omega_1(s_1)\right)\right)\\
&\qquad=\CardZ\left(\left(P_1-\tfrac{n+k}{2},P_1+\tfrac{n+k}{2}\right)\right)+\CardZ\left(\left(P_1+\Omega_1(s_1),P_1+\tfrac{m+k}{2}\right)\right)\\
&\qquad\quad+\CardZ\left(\left(P_1-\tfrac{m+k}{2},P_1-\Omega_1(s_1)\right)\right).
\end{split}
\end{equation}
By Theorem~\ref{th:H1nueva}~(b) and~(c) with $r=s_1$ and $r=\fa$, respectively, we have
\[
\begin{split}
(\#\mathscr{H}_1)_{\fa}&=2k+m+\CardZ\left(\left(P_1+\Omega_1(s_1),P_1+\tfrac{m+k}{2}\right)\right)+\CardZ\left(\left(P_1-\tfrac{m+k}{2},P_1-\Omega_1(s_1)\right)\right)\\
&\quad+\mathbbm{1}_{\{P_1+\Omega_1(s_1) \textrm{ is an integer}\}}+\mathbbm{1}_{\{P_1-\Omega_1(s_1) \textrm{ is an integer}\}}\\
&\quad+\CardZ\left(\left(P_1+\Omega_1(s_1),P_1+\tfrac{n+k}{2}\right)\right)+\CardZ\left(\left(P_1-\tfrac{n+k}{2},P_1-\Omega_1(s_1)\right)\right).
\end{split}
\]
By~\eqref{eq:factL}, the first term on the left-hand side of~\eqref{eq:inclH1ii} is equal to $m+k-\mathbbm{1}_{\{P_1+\frac{m+k}{2} \textrm{ is an integer}\}}$ and the first term on the right-hand side of~\eqref{eq:inclH1ii} is equal to $n+k-\mathbbm{1}_{\{P_1+\frac{n+k}{2} \textrm{ is an integer}\}}$. Since $2k+m+(n+k)-(m+k)=n+2k$, we obtain~(c).

(d) Under the assumptions of Theorem~\ref{th:BohlH1neg}, the same computation applies to Theorem~\ref{th:BohlH1neg}~(c) and~(d), and the additional term $\mathbbm{1}_{\{P_1+\frac{m+k}{2} \textrm{ is an integer}\}}$ of Theorem~\ref{th:BohlH1neg}~(c) gives~(d).

Finally, all the terms that are added to $n+2k$ in~(b), (c) and~(d) are non-negative.
\qedw

\section{Proofs of the results for \texorpdfstring{$\mathscr{H}_2$}{H2}}\label{sec:proofsH2}
In Section~\ref{sec:proofsH2} we prove the results of Subsection~\ref{sub:H2} for the harmonic trinomial~\eqref{eq:H2}. We follow the steps of Section~\ref{sec:proofsH1}. Lemma~\ref{lem:pivH2} gives the congruences that determine the arguments of the roots, and Lemma~\ref{lem:deriH2} shows that the derivative of $\Omega_2$ has the sign of the function $f_2$. In contrast to $f_1$, the function $f_2$ has exactly one positive root $\rho_2$, so that $\Omega_2$ changes its monotonicity at most once. For this reason there are fewer cases than in Section~\ref{sec:proofsH1}, and the exact minimum and maximum of the total number of roots are obtained in Corollary~\ref{cor:totalH2}. Recall the notation~\eqref{eq:congruence}.

\subsection{Computations of the pivot terms for \texorpdfstring{$\mathscr{H}_2$}{H2}}\label{sec:pivH2}
The angles $w_1(r)$ and $w_2(r)$ are those of Figure~\ref{fig:triangle-H1}. For $r\in\overline{\mathbb{T}}\setminus\mathbb{T}$ they are the angles of the degenerate triangle, which are given at the beginning of Appendix~\ref{ap:H1}.

For the harmonic trinomial~\eqref{eq:H2} we define the pivot terms
\begin{equation}\label{eq:defP2}
P_2:=\frac{(n-k)(\beta-\gamma-\pi) + (m+k)(\alpha-\gamma-\pi)}{2\pi},
\end{equation}
and
\begin{equation}\label{eq:defomega2}
\Omega_2(r):=\frac{(n-k)w_1(r)-(m+k)w_2(r)}{2\pi},\quad r\in \mathbb{T}.
\end{equation}

\begin{lemma}\label{lem:pivH2}
Assume Hypothesis~\ref{hyp:standing}. Let $\z_0=re^{\ii\phi}$ be a non-zero root of~\eqref{eq:H2} with $r>0$ and $\phi\in\mathbb{R}$. Then $r\in\overline{\mathbb{T}}$ and there exists $\varepsilon\in\{-1,1\}$ such that
\begin{equation}\label{eq:typeH2}
\alpha-\gamma+(n-k)\phi\equiv\pi-\varepsilon w_2(r)\quad\textrm{ and }\quad\beta-\gamma-(m+k)\phi\equiv\pi+\varepsilon w_1(r).
\end{equation}
In particular, $P_2-\varepsilon\Omega_2(r)$ is an integer. If in addition $\gc(n-k,m+k)=1$, then for each $r\in\mathbb{T}$ and $\varepsilon\in\{-1,1\}$ such that $P_2-\varepsilon\Omega_2(r)$ is an integer, there is exactly one root $re^{\ii\phi}$ of~\eqref{eq:H2} that satisfies~\eqref{eq:typeH2}.
\end{lemma}

\begin{proof}
Dividing $\mathscr{H}_2(re^{\ii\phi})$ by $r^ke^{\ii(\gamma+k\phi)}$ shows that $re^{\ii\phi}$ is a root if and only if
\[
|A|r^{n-k}e^{\ii(\alpha-\gamma+(n-k)\phi)}+|B|r^{m-k}e^{\ii(\beta-\gamma-(m+k)\phi)}+|C|=0.
\]
By Lemma~\ref{lem:triangle} and Lemma~\ref{lem:nosol} this holds if and only if $r\in\overline{\mathbb{T}}$ and \eqref{eq:typeH2} holds for some $\varepsilon\in\{-1,1\}$. Multiplying the first congruence in~\eqref{eq:typeH2} by $m+k$, the second one by $n-k$ and adding, we obtain
\[
(m+k)(\alpha-\gamma-\pi)+(n-k)(\beta-\gamma-\pi)\equiv\varepsilon\big((n-k)w_1(r)-(m+k)w_2(r)\big),
\]
that is, $P_2-\varepsilon\Omega_2(r)$ is an integer. For the second part, the congruences~\eqref{eq:typeH2} read $(n-k)\phi\equiv\pi-\varepsilon w_2(r)-(\alpha-\gamma)$ and $(m+k)\phi\equiv-\pi-\varepsilon w_1(r)+(\beta-\gamma)$. A direct computation gives
\[
\begin{split}
&(m+k)\big(\pi-\varepsilon w_2(r)-(\alpha-\gamma)\big)-(n-k)\big(-\pi-\varepsilon w_1(r)+(\beta-\gamma)\big)\\
&\qquad=-2\pi\big(P_2-\varepsilon\Omega_2(r)\big)\in2\pi\mathbb{Z},
\end{split}
\]
and Lemma~\ref{lem:congr}~(a) with $p=n-k$ and $q=m+k$ gives exactly one solution $\phi$ modulo $2\pi$.
\end{proof}

\begin{lemma}\label{lem:deriH2}
Assume Hypothesis~\ref{hyp:standing}. For all $r\in\mathbb{T}$ it follows that
\[
\tfrac{\ud}{\ud r}\Omega_2(r)=\frac{f_2(r)}{4\pi r\Delta(r)},
\]
where $\Delta(r)$ is defined in Subsection~\ref{sub:main} and
\[
f_2(r)
=
n(n-k)|A|^2r^{2(n-k)}
+(nk-m^2)|B|^2r^{2(m-k)}
-k(n-k)|C|^2, \quad r\in [0,\infty).
\]
Moreover, $f_2$ has exactly one positive root $\rho_2$, $f_2(r)<0$ for all $r\in[0,\rho_2)$, $f_2(r)>0$ for all $r\in(\rho_2,\infty)$, and $\rho_2<\fa$. In addition, $\rho_2\leq\fc$ if and only if $(n-k)|A|\fc^{n-m}\geq(m+k)|B|$, $\rho_2=\fb$ in shape (ii), and $\fb_1<\rho_2<\fb_2$ in shape (iii). In particular, $\rho_2\in\mathbb{T}$ if and only if $\mathbb{T}=(\fc,\fa)$ and $(n-k)|A|\fc^{n-m}<(m+k)|B|$. Hence $\Omega_2$ is strictly increasing on $\mathbb{T}\cap(\rho_2,\infty)$ and strictly decreasing on $\mathbb{T}\cap(0,\rho_2)$.
\end{lemma}

\begin{proof}
By Lemma~\ref{lem:angles}, $4r\Delta(r)\big((n-k)\tfrac{\ud}{\ud r}w_1(r)-(m+k)\tfrac{\ud}{\ud r}w_2(r)\big)$ is a linear combination of $|A|^2r^{2(n-k)}$, $|B|^2r^{2(m-k)}$ and $|C|^2$ with coefficients
\[
\begin{split}
(n-k)(2n-m-k)-(m+k)(k-n)&=2n(n-k),\\
(n-k)(k-m)-(m+k)(2m-n-k)&=2(nk-m^2),\\
(n-k)(m-k)-(m+k)(n-k)&=-2k(n-k).
\end{split}
\]
Dividing by $2\pi$ we obtain the formula for $\tfrac{\ud}{\ud r}\Omega_2(r)$. Note that $f_2(0)=-k(n-k)|C|^2<0$ and $f_2(r)\to\infty$ as $r\to\infty$. If $nk-m^2\geq 0$, then $f_2$ is strictly increasing on $[0,\infty)$. If $nk-m^2<0$, the coefficients of $f_2$ have exactly one change of sign, and Descartes' rule of signs gives exactly one positive root. In both cases $f_2$ has exactly one positive root $\rho_2$ and the sign of $f_2$ is as stated. Finally, at $r=\fa$ we have
\[
|A|\fa^{n-k}=|B|\fa^{m-k}+|C|,
\]
and a direct computation gives
\[
f_2(\fa)=(n-k)^2|C|^2+2n(n-k)|C||B|\fa^{m-k}+(n^2-m^2)|B|^2\fa^{2(m-k)}>0,
\]
hence $\rho_2<\fa$.
Since $\mathscr{C}(\fc)=0$, we have $|C|=|A|\fc^{n-k}+|B|\fc^{m-k}$, and a direct computation gives
\[
f_2(\fc)=\fc^{2(m-k)}\big((n-k)|A|\fc^{n-m}-(m+k)|B|\big)\big((n-k)|A|\fc^{n-m}+(m-k)|B|\big).
\]
Hence $\rho_2\leq\fc$ if and only if $f_2(\fc)\geq 0$, that is, $(n-k)|A|\fc^{n-m}\geq(m+k)|B|$. For $s\in\{\fb,\fb_1,\fb_2\}$ we have $\mathscr{B}(s)=0$, that is, $|C|=|B|s^{m-k}-|A|s^{n-k}$, and a direct computation gives
\[
f_2(s)=s^{2(m-k)}\big((n-k)|A|s^{n-m}-(m-k)|B|\big)\big((n-k)|A|s^{n-m}+(m+k)|B|\big).
\]
By~\eqref{eq:r0b}, the factor $(n-k)|A|s^{n-m}-(m-k)|B|$ is negative for $s<r_0$, it vanishes for $s=r_0$ and it is positive for $s>r_0$. Hence $f_2(\fb)=0$ in shape (ii), where $\fb=r_0$, and $f_2(\fb_1)<0<f_2(\fb_2)$ in shape (iii), where $\fb_1<r_0<\fb_2$. This gives $\rho_2=\fb$ in shape (ii) and $\fb_1<\rho_2<\fb_2$ in shape (iii).
\end{proof}

\subsection{Roots on the degenerate circles}\label{sec:degH2}
Assume that $\gc(n-k,m+k)=1$. Let $s\in\overline{\mathbb{T}}\setminus\mathbb{T}$. At $s$ we have $(w_1(s),w_2(s))\in\{(0,0),(\pi,0),(0,\pi)\}$, so the two values of $\varepsilon$ in Lemma~\ref{lem:pivH2} give the same congruences, and $2\Omega_2(s)$ is an integer by~\eqref{eq:omega2ext}. The proof of Lemma~\ref{lem:pivH2}, which uses Lemma~\ref{lem:triangle} for possibly degenerate triangles and Lemma~\ref{lem:congr} with $p=n-k$ and $q=m+k$, shows that $\mathscr{H}_2$ has a root of modulus $s$ if and only if $P_2+\Omega_2(s)$ is an integer, and in this case this root is unique. In addition, for $s\in\mathbb{T}$ a root of modulus $s$ cannot satisfy the congruences of Lemma~\ref{lem:pivH2} for $\varepsilon=1$ and $\varepsilon=-1$ at the same time, since this would give $2w_2(s)\equiv 0$, which contradicts $w_2(s)\in(0,\pi)$.

\subsection{Proof of Theorem~\ref{th:H2}}\label{sec:prH2}
Replacing $\varepsilon$ by $-\varepsilon$ in the count of pairs interchanges the signs in Theorem~\ref{th:H2} and Lemma~\ref{lem:pivH2} without changing the count. Let $r\in(\fc,\fa]$. We argue as in the proof of Theorem~\ref{th:H1general} in Subsection~\ref{sec:H10}. By Remark~\ref{rem:origin} the root $\z=0$ is counted $k$ times. By Lemma~\ref{lem:nosol} every non-zero root has modulus in $\overline{\mathbb{T}}$. By Lemma~\ref{lem:pivH2} and Subsection~\ref{sec:degH2}, the number of non-zero roots with modulus in $(\fc,r)\cap\mathbb{T}$ is the number of pairs $(s,\varepsilon)\in\big((\fc,r)\cap\mathbb{T}\big)\times\{-1,1\}$ such that $P_2+\varepsilon\Omega_2(s)$ is an integer, which is $N_2(r)$, there is a root of modulus $\fc$ if and only if $P_2$ is an integer, and the number of roots with modulus in $\{\fb,\fb_1,\fb_2\}\cap(0,r)$ is $D(r)\,\mathbbm{1}_{\{P_2+\frac{m+k}{2} \textrm{ is an integer}\}}$. This proves~\eqref{eq:countH2}.

The number $N_2(r)$ is finite. Indeed, by Lemma~\ref{lem:deriH2}, the set $\mathbb{T}\setminus\{\rho_2\}$ is the union of at most three open intervals, and the function $\Omega_2$, extended by~\eqref{eq:omega2ext}, is continuous and strictly monotone on the closure of each of them. Lemma~\ref{lem:piece} with $P=P_2$ and $\Omega=\Omega_2$ shows that on each of these intervals the functions $s\mapsto P_2+\Omega_2(s)$ and $s\mapsto P_2-\Omega_2(s)$ take integer values finitely many times. The radius $\rho_2$ contributes at most two pairs.

Finally, let $r\in(\fa,\infty)$. For $s>\fa$ there is no root of modulus $s$ by Lemma~\ref{lem:nosol}, and by Subsection~\ref{sec:degH2} and $\Omega_2(\fa)=\frac{n-k}{2}$ there is a root of modulus $\fa$ if and only if $P_2+\frac{n-k}{2}$ is an integer, and then it is unique.
\qedw

\subsection{Proof of Corollary~\ref{cor:H2}}\label{sec:prcorH2}
Assume that $\mathbb{T}=(\fc,\fa)$. Then $D(r)=0$ for all $r\in(\fc,\fa]$. By Lemma~\ref{lem:deriH2}, we have $\rho_2\leq\fc$ if and only if $(n-k)|A|\fc^{n-m}\geq(m+k)|B|$.

(a) If $\rho_2\leq\fc$, then $f_2(r)>0$ for all $r\in\mathbb{T}$ by Lemma~\ref{lem:deriH2}, hence $\Omega_2$ is strictly increasing on $[\fc,\fa]$, with $\Omega_2(\fc)=0$ and $\Omega_2(\fa)=\frac{n-k}{2}$. For $r\in(\fc,\fa]$, Lemma~\ref{lem:piece} on $(\fc,r)$ gives
\[
N_2(r)=\CardZ((P_2,P_2+\Omega_2(r)))+\CardZ((P_2-\Omega_2(r),P_2)).
\]
Theorem~\ref{th:H2} and~\eqref{eq:factsplit} yield the formula. For $r>\fa$, \eqref{eq:factL} with $x=P_2$ and $L=n-k$ gives
\[
(\#\mathscr{H}_2)_r=k+\CardZ\left(\left(P_2-\tfrac{n-k}{2},P_2+\tfrac{n-k}{2}\right)\right)+\mathbbm{1}_{\{P_2+\frac{n-k}{2} \textrm{ is an integer}\}}=k+(n-k)=n.
\]

(b) By Lemma~\ref{lem:deriH2} we have $\rho_2<\fa$. On $[\fc,\rho_2]$ the function $\Omega_2$ is strictly decreasing with $\Omega_2(\fc)=0$, so
\[
\Omega_2(r)=-|\Omega_2(r)|
\]
for $r\in(\fc,\rho_2]$, and Lemma~\ref{lem:piece} on $(\fc,r)$, Theorem~\ref{th:H2} and~\eqref{eq:factsplit} with $x=P_2$ and $y=|\Omega_2(r)|$ give the formula of Corollary~\ref{cor:H2}~(b) for $r\in(\fc,\rho_2]$. For $r\in(\rho_2,\fa]$ we have $\rho_2\in(\fc,r)\cap\mathbb{T}$ and $\Omega_2$ is strictly increasing on $[\rho_2,r]$, and Lemma~\ref{lem:piece} on $(\rho_2,r)$ and Theorem~\ref{th:H2} give the formula of Corollary~\ref{cor:H2}~(b) for $r\in(\rho_2,\fa]$. For $r=\fa$ this formula reads
\begin{equation}\label{eq:H2ata}
\begin{split}
(\#\mathscr{H}_2)_{\fa}&=k+\CardZ((P_2-|\Omega_2(\rho_2)|,P_2+|\Omega_2(\rho_2)|))\\
&\quad+\mathbbm{1}_{\{P_2+\Omega_2(\rho_2) \textrm{ is an integer}\}}+\mathbbm{1}_{\{P_2-\Omega_2(\rho_2) \textrm{ is an integer}\}}\\
&\quad+\CardZ\left(\left(P_2-|\Omega_2(\rho_2)|,P_2+\tfrac{n-k}{2}\right)\right)+\CardZ\left(\left(P_2-\tfrac{n-k}{2},P_2+|\Omega_2(\rho_2)|\right)\right).
\end{split}
\end{equation}
By~\eqref{eq:factincl}, the sum of the last two terms on the right-hand side of~\eqref{eq:H2ata} is equal to
\[
\CardZ\left(\left(P_2-\tfrac{n-k}{2},P_2+\tfrac{n-k}{2}\right)\right)+\CardZ((P_2-|\Omega_2(\rho_2)|,P_2+|\Omega_2(\rho_2)|)),
\]
and~\eqref{eq:factL} with $x=P_2$ and $L=n-k$ together with Theorem~\ref{th:H2} for $r\in(\fa,\infty)$ yield~\eqref{eq:totalH2dip}.
\qedw

\subsection{Proof of Corollary~\ref{cor:H2gap}}\label{sec:prH2gap}
Assume that $\mathbb{T}$ has shape (ii) or shape (iii), and recall that $\fb_1=\fb_2=\fb$ in shape (ii). By Lemma~\ref{lem:deriH2} we have $\rho_2=\fb$ in shape (ii) and $\fb_1<\rho_2<\fb_2$ in shape (iii). Hence $f_2(r)<0$ for all $r\in(\fc,\fb_1)$ and $f_2(r)>0$ for all $r\in(\fb_2,\fa)$, and by Lemma~\ref{lem:deriH2} and~\eqref{eq:omega2ext} the function $\Omega_2$ is strictly decreasing on $[\fc,\fb_1]$, with $\Omega_2(\fc)=0$ and $\Omega_2(\fb_1)=-\frac{m+k}{2}$, and strictly increasing on $[\fb_2,\fa]$, with $\Omega_2(\fb_2)=-\frac{m+k}{2}$ and $\Omega_2(\fa)=\frac{n-k}{2}$.

(a) Let $r\in(\fc,\fb_1]$. Then $D(r)=0$, and the claim follows as in the proof of Corollary~\ref{cor:H2}~(b) for $r\in(\fc,\rho_2]$. In particular, for $r=\fb_1$, Theorem~\ref{th:H2} and~\eqref{eq:factL} with $x=P_2$ and $L=m+k$ give
\begin{equation}\label{eq:H2atb}
\begin{split}
k+\mathbbm{1}_{\{P_2 \textrm{ is an integer}\}}+N_2(\fb_1)&=k+\CardZ\left(\left(P_2-\tfrac{m+k}{2},P_2+\tfrac{m+k}{2}\right)\right)\\
&=2k+m-\mathbbm{1}_{\{P_2+\frac{m+k}{2} \textrm{ is an integer}\}}.
\end{split}
\end{equation}

(b) Let $r\in(\fb_1,\fb_2]$ in shape (iii). Then $N_2(r)=N_2(\fb_1)$ and $D(r)=1$, and Theorem~\ref{th:H2} and~\eqref{eq:H2atb} give $(\#\mathscr{H}_2)_r=2k+m$.

(c) Let $r\in(\fb_2,\fa]$. Lemma~\ref{lem:piece} on $(\fb_2,r)$ gives
\[
N_2(r)=N_2(\fb_1)+\CardZ\left(\left(P_2-\tfrac{m+k}{2},P_2+\Omega_2(r)\right)\right)+\CardZ\left(\left(P_2-\Omega_2(r),P_2+\tfrac{m+k}{2}\right)\right),
\]
and Theorem~\ref{th:H2} and~\eqref{eq:H2atb} yield~(c).

(d) By~\eqref{eq:factL} and~\eqref{eq:factincl} we have
\[
\begin{split}
&\CardZ\left(\left(P_2-\tfrac{m+k}{2},P_2+\tfrac{n-k}{2}\right)\right)+\CardZ\left(\left(P_2-\tfrac{n-k}{2},P_2+\tfrac{m+k}{2}\right)\right)\\
&\qquad=\CardZ\left(\left(P_2-\tfrac{n-k}{2},P_2+\tfrac{n-k}{2}\right)\right)+\CardZ\left(\left(P_2-\tfrac{m+k}{2},P_2+\tfrac{m+k}{2}\right)\right)\\
&\qquad=n+m-\mathbbm{1}_{\{P_2+\frac{n-k}{2} \textrm{ is an integer}\}}-\mathbbm{1}_{\{P_2+\frac{m+k}{2} \textrm{ is an integer}\}}.
\end{split}
\]
Hence~(c) with $r=\fa$ and Theorem~\ref{th:H2} for $r\in(\fa,\infty)$ show that the total number of roots of~\eqref{eq:H2} is equal to
\[
n+2m+2k+(D(\fa)-2)\,\mathbbm{1}_{\{P_2+\frac{m+k}{2} \textrm{ is an integer}\}},
\]
which is~(d), since $D(\fa)=1$ in shape (ii) and $D(\fa)=2$ in shape (iii).
\qedw

\subsection{Proof of Corollary~\ref{cor:totalH2}}\label{sec:prtotalH2}
Assume first that $\gc(n-k,m+k)=1$. If $\mathbb{T}=(\fc,\fa)$ and $\rho_2\leq\fc$, then the total number of roots of~\eqref{eq:H2} is equal to $n$ by Corollary~\ref{cor:H2}~(a). If $\mathbb{T}=(\fc,\fa)$ and $\rho_2>\fc$, then the total number of roots is given in~\eqref{eq:totalH2dip}, which is at least $n$. Since $w_1(\rho_2)>0$ and $w_2(\rho_2)<\pi$, \eqref{eq:defomega2} gives $\Omega_2(\rho_2)>-\frac{m+k}{2}$, and $\Omega_2(\rho_2)<0$ by the proof of Corollary~\ref{cor:H2}~(b). Hence the closed interval
\[
[P_2-|\Omega_2(\rho_2)|,P_2+|\Omega_2(\rho_2)|]
\]
has length less than $m+k$, so that it contains at most $m+k$ integers. The number given in~\eqref{eq:totalH2dip} is at most $n$ plus twice the number of integers in this closed interval, that is, at most $n+2m+2k$. In shapes (ii) and (iii), Corollary~\ref{cor:H2gap}~(d) shows that the total number of roots is equal to $n+2m+2k$ or to $n+2m+2k-1$.

Assume now that $d>1$, where $d=\gc(n-k,m+k)$ is given in Proposition~\ref{prop:gcd}. By Proposition~\ref{prop:gcd}, the total number of roots of~\eqref{eq:H2} is equal to $k+d\,\frac{n-k}{d}=n$ when $\mathbb{T}=(\fc,\fa)$ and $\rho_2\leq\fc$, it is equal to
\[
\begin{split}
&n+2d\,\CardZ\left(\left(\tfrac{P_2-|\Omega_2(\rho_2)|}{d},\tfrac{P_2+|\Omega_2(\rho_2)|}{d}\right)\right)\\
&\quad+d\,\mathbbm{1}_{\{\frac{1}{d}(P_2+\Omega_2(\rho_2)) \textrm{ is an integer}\}}+d\,\mathbbm{1}_{\{\frac{1}{d}(P_2-\Omega_2(\rho_2)) \textrm{ is an integer}\}}
\end{split}
\]
when $\mathbb{T}=(\fc,\fa)$ and $\rho_2>\fc$, it is equal to $n+2m+2k$ in shape (iii), and it is equal to $n+2m+2k$ or to $n+2m+2k-d$ in shape (ii). When $\mathbb{T}=(\fc,\fa)$ and $\rho_2>\fc$, the closed interval with endpoints $\frac{1}{d}(P_2-|\Omega_2(\rho_2)|)$ and $\frac{1}{d}(P_2+|\Omega_2(\rho_2)|)$ has length less than $\frac{m+k}{d}$, so that it contains at most $\frac{m+k}{d}$ integers, and the total number of roots is at most $n+2m+2k$. Since $d\leq m+k$, in all the cases the total number of roots is at least $n$ and at most $n+2m+2k$.
For the attainment, let $A,C\ne0$. If
\[
0<|B|<\min\left\{\frac{|C|}{2}\left(\frac{|C|}{2|A|}\right)^{-\frac{m-k}{n-k}},\frac{(n-k)|A|}{m+k}\left(\frac{|C|}{2|A|}\right)^{\frac{n-m}{n-k}}\right\},
\]
then $\mathscr{C}$ is positive at $(|C|/(2|A|))^{1/(n-k)}$, so $(|C|/(2|A|))^{1/(n-k)}<\fc$. Thus $(n-k)|A|\fc^{n-m}>(m+k)|B|$. Lemma~\ref{lem:deriH2} gives $\rho_2\leq\fc$ and excludes shapes (ii) and (iii). Corollary~\ref{cor:H2}~(a) and Proposition~\ref{prop:gcd} give $n$ roots. If $|B|>|A|+|C|$, then $\mathscr B(1)>0$, so shape (iii) holds. Corollary~\ref{cor:H2gap}~(d) and Proposition~\ref{prop:gcd} give $n+2m+2k$ roots. Neither condition involves the arguments of the coefficients.

Finally, the identity in~\eqref{eq:wilmH2} follows by expanding its right-hand side. Since $m>k\geq 1$ and $n>m$, we have $m\geq 2$, $n-m-1\geq 0$ and $m-1-k\geq 0$. Hence the three terms on the right-hand side of~\eqref{eq:wilmH2} are non-negative, and they vanish simultaneously if and only if $m=2$, $n=3$ and $k=1$.
\qedw

\section{Proofs of the results for \texorpdfstring{$\mathscr{H}_3$}{H3}}\label{sec:proofsH3}
In Section~\ref{sec:proofsH3} we prove the results of Subsection~\ref{sub:H3} for the harmonic trinomial~\eqref{eq:H3}. We follow the steps of Section~\ref{sec:proofsH2}, with Lemma~\ref{lem:pivH3} and Lemma~\ref{lem:deriH3} in place of Lemma~\ref{lem:pivH2} and Lemma~\ref{lem:deriH2}. The derivative of $\Omega_3$ has the sign of the function $f_3$, which can have two positive roots, as in the case of $f_1$. Lemma~\ref{lem:f3sign} locates these roots with respect to the radii $\fb$, $\fb_1$ and $\fb_2$. The total number of roots for every shape of $\mathbb{T}$ requires a longer computation, which is given in Subsection~\ref{sec:totalH3}. At the end of Section~\ref{sec:proofsH3} we prove Proposition~\ref{prop:gcd}, which concerns the three families.

\subsection{Computations of the pivot terms for \texorpdfstring{$\mathscr{H}_3$}{H3}}\label{sec:pivH3}
For the harmonic trinomial~\eqref{eq:H3} we define the pivot terms
\begin{equation}\label{eq:defP3}
P_3:= \frac{(n+k)(\beta-\gamma - \pi)+(m-k)(\alpha -\gamma - \pi) }{2\pi}
\end{equation}
and
\begin{equation}\label{eq:defomega3}
\Omega_3(r):= \frac{(n+k)w_1(r) - (m-k)w_2(r)}{2\pi}, \quad r\in \mathbb{T}.
\end{equation}

\begin{lemma}\label{lem:pivH3}
Assume Hypothesis~\ref{hyp:standing}. Let $\z_0=re^{\ii\phi}$ be a non-zero root of~\eqref{eq:H3} with $r>0$ and $\phi\in\mathbb{R}$. Then $r\in\overline{\mathbb{T}}$ and there exists $\varepsilon\in\{-1,1\}$ such that
\begin{equation}\label{eq:typeH3}
\alpha-\gamma-(n+k)\phi\equiv\pi-\varepsilon w_2(r)\quad\textrm{ and }\quad\beta-\gamma+(m-k)\phi\equiv\pi+\varepsilon w_1(r).
\end{equation}
In particular, $P_3-\varepsilon\Omega_3(r)$ is an integer. If in addition $\gc(n+k,m-k)=1$, then for each $r\in\mathbb{T}$ and $\varepsilon\in\{-1,1\}$ such that $P_3-\varepsilon\Omega_3(r)$ is an integer, there is exactly one root $re^{\ii\phi}$ of~\eqref{eq:H3} that satisfies~\eqref{eq:typeH3}.
\end{lemma}

\begin{proof}
Dividing $\mathscr{H}_3(re^{\ii\phi})$ by $r^ke^{\ii(\gamma+k\phi)}$ shows that $re^{\ii\phi}$ is a root if and only if
\[
|A|r^{n-k}e^{\ii(\alpha-\gamma-(n+k)\phi)}+|B|r^{m-k}e^{\ii(\beta-\gamma+(m-k)\phi)}+|C|=0.
\]
By Lemma~\ref{lem:triangle} and Lemma~\ref{lem:nosol} this holds if and only if $r\in\overline{\mathbb{T}}$ and \eqref{eq:typeH3} holds for some $\varepsilon\in\{-1,1\}$. Multiplying the first congruence in~\eqref{eq:typeH3} by $m-k$, the second one by $n+k$ and adding, we obtain
\[
(m-k)(\alpha-\gamma-\pi)+(n+k)(\beta-\gamma-\pi)\equiv\varepsilon\big((n+k)w_1(r)-(m-k)w_2(r)\big),
\]
that is, $P_3-\varepsilon\Omega_3(r)$ is an integer. For the second part, the congruences~\eqref{eq:typeH3} read $(n+k)\phi\equiv-\pi+\varepsilon w_2(r)+(\alpha-\gamma)$ and $(m-k)\phi\equiv\pi+\varepsilon w_1(r)-(\beta-\gamma)$. A direct computation gives
\[
\begin{split}
&(m-k)\big(-\pi+\varepsilon w_2(r)+(\alpha-\gamma)\big)-(n+k)\big(\pi+\varepsilon w_1(r)-(\beta-\gamma)\big)\\
&\qquad=2\pi\big(P_3-\varepsilon\Omega_3(r)\big)\in2\pi\mathbb{Z},
\end{split}
\]
and Lemma~\ref{lem:congr}~(a) with $p=n+k$ and $q=m-k$ gives exactly one solution $\phi$ modulo $2\pi$.
\end{proof}

\begin{lemma}\label{lem:deriH3}
Assume Hypothesis~\ref{hyp:standing}. For all $r\in\mathbb{T}$ it follows that
\[
\tfrac{\ud}{\ud r}\Omega_3(r)
=
\frac{f_3(r)}{4\pi r\Delta(r)},
\]
where $\Delta(r)$ is defined in Subsection~\ref{sub:main} and
\[
f_3(r)
=
(n^2-mk)|A|^2r^{2(n-k)}
-m(m-k)|B|^2r^{2(m-k)}
+k(m-k)|C|^2,\quad r\in[0,\infty).
\]
Moreover, $f_3$ has at most two positive roots, counted with multiplicity.
\end{lemma}

\begin{proof}
By Lemma~\ref{lem:angles}, $4r\Delta(r)\big((n+k)\tfrac{\ud}{\ud r}w_1(r)-(m-k)\tfrac{\ud}{\ud r}w_2(r)\big)$ is a linear combination of $|A|^2r^{2(n-k)}$, $|B|^2r^{2(m-k)}$ and $|C|^2$ with coefficients
\[
\begin{split}
(n+k)(2n-m-k)-(m-k)(k-n)&=2(n^2-mk),\\
(n+k)(k-m)-(m-k)(2m-n-k)&=-2m(m-k),\\
(n+k)(m-k)-(m-k)(n-k)&=2k(m-k).
\end{split}
\]
Dividing by $2\pi$ we obtain the formula for $\tfrac{\ud}{\ud r}\Omega_3(r)$. Since $n^2-mk>0$, the coefficients of $f_3$ have exactly two changes of sign, and the claim on the positive roots of $f_3$ follows from Descartes' rule of signs.
\end{proof}

\begin{lemma}[The sign of the function $f_3$]\label{lem:f3sign}
Assume Hypothesis~\ref{hyp:standing}. Let
\[
r_{3,*}:=\left(\frac{m(m-k)^2|B|^2}{(n-k)(n^2-mk)|A|^2}\right)^{\frac{1}{2(n-m)}}.
\]
Then $f_3$ is strictly decreasing on $[0,r_{3,*}]$ and strictly increasing on $[r_{3,*},\infty)$, and $f_3(0)=k(m-k)|C|^2>0$. If $f_3(r_{3,*})\geq 0$, then $f_3(r)>0$ for all $r\in[0,\infty)\setminus\{r_{3,*}\}$. If $f_3(r_{3,*})<0$, then $f_3$ has exactly two positive roots $\sigma_0<r_{3,*}<\sigma_1$, $f_3(r)<0$ for all $r\in(\sigma_0,\sigma_1)$ and $f_3(r)>0$ for all $r\in[0,\sigma_0)\cup(\sigma_1,\infty)$.
In addition, $r_{3,*}<r_0$, where $r_0$ is given in~\eqref{eq:r0b}, and $f_3(\fc)$ has the sign of $(n+k)|A|\fc^{n-m}-(m-k)|B|$. In shape (ii) we have $f_3(r_{3,*})<0$ and $\sigma_1=\fb$. In shape (iii) we have $f_3(r_{3,*})<0$ and $\sigma_0<\fb_1<\sigma_1<\fb_2$.
\end{lemma}

\begin{proof}
For all $r>0$ we have
\[
\tfrac{\ud}{\ud r}f_3(r)=2r^{2(m-k)-1}\left((n-k)(n^2-mk)|A|^2r^{2(n-m)}-m(m-k)^2|B|^2\right),
\]
and $n^2-mk>0$, so $\tfrac{\ud}{\ud r}f_3(r)$ is negative on $(0,r_{3,*})$ and positive on $(r_{3,*},\infty)$. The claims on the sign and on the roots of $f_3$ follow from the Intermediate Value Theorem. By~\eqref{eq:r0b} we have
\[
r_{3,*}^{2(n-m)}=\frac{m(n-k)}{n^2-mk}\,r_0^{2(n-m)}<r_0^{2(n-m)},
\]
since $m(n-k)<n^2-mk$. Since $|C|=|A|\fc^{n-k}+|B|\fc^{m-k}$, a direct computation gives
\[
f_3(\fc)=\fc^{2(m-k)}\big((n+k)|A|\fc^{n-m}-(m-k)|B|\big)\big((n-k)|A|\fc^{n-m}+(m-k)|B|\big).
\]
For $s\in\{\fb,\fb_1,\fb_2\}$ we have $|C|=|B|s^{m-k}-|A|s^{n-k}$, and a direct computation gives
\[
f_3(s)=s^{2(m-k)}\big((n-k)|A|s^{n-m}-(m-k)|B|\big)\big((n+k)|A|s^{n-m}+(m-k)|B|\big),
\]
which is negative for $s<r_0$, zero for $s=r_0$ and positive for $s>r_0$. In shape (ii) we obtain $f_3(\fb)=0$ with $\fb=r_0>r_{3,*}$, hence $f_3(r_{3,*})<0$ and $\sigma_1=\fb$. In shape (iii) we obtain $f_3(\fb_1)<0$, hence $f_3(r_{3,*})<0$ and $\sigma_0<\fb_1<\sigma_1$, and $f_3(\fb_2)>0$ with $\fb_2>r_0>r_{3,*}$, hence $\sigma_1<\fb_2$.
\end{proof}

\subsection{Proof of Theorem~\ref{th:H3}}\label{sec:prH3}
Assume that $\gc(n+k,m-k)=1$. We argue as in Subsection~\ref{sec:degH2} and Subsection~\ref{sec:prH2}, with $P_3$, $\Omega_3$ and $N_3$ in place of $P_2$, $\Omega_2$ and $N_2$, with Lemma~\ref{lem:pivH3} and~\eqref{eq:omega3ext} in place of Lemma~\ref{lem:pivH2} and~\eqref{eq:omega2ext}, and with $p=n+k$ and $q=m-k$ in Lemma~\ref{lem:congr}. For $s\in\overline{\mathbb{T}}\setminus\mathbb{T}$ we obtain that $\mathscr{H}_3$ has a root of modulus $s$ if and only if $P_3+\Omega_3(s)$ is an integer, and in this case this root is unique.

Let $r\in(\fc,\fa]$. The number of non-zero roots with modulus in $(\fc,r)\cap\mathbb{T}$ is $N_3(r)$. By~\eqref{eq:omega3ext}, there is a root of modulus $\fc$ if and only if $P_3$ is an integer, and the number of roots with modulus in $\{\fb,\fb_1,\fb_2\}\cap(0,r)$ is $D(r)\,\mathbbm{1}_{\{P_3+\frac{m-k}{2} \textrm{ is an integer}\}}$. Since the root $\z=0$ is counted $k$ times, this proves~\eqref{eq:countH3}. The number $N_3(r)$ is finite by Lemma~\ref{lem:piece}, since by Lemma~\ref{lem:deriH3} and Lemma~\ref{lem:f3sign} the set $\mathbb{T}$ with the roots of $f_3$ removed is the union of at most four open intervals, and $\Omega_3$ is continuous and strictly monotone on the closure of each of them. Each root of $f_3$ in $\mathbb{T}$ contributes at most two pairs.

Finally, let $r\in(\fa,\infty)$. Since $\Omega_3(\fa)=\frac{n+k}{2}$, there is a root of modulus $\fa$ if and only if $P_3+\frac{n+k}{2}$ is an integer, and there is no root of larger modulus by Lemma~\ref{lem:nosol}.
\qedw

\subsection{Proof of Corollary~\ref{cor:H3}}\label{sec:prcorH3}
Assume that $\mathbb{T}=(\fc,\fa)$ and $f_3(r)\geq 0$ for all $r\in\mathbb{T}$. Since $f_3$ has at most two positive roots, $\Omega_3$ is strictly increasing on $[\fc,\fa]$, with $\Omega_3(\fc)=0$ and $\Omega_3(\fa)=\frac{n+k}{2}$. Then the proof of Theorem~\ref{th:H1} applies with $P_1$ and $\Omega_1$ replaced by $P_3$ and $\Omega_3$, and gives the formula and the total number $k+(n+k)=n+2k$ of roots. If $f_3(r_{3,*})\geq 0$, then $f_3(r)\geq 0$ for all $r\in[0,\infty)$ by Lemma~\ref{lem:f3sign}.
\qedw

\subsection{Proof of Proposition~\ref{prop:gcd}}\label{sec:prgcd}
Let $j\in\{1,2,3\}$ and let $d$ be given in the row $j$ of the table in Proposition~\ref{prop:gcd}. For $s\in\mathbb{T}$ and $\varepsilon\in\{-1,1\}$, the roots $se^{\ii\phi}$ of $\mathscr{H}_j$ that correspond to $\varepsilon$ are given by the solutions $\phi$ of the system~\eqref{eq:typeH2} for $j=2$,~\eqref{eq:typeH3} for $j=3$ and~\eqref{eq:type} for $j=1$. After negating the second congruence for $j=2$ or the first for $j=3$, each of these systems has the form considered in Lemma~\ref{lem:congr}. With Lemma~\ref{lem:congr}~(b) in place of Lemma~\ref{lem:congr}~(a), the proofs of Proposition~\ref{prop:dosH1}, Lemma~\ref{lem:pivH2} and Lemma~\ref{lem:pivH3} show that the number of roots of $\mathscr{H}_j$ of modulus $s$ equals, after relabeling the signs if necessary, $d$ times the number of signs $\varepsilon\in\{-1,1\}$ for which $(P_j+\varepsilon\Omega_j(s))/d$ is an integer. In the same way, the proof of Lemma~\ref{lem:degen}, Subsection~\ref{sec:degH2} and Subsection~\ref{sec:prH3} show that for $s\in\overline{\mathbb{T}}\setminus\mathbb{T}$ the harmonic trinomial $\mathscr{H}_j$ has exactly $d$ roots of modulus $s$ when $(P_j+\Omega_j(s))/d$ is an integer, and none otherwise. Indeed, $2\Omega_j(s)/d$ is an integer at these endpoints, so either sign gives the same test. The multiplicity $k$ of the origin and the number $D(r)$ of radii do not depend on $d$. Hence Theorem~\ref{th:H1general}, Theorem~\ref{th:H2} and Theorem~\ref{th:H3} hold with the modifications~(i)--(iii).

The remaining results in the table are deduced from these three theorems with Lemma~\ref{lem:piece}, which applies with $P=P_j/d$ and $\Omega=\Omega_j/d$, with~\eqref{eq:factL} applied to $x=P_j/d$ and the length $L/d$, where $L$ is one of the two positive integers whose greatest common divisor is $d$, and with~\eqref{eq:factsplit},~\eqref{eq:factincl} and~\eqref{eq:factpoint}, which do not depend on $d$. For such an $L$, this application of~\eqref{eq:factL} shows that $d$ times the number of integers in the open interval with endpoints $\frac{1}{d}(P_j-\frac{L}{2})$ and $\frac{1}{d}(P_j+\frac{L}{2})$, plus $d$ when $\frac{1}{d}(P_j+\frac{L}{2})$ is an integer, is equal to $L$. Hence the numbers obtained from~\eqref{eq:factL}, which are those in the last column of the table, are not modified, and an indicator that is subtracted from one of them is multiplied by $d$. In particular, for $j=1$ and $L=m+k$ the number $k+(L-1)=2k+m-1$ becomes $k+(L-d)=2k+m-d$.
\qedw

\section{Proofs of Theorem~\ref{th:wilmshurst}, Corollary~\ref{cor:uniform} and Theorem~\ref{th:maxima}}\label{sec:wilmshurst}
The proof of Theorem~\ref{th:wilmshurst} relies on Corollary~\ref{cor:totalH1}, Corollary~\ref{cor:totalH2} and Theorem~\ref{th:H3}, and on two bounds for the pivot terms $\Omega_1$ and $\Omega_3$ at the radii at which $f_1$ and $f_3$ are not positive, see Lemma~\ref{lem:windowH1} and Lemma~\ref{lem:windowH3}.

\subsection{Bounds for the pivot terms}
For $r\in\mathbb{T}$ the triangle with side lengths $|A|r^{n-k}$, $|B|r^{m-k}$ and $|C|$ has the interior angles $w_1(r)$, $w_2(r)$ and $\pi-w_1(r)-w_2(r)$, which are opposite to the sides of lengths $|A|r^{n-k}$, $|B|r^{m-k}$ and $|C|$, respectively. In particular, $w_1(r)+w_2(r)<\pi$. The Law of Sines and the Law of Cosines give
\begin{equation}\label{eq:sines}
|A|r^{n-k}\sin(w_2(r))=|B|r^{m-k}\sin(w_1(r))
\end{equation}
and
\begin{equation}\label{eq:cosC}
|C|^2=|A|^2r^{2(n-k)}+|B|^2r^{2(m-k)}+2|A||B|r^{n+m-2k}\cos(w_1(r)+w_2(r))
\end{equation}
for all $r\in\mathbb{T}$.

\begin{lemma}[A comparison of sines]\label{lem:sine}
Let $a\in(0,1)$, $u\in(0,\pi)$ and $t\in(0,u]$ be such that $\sin(t)\leq a\sin(u)$. Then $t<au$.
\end{lemma}

\begin{proof}
The sine function is strictly concave on $[0,\pi]$ and it vanishes at zero. Hence $\sin(au)>a\sin(u)$, and
the sine function is larger than or equal to $\min\{\sin(au),\sin(u)\}$ on $[au,u]$.
Since $\sin(u)>0$ and $a<1$, we also have $\sin(u)>a\sin(u)$. Therefore the sine function is larger than $a\sin(u)$ on $[au,u]$, and the assumption $\sin(t)\leq a\sin(u)$ yields $t\notin[au,u]$, that is, $t<au$.
\end{proof}

\begin{lemma}[Bounds for $\Omega_1$ when $f_1(r)\leq 0$]\label{lem:windowH1}
Assume Hypothesis~\ref{hyp:standing}. Let $\kappa_1$ be given in~\eqref{eq:kappa1}. Then $0<\kappa_1<\frac{k}{2}$. Moreover, for all $r\in\mathbb{T}$ such that $f_1(r)\leq 0$ it follows that
\begin{equation}\label{eq:windowH1}
\frac{m+k}{2}-\kappa_1<\Omega_1(r)<\frac{m+k}{2}.
\end{equation}
\end{lemma}

\begin{proof}
Note that
\[
nm-k^2-k(n-m)=(n+k)(m-k)>0,
\]
so that $\frac{k(n-m)}{nm-k^2}\in(0,1)$ and $0<\vartheta_1<\pi/2$. Since the sine function is concave on $[0,\frac{\pi}{2}]$, we have $\sin(t)\geq\frac{2t}{\pi}$ for all $t\in[0,\frac{\pi}{2}]$, that is, $\arcsin(x)\leq\frac{\pi x}{2}$ for all $x\in[0,1]$. Hence
\[
\frac{(m+k)\vartheta_1}{2\pi}\leq\frac{k(m+k)(n-m)}{4(nm-k^2)}<\frac{k}{2},
\]
where the last inequality follows from
\[
2(nm-k^2)-(m+k)(n-m)=(m-k)(n+m+2k)>0.
\]

To estimate $\kappa_1$, we consider the function
\begin{equation}\label{eq:kappafun}
t\mapsto(m+k)t-(n-m)\arctan\left(\frac{a_1\sin(t)}{1-a_1\cos(t)}\right),\qquad t\in[0,\vartheta_1].
\end{equation}
Since $0<a_1<1$, the denominator is positive, and the derivative of~\eqref{eq:kappafun} is equal to
\[
m+k-(n-m)\frac{a_1(\cos(t)-a_1)}{1-2a_1\cos(t)+a_1^2}
\geq m+k-(n-m)\frac{a_1}{1-a_1}=2k.
\]
Indeed, after multiplication by the positive denominators the inequality reduces to $(1+a_1)(1-\cos(t))\geq0$. Hence the function~\eqref{eq:kappafun} is strictly increasing. It vanishes at $0$ and its value at $\vartheta_1$ is $2\pi\kappa_1$, so that
\[
0<2\pi\kappa_1<(m+k)\vartheta_1<\pi k.
\]

Let $r\in\mathbb{T}$ be such that $f_1(r)\leq 0$. We first prove the upper bound in~\eqref{eq:windowH1}. Since $\mathscr{A}(r)<0$ and $\mathscr{B}(r)<0$, the identity~\eqref{eq:twofactor} gives
\[
\big((n-k)|A|r^{n-k}-(m-k)|B|r^{m-k}\big)\big((n+k)|A|r^{n-k}-(m+k)|B|r^{m-k}\big)<0.
\]
If $(n+k)|A|r^{n-k}\geq(m+k)|B|r^{m-k}$, then $(m+k)(n-k)>(m-k)(n+k)$ yields
\[
(n-k)|A|r^{n-k}>(m-k)|B|r^{m-k},
\]
and the product of the two factors is non-negative, which is a contradiction. Hence
\[
(n+k)|A|r^{n-k}<(m+k)|B|r^{m-k},
\]
and~\eqref{eq:sines} gives
\[
(n+k)\sin(w_1(r))<(m+k)\sin(w_2(r))=(m+k)\sin(\pi-w_2(r)).
\]
Since $0<w_1(r)<\pi-w_2(r)<\pi$, Lemma~\ref{lem:sine} with $a=\frac{m+k}{n+k}$, $u=\pi-w_2(r)$ and $t=w_1(r)$ yields
\[
(n+k)w_1(r)<(m+k)(\pi-w_2(r)),
\]
which is $\Omega_1(r)<\frac{m+k}{2}$ by~\eqref{eq:defomega1}.

We now prove the lower bound in~\eqref{eq:windowH1}. Inserting~\eqref{eq:cosC} into~\eqref{ec:rdef} we obtain
\begin{equation}\label{eq:f1angle}
\begin{split}
f_1(r)&=(n^2-k^2)|A|^2r^{2(n-k)}+(m^2-k^2)|B|^2r^{2(m-k)}\\
&\quad+2(nm-k^2)|A||B|r^{n+m-2k}\cos(w_1(r)+w_2(r)).
\end{split}
\end{equation}
The sum of the first two terms on the right-hand side of~\eqref{eq:f1angle} is at least
\[
2\sqrt{(n^2-k^2)(m^2-k^2)}\,|A||B|r^{n+m-2k}.
\]
Since $f_1(r)\leq 0$, we obtain
\[
\cos(w_1(r)+w_2(r))\leq-\frac{\sqrt{(n^2-k^2)(m^2-k^2)}}{nm-k^2}=-\cos\left(\vartheta_1\right)=\cos\left(\pi-\vartheta_1\right),
\]
where we use~\eqref{eq:kappa1} and the identity
\[
(nm-k^2)^2-(n^2-k^2)(m^2-k^2)=k^2(n-m)^2.
\]
The cosine function is strictly decreasing on $[0,\pi]$, and both $w_1(r)+w_2(r)$ and $\pi-\vartheta_1$ belong to $(0,\pi)$. Hence
\[
w_1(r)+w_2(r)\geq\pi-\vartheta_1,
\]
that is, $0<\pi-w_1(r)-w_2(r)\leq\vartheta_1$. The second factor in the product obtained from~\eqref{eq:twofactor} is negative, so the first is positive. By~\eqref{eq:sines},
\[
\sin(w_1(r))>a_1\sin(w_2(r))=a_1\sin\big(w_1(r)+(\pi-w_1(r)-w_2(r))\big).
\]
Also, $(n+k)|A|r^{n-k}<(m+k)|B|r^{m-k}$ gives $w_1(r)<w_2(r)$ and hence $w_1(r)<\pi/2$. Expanding the sine of the sum and dividing by $(1-a_1\cos(\pi-w_1(r)-w_2(r)))\cos(w_1(r))>0$ yields
\[
w_1(r)>\arctan\left(\frac{a_1\sin(\pi-w_1(r)-w_2(r))}{1-a_1\cos(\pi-w_1(r)-w_2(r))}\right).
\]
Keeping both terms in~\eqref{eq:defomega1}, we obtain
\[
\begin{split}
&2\pi\left(\frac{m+k}{2}-\Omega_1(r)\right)
=(m+k)(\pi-w_1(r)-w_2(r))-(n-m)w_1(r)\\
&\qquad<(m+k)(\pi-w_1(r)-w_2(r))-(n-m)\arctan\left(\frac{a_1\sin(\pi-w_1(r)-w_2(r))}{1-a_1\cos(\pi-w_1(r)-w_2(r))}\right)\leq 2\pi\kappa_1,
\end{split}
\]
where the last inequality holds since the function~\eqref{eq:kappafun} is increasing. This proves the lower bound in~\eqref{eq:windowH1}.
\end{proof}

\begin{lemma}[Bounds for $\Omega_3$ when $f_3(r)\leq 0$]\label{lem:windowH3}
Assume Hypothesis~\ref{hyp:standing}. Let $\kappa_3$ be given in~\eqref{eq:kappa3}, let $r_0$ be given in~\eqref{eq:r0b} and let $f_3$ be given in Lemma~\ref{lem:deriH3}. For all $r\in\mathbb{T}$ it follows that
\begin{equation}\label{eq:rangeH3}
-\frac{m-k}{2}<\Omega_3(r)<\frac{n+k}{2}.
\end{equation}
Moreover, for all $r\in\mathbb{T}$ such that $f_3(r)\leq 0$ it follows that $r<r_0$ and $\Omega_3(r)<\kappa_3<\frac{k(m-k)}{2(n-k)}$.
\end{lemma}

\begin{proof}
For all $r\in\mathbb{T}$ we have $w_1(r)\in(0,\pi)$ and $w_2(r)\in(0,\pi)$, and~\eqref{eq:defomega3} gives~\eqref{eq:rangeH3}. By~\eqref{eq:defABC} we have
\[
\mathscr{A}(r)\mathscr{B}(r)=|C|^2-\big(|A|r^{n-k}-|B|r^{m-k}\big)^2
\]
for all $r\geq 0$, and a direct computation gives
\begin{equation}\label{eq:twofactorH3}
\begin{split}
f_3(r)&=\big((n-k)|A|r^{n-k}-(m-k)|B|r^{m-k}\big)\big((n+k)|A|r^{n-k}+(m-k)|B|r^{m-k}\big)\\
&\quad+k(m-k)\mathscr{A}(r)\mathscr{B}(r)
\end{split}
\end{equation}
for all $r\geq 0$. Let $r\in\mathbb{T}$ be such that $f_3(r)\leq 0$. Since $\mathscr{A}(r)<0$ and $\mathscr{B}(r)<0$, the identity~\eqref{eq:twofactorH3} gives
\[
(n-k)|A|r^{n-k}<(m-k)|B|r^{m-k},
\]
which is $r<r_0$ by~\eqref{eq:r0b}. Since $n-k>m-k$, we obtain $|A|r^{n-k}<|B|r^{m-k}$, and then $w_1(r)<w_2(r)$, because in a triangle the smaller of two sides is opposite to the smaller of the two corresponding angles. By~\eqref{eq:sines} we have
\[
(n-k)\sin(w_1(r))<(m-k)\sin(w_2(r)),
\]
and Lemma~\ref{lem:sine} with $a=\frac{m-k}{n-k}$, $u=w_2(r)$ and $t=w_1(r)$ yields $(n-k)w_1(r)<(m-k)w_2(r)$. Since $w_1(r)<w_2(r)$ and $w_1(r)+w_2(r)<\pi$, we have $0<w_1(r)<\pi/2$. The strict sine inequality gives
\[
w_1(r)<\arcsin\left(\frac{m-k}{n-k}\right).
\]
By~\eqref{eq:defomega3},
\[
2\pi\Omega_3(r)=(n+k)w_1(r)-(m-k)w_2(r)<2kw_1(r)<2\pi\kappa_3.
\]
Finally, $\arcsin(x)<\pi x/2$ for $0<x<1$ by strict concavity of the sine on $[0,\pi/2]$. Applying this inequality at $x=(m-k)/(n-k)$ gives the stated estimate for $\kappa_3$.
\end{proof}

\subsection{Proof of Theorem~\ref{th:wilmshurst}~(a)}
The inequalities $0<\kappa_1<\frac{k}{2}$ are proved in Lemma~\ref{lem:windowH1}. For all real numbers $x<y$ we have
\begin{equation}\label{eq:countlength}
\CardZ((x,y))\leq\lceil y-x\rceil.
\end{equation}
Indeed, when the interval $(x,y)$ contains at least one integer, the difference between the largest integer and the smallest integer in $(x,y)$ is equal to $\CardZ((x,y))-1$, and it is smaller than $y-x$, so that $\CardZ((x,y))<y-x+1$ and then $\CardZ((x,y))\leq\lceil y-x\rceil$. In addition, a translation by an integer preserves the number of integers of every bounded subset of $\mathbb{R}$. We also recall that the number of integers in a closed interval is equal to the number of integers in its interior plus the number of its endpoints that are integers.

We recall that $d=\gc(n+k,m+k)$. By Corollary~\ref{cor:totalH1} and Proposition~\ref{prop:gcd}, the total number of roots of~\eqref{eq:H11} is equal to $n+2k$ in case~(a) of Corollary~\ref{cor:totalH1}, and in cases~(b), (c) and~(d) of Corollary~\ref{cor:totalH1} it is obtained from the numbers given there by replacing each term $\CardZ((x,y))$ by $d\,\CardZ((\frac{x}{d},\frac{y}{d}))$ and each indicator function $\mathbbm{1}_{\{x \textrm{ is an integer}\}}$ by $d\,\mathbbm{1}_{\{\frac{x}{d} \textrm{ is an integer}\}}$. We consider the open interval
\begin{equation}\label{eq:windowint}
\left(\frac{1}{d}\left(P_1+\frac{m+k}{2}-\kappa_1\right),\frac{1}{d}\left(P_1+\frac{m+k}{2}+\kappa_1\right)\right),
\end{equation}
which has length $\frac{2\kappa_1}{d}$. We claim that in cases~(b), (c) and~(d) the total number of roots of~\eqref{eq:H11} is at most $n+2k$ plus $2d$ times the number of integers in the interval~\eqref{eq:windowint}. By~\eqref{eq:countlength}, this claim yields that the total number of roots of~\eqref{eq:H11} is at most the first number in~\eqref{eq:wilmH1}.

We prove the claim. In cases~(b), (c) and~(d) we have $s_1\in\mathbb{T}$ and $f_1(s_1)=0$, and in case~(b) we also have $s_0\in\mathbb{T}$ and $f_1(s_0)=0$. By Lemma~\ref{lem:windowH1}, for $s=s_1$, and for $s=s_0$ in case~(b), it follows that
\begin{equation}\label{eq:chainH1}
P_1+\frac{m+k}{2}-\kappa_1<P_1+\Omega_1(s)<P_1+\frac{m+k}{2}<P_1+m+k-\Omega_1(s)<P_1+\frac{m+k}{2}+\kappa_1.
\end{equation}

In case~(b) we have $\Omega_1(s_1)<\Omega_1(s_0)$, and the total number of roots is at most $n+2k$ plus $2d$ times the sum of the numbers of integers in the two closed intervals
\[
\left[\tfrac{1}{d}(P_1+\Omega_1(s_1)),\tfrac{1}{d}(P_1+\Omega_1(s_0))\right]\qquad\textrm{ and }\qquad\left[\tfrac{1}{d}(P_1-\Omega_1(s_0)),\tfrac{1}{d}(P_1-\Omega_1(s_1))\right].
\]
Since $\frac{m+k}{d}$ is an integer, the translation by $\frac{m+k}{d}$ shows that the second closed interval contains as many integers as the closed interval
\[
\left[\tfrac{1}{d}(P_1+m+k-\Omega_1(s_0)),\tfrac{1}{d}(P_1+m+k-\Omega_1(s_1))\right].
\]
By~\eqref{eq:chainH1}, this interval and the first closed interval are disjoint subsets of the interval~\eqref{eq:windowint}, which proves the claim in case~(b).

In cases~(c) and~(d), the total number of roots is at most $n+2k$ plus $2d$ times the sum of the numbers of integers in the two sets
\[
\left[\tfrac{1}{d}(P_1+\Omega_1(s_1)),\tfrac{1}{d}\left(P_1+\tfrac{m+k}{2}\right)\right)\qquad\textrm{ and }\qquad\left(\tfrac{1}{d}\left(P_1-\tfrac{m+k}{2}\right),\tfrac{1}{d}(P_1-\Omega_1(s_1))\right]
\]
and in the set $\{\frac{1}{d}(P_1+\frac{m+k}{2})\}$. By the same translation, the second set contains as many integers as the set
\[
\left(\tfrac{1}{d}\left(P_1+\tfrac{m+k}{2}\right),\tfrac{1}{d}(P_1+m+k-\Omega_1(s_1))\right].
\]
By~\eqref{eq:chainH1}, this set, the first set and the set $\{\frac{1}{d}(P_1+\frac{m+k}{2})\}$ are pairwise disjoint subsets of the interval~\eqref{eq:windowint}, which proves the claim in cases~(c) and~(d).

It remains to prove the last two inequalities in~\eqref{eq:wilmH1}. Since $2\kappa_1<k$, we have
\[
d\left\lceil\frac{2\kappa_1}{d}\right\rceil\leq d\left\lceil\frac{k}{d}\right\rceil\leq k+d-1.
\]
Since $d$ divides $(n+k)-(m+k)=n-m$, we have $d\leq n-m$. Since $m\geq k+1$, we obtain
\[
n+2k+2d\left\lceil\frac{2\kappa_1}{d}\right\rceil\leq n+2k+2(k+n-m-1)=3n+4k-2m-2\leq 3n+2k-4.
\]
Finally,
\[
k(k-1)+3n-2-(3n+2k-4)=(k-1)(k-2)\geq 0.
\]
\qedw

\subsection{The total number of roots of \texorpdfstring{$\mathscr{H}_3$}{H3}}\label{sec:totalH3}
Lemma~\ref{lem:totalH3} gives the total number of roots of~\eqref{eq:H3} for every shape of $\mathbb{T}$. We recall that $f_3$ and $r_{3,*}$ are given in Lemma~\ref{lem:deriH3} and Lemma~\ref{lem:f3sign}, that $\sigma_0<\sigma_1$ are the positive roots of $f_3$ when $f_3(r_{3,*})<0$, and that $D(\fa)$ is the number of elements of $\overline{\mathbb{T}}\setminus(\mathbb{T}\cup\{\fc,\fa\})$, see Theorem~\ref{th:H1general}.

\begin{lemma}[Total number of roots of $\mathscr{H}_3$]\label{lem:totalH3}
Assume Hypothesis~\ref{hyp:standing} and that $\gc(n+k,m-k)=1$. The total number of roots of~\eqref{eq:H3} is given as follows.
\begin{itemize}
\item[(a)] If $\mathbb{T}=(\fc,\fa)$ and $f_3(r)\geq 0$ for all $r\in\mathbb{T}$, then it is equal to $n+2k$.
\item[(b)] If $\mathbb{T}=(\fc,\fa)$ and $f_3$ takes negative values on $\mathbb{T}$, then $f_3(r_{3,*})<0$ and $\fc<\sigma_1<\fa$. If in addition $\sigma_0\leq\fc$, that is, $(n+k)|A|\fc^{n-m}\leq(m-k)|B|$, then $\Omega_3(\sigma_1)<0$ and the total number of roots is equal to
\begin{equation}\label{eq:totalH3b1}
\begin{split}
&n+2k+2\,\CardZ((P_3+\Omega_3(\sigma_1),P_3-\Omega_3(\sigma_1)))\\
&\quad+\mathbbm{1}_{\{P_3+\Omega_3(\sigma_1) \textrm{ is an integer}\}}+\mathbbm{1}_{\{P_3-\Omega_3(\sigma_1) \textrm{ is an integer}\}}.
\end{split}
\end{equation}
If instead $\fc<\sigma_0$, then $\Omega_3(\sigma_0)>0$, $\Omega_3(\sigma_1)<\Omega_3(\sigma_0)$ and the total number of roots is equal to
\begin{equation}\label{eq:totalH3b2}
\begin{split}
&n+2k+2\,\CardZ((P_3+\Omega_3(\sigma_1),P_3+\Omega_3(\sigma_0)))+2\,\CardZ((P_3-\Omega_3(\sigma_0),P_3-\Omega_3(\sigma_1)))\\
&\quad+\mathbbm{1}_{\{P_3+\Omega_3(\sigma_0) \textrm{ is an integer}\}}+\mathbbm{1}_{\{P_3-\Omega_3(\sigma_0) \textrm{ is an integer}\}}\\
&\quad+\mathbbm{1}_{\{P_3+\Omega_3(\sigma_1) \textrm{ is an integer}\}}+\mathbbm{1}_{\{P_3-\Omega_3(\sigma_1) \textrm{ is an integer}\}}.
\end{split}
\end{equation}
\item[(c)] If $\mathbb{T}$ has shape (ii) or shape (iii), then $f_3(r_{3,*})<0$ and $\sigma_0<\fb_1$, where $\fb_1=\fb$ in shape (ii). If in addition $\sigma_0\leq\fc$, that is, $(n+k)|A|\fc^{n-m}\leq(m-k)|B|$, then the total number of roots is equal to
\begin{equation}\label{eq:totalH3c1}
n+2m-(2-D(\fa))\,\mathbbm{1}_{\{P_3+\frac{m-k}{2} \textrm{ is an integer}\}},
\end{equation}
where $D(\fa)=1$ in shape (ii) and $D(\fa)=2$ in shape (iii). If instead $\fc<\sigma_0$, then $\Omega_3(\sigma_0)>0$ and the total number of roots is equal to the number~\eqref{eq:totalH3c1} plus
\begin{equation}\label{eq:totalH3c2}
2\,\CardZ((P_3-\Omega_3(\sigma_0),P_3+\Omega_3(\sigma_0)))+\mathbbm{1}_{\{P_3+\Omega_3(\sigma_0) \textrm{ is an integer}\}}+\mathbbm{1}_{\{P_3-\Omega_3(\sigma_0) \textrm{ is an integer}\}}.
\end{equation}
\end{itemize}
\end{lemma}

\begin{proof}
By Theorem~\ref{th:H3}, the total number of roots of~\eqref{eq:H3} is equal to
\begin{equation}\label{eq:totalH3gen}
k+\mathbbm{1}_{\{P_3 \textrm{ is an integer}\}}+N_3(\fa)+D(\fa)\,\mathbbm{1}_{\{P_3+\frac{m-k}{2} \textrm{ is an integer}\}}+\mathbbm{1}_{\{P_3+\frac{n+k}{2} \textrm{ is an integer}\}}.
\end{equation}
We compute $N_3(\fa)$ with Lemma~\ref{lem:piece}, applied with $P=P_3$ and $\Omega=\Omega_3$, on each interval of strict monotonicity of $\Omega_3$. We recall that $\Omega_3(\fc)=0$ and $\Omega_3(\fa)=\frac{n+k}{2}$, see~\eqref{eq:omega3ext}. In addition to~\eqref{eq:factsplit} and~\eqref{eq:factincl}, we use that
\begin{equation}\label{eq:factpoint}
\CardZ((x,z))=\CardZ((x,y))+\mathbbm{1}_{\{y \textrm{ is an integer}\}}+\CardZ((y,z))
\end{equation}
for all real numbers $x<y<z$. By~\eqref{eq:factL} with $x=P_3$, for $L=n+k$ and for $L=m-k$, we have
\begin{equation}\label{eq:factLH3}
\begin{split}
\CardZ\left(\left(P_3-\tfrac{n+k}{2},P_3+\tfrac{n+k}{2}\right)\right)+\mathbbm{1}_{\{P_3+\frac{n+k}{2} \textrm{ is an integer}\}}&=n+k,\\
\CardZ\left(\left(P_3-\tfrac{m-k}{2},P_3+\tfrac{m-k}{2}\right)\right)+\mathbbm{1}_{\{P_3+\frac{m-k}{2} \textrm{ is an integer}\}}&=m-k.
\end{split}
\end{equation}

(a) This is contained in Corollary~\ref{cor:H3}.

(b) Since $f_3$ takes negative values on $\mathbb{T}$, Lemma~\ref{lem:f3sign} gives $f_3(r_{3,*})<0$ and that $(\sigma_0,\sigma_1)\cap\mathbb{T}$ is non-empty, hence $\sigma_0<\fa$ and $\fc<\sigma_1$. Every $r\in(\sigma_0,\sigma_1)\cap\mathbb{T}$ satisfies $f_3(r)<0$, and then $r<r_0$ by Lemma~\ref{lem:windowH3}. Hence the supremum of the non-empty set $(\sigma_0,\sigma_1)\cap\mathbb{T}$, which is equal to $\min\{\sigma_1,\fa\}$, is at most $r_0$. Since $r_0<\fa$ by Lemma~\ref{lem:general}~(i), we obtain $\sigma_1\leq r_0<\fa$. In addition, $D(\fa)=0$. By Lemma~\ref{lem:deriH3} and Lemma~\ref{lem:f3sign}, the function $\Omega_3$ is strictly increasing on $[\sigma_1,\fa]$.

Assume that $\sigma_0\leq\fc$, which is equivalent to $f_3(\fc)\leq 0$, that is, to $(n+k)|A|\fc^{n-m}\leq(m-k)|B|$ by Lemma~\ref{lem:f3sign}. Then $\Omega_3$ is strictly decreasing on $[\fc,\sigma_1]$, so that $\Omega_3(\sigma_1)<0$, and Lemma~\ref{lem:piece} on $(\fc,\sigma_1)$ and on $(\sigma_1,\fa)$ gives
\begin{equation}\label{eq:N3b1}
\begin{split}
N_3(\fa)&=\CardZ((P_3+\Omega_3(\sigma_1),P_3))+\CardZ((P_3,P_3-\Omega_3(\sigma_1)))\\
&\quad+\mathbbm{1}_{\{P_3+\Omega_3(\sigma_1) \textrm{ is an integer}\}}+\mathbbm{1}_{\{P_3-\Omega_3(\sigma_1) \textrm{ is an integer}\}}\\
&\quad+\CardZ\left(\left(P_3+\Omega_3(\sigma_1),P_3+\tfrac{n+k}{2}\right)\right)+\CardZ\left(\left(P_3-\tfrac{n+k}{2},P_3-\Omega_3(\sigma_1)\right)\right).
\end{split}
\end{equation}
By~\eqref{eq:factsplit} with $x=P_3$ and $y=-\Omega_3(\sigma_1)$, the first line on the right-hand side of~\eqref{eq:N3b1} plus $\mathbbm{1}_{\{P_3 \textrm{ is an integer}\}}$ is equal to $\CardZ((P_3+\Omega_3(\sigma_1),P_3-\Omega_3(\sigma_1)))$. By~\eqref{eq:rangeH3} we have $|\Omega_3(\sigma_1)|<\frac{n+k}{2}$, and~\eqref{eq:factincl} shows that the last line of~\eqref{eq:N3b1} is equal to
\[
\CardZ\left(\left(P_3-\tfrac{n+k}{2},P_3+\tfrac{n+k}{2}\right)\right)+\CardZ((P_3+\Omega_3(\sigma_1),P_3-\Omega_3(\sigma_1))).
\]
Inserting these identities into~\eqref{eq:totalH3gen} and using~\eqref{eq:factLH3} we obtain~\eqref{eq:totalH3b1}.

Assume that $\fc<\sigma_0$. Then $\Omega_3$ is strictly increasing on $[\fc,\sigma_0]$ and strictly decreasing on $[\sigma_0,\sigma_1]$, so that $\Omega_3(\sigma_0)>0$ and $\Omega_3(\sigma_1)<\Omega_3(\sigma_0)$. Lemma~\ref{lem:piece} on $(\fc,\sigma_0)$, on $(\sigma_0,\sigma_1)$ and on $(\sigma_1,\fa)$ gives
\begin{equation}\label{eq:N3b2}
\begin{split}
N_3(\fa)&=\CardZ((P_3-\Omega_3(\sigma_0),P_3))+\CardZ((P_3,P_3+\Omega_3(\sigma_0)))\\
&\quad+\mathbbm{1}_{\{P_3+\Omega_3(\sigma_0) \textrm{ is an integer}\}}+\mathbbm{1}_{\{P_3-\Omega_3(\sigma_0) \textrm{ is an integer}\}}\\
&\quad+\CardZ((P_3+\Omega_3(\sigma_1),P_3+\Omega_3(\sigma_0)))+\CardZ((P_3-\Omega_3(\sigma_0),P_3-\Omega_3(\sigma_1)))\\
&\quad+\mathbbm{1}_{\{P_3+\Omega_3(\sigma_1) \textrm{ is an integer}\}}+\mathbbm{1}_{\{P_3-\Omega_3(\sigma_1) \textrm{ is an integer}\}}\\
&\quad+\CardZ\left(\left(P_3+\Omega_3(\sigma_1),P_3+\tfrac{n+k}{2}\right)\right)+\CardZ\left(\left(P_3-\tfrac{n+k}{2},P_3-\Omega_3(\sigma_1)\right)\right).
\end{split}
\end{equation}
By~\eqref{eq:factsplit}, the first line on the right-hand side of~\eqref{eq:N3b2} plus $\mathbbm{1}_{\{P_3 \textrm{ is an integer}\}}$ is equal to
\[
\CardZ((P_3-\Omega_3(\sigma_0),P_3+\Omega_3(\sigma_0))).
\]
By~\eqref{eq:rangeH3} we have
\[
P_3+\Omega_3(\sigma_1)<P_3+\Omega_3(\sigma_0)<P_3+\tfrac{n+k}{2}\qquad\textrm{ and }\qquad P_3-\tfrac{n+k}{2}<P_3-\Omega_3(\sigma_0)<P_3-\Omega_3(\sigma_1).
\]
We apply~\eqref{eq:factpoint} to the two intervals in the last line of~\eqref{eq:N3b2}, at the points $P_3+\Omega_3(\sigma_0)$ and $P_3-\Omega_3(\sigma_0)$, respectively, and then twice to the first interval in~\eqref{eq:factLH3}, at the same two points. We find that the last line of~\eqref{eq:N3b2} plus $\CardZ((P_3-\Omega_3(\sigma_0),P_3+\Omega_3(\sigma_0)))$ is equal to
\[
\begin{split}
&\CardZ\left(\left(P_3-\tfrac{n+k}{2},P_3+\tfrac{n+k}{2}\right)\right)+\CardZ((P_3+\Omega_3(\sigma_1),P_3+\Omega_3(\sigma_0)))\\
&\quad+\CardZ((P_3-\Omega_3(\sigma_0),P_3-\Omega_3(\sigma_1))).
\end{split}
\]
Inserting these identities into~\eqref{eq:totalH3gen} and using~\eqref{eq:factLH3} we obtain~\eqref{eq:totalH3b2}.

(c) We recall that $\fb_1=\fb_2=\fb$ in shape (ii). By Lemma~\ref{lem:f3sign} we have $f_3(r_{3,*})<0$, $\sigma_0<\sigma_1=\fb$ in shape (ii) and $\sigma_0<\fb_1<\sigma_1<\fb_2$ in shape (iii). Since $f_3(r)>0$ for all $r\in(\sigma_1,\infty)$, Lemma~\ref{lem:deriH3} shows that the function $\Omega_3$ is strictly increasing on $[\fb_2,\fa]$. We recall that $\Omega_3(\fb_1)=\Omega_3(\fb_2)=-\frac{m-k}{2}$, see~\eqref{eq:omega3ext}. By Lemma~\ref{lem:piece}, the number of pairs $(s,\varepsilon)\in(\fb_2,\fa)\times\{-1,1\}$ such that $P_3+\varepsilon\Omega_3(s)$ is an integer is equal to
\[
\CardZ\left(\left(P_3-\tfrac{m-k}{2},P_3+\tfrac{n+k}{2}\right)\right)+\CardZ\left(\left(P_3-\tfrac{n+k}{2},P_3+\tfrac{m-k}{2}\right)\right),
\]
which by~\eqref{eq:factincl} is equal to
\begin{equation}\label{eq:outerH3}
\CardZ\left(\left(P_3-\tfrac{n+k}{2},P_3+\tfrac{n+k}{2}\right)\right)+\CardZ\left(\left(P_3-\tfrac{m-k}{2},P_3+\tfrac{m-k}{2}\right)\right).
\end{equation}

Assume that $\sigma_0\leq\fc$, which is equivalent to $f_3(\fc)\leq 0$, that is, to $(n+k)|A|\fc^{n-m}\leq(m-k)|B|$ by Lemma~\ref{lem:f3sign}. Then $\Omega_3$ is strictly decreasing on $[\fc,\fb_1]$, and by Lemma~\ref{lem:piece} the number of pairs $(s,\varepsilon)\in(\fc,\fb_1)\times\{-1,1\}$ such that $P_3+\varepsilon\Omega_3(s)$ is an integer is equal to
\[
\CardZ\left(\left(P_3-\tfrac{m-k}{2},P_3\right)\right)+\CardZ\left(\left(P_3,P_3+\tfrac{m-k}{2}\right)\right).
\]
By~\eqref{eq:factsplit}, this number plus $\mathbbm{1}_{\{P_3 \textrm{ is an integer}\}}$ is equal to the second term in~\eqref{eq:outerH3}. Hence $N_3(\fa)$ plus $\mathbbm{1}_{\{P_3 \textrm{ is an integer}\}}$ is equal to the first term in~\eqref{eq:outerH3} plus twice the second term in~\eqref{eq:outerH3}, and~\eqref{eq:totalH3gen} and~\eqref{eq:factLH3} give that the total number of roots is equal to
\[
k+(n+k)+2(m-k)-2\,\mathbbm{1}_{\{P_3+\frac{m-k}{2} \textrm{ is an integer}\}}+D(\fa)\,\mathbbm{1}_{\{P_3+\frac{m-k}{2} \textrm{ is an integer}\}},
\]
which is the number~\eqref{eq:totalH3c1}.

Assume that $\fc<\sigma_0$. Then $\Omega_3$ is strictly increasing on $[\fc,\sigma_0]$ and strictly decreasing on $[\sigma_0,\fb_1]$, so that $\Omega_3(\sigma_0)>0$. By Lemma~\ref{lem:piece} on $(\fc,\sigma_0)$ and on $(\sigma_0,\fb_1)$, the number of pairs $(s,\varepsilon)\in(\fc,\fb_1)\times\{-1,1\}$ such that $P_3+\varepsilon\Omega_3(s)$ is an integer is equal to
\begin{equation}\label{eq:N3inner}
\begin{split}
&\CardZ((P_3-\Omega_3(\sigma_0),P_3))+\CardZ((P_3,P_3+\Omega_3(\sigma_0)))\\
&\quad+\mathbbm{1}_{\{P_3+\Omega_3(\sigma_0) \textrm{ is an integer}\}}+\mathbbm{1}_{\{P_3-\Omega_3(\sigma_0) \textrm{ is an integer}\}}\\
&\quad+\CardZ\left(\left(P_3-\tfrac{m-k}{2},P_3+\Omega_3(\sigma_0)\right)\right)+\CardZ\left(\left(P_3-\Omega_3(\sigma_0),P_3+\tfrac{m-k}{2}\right)\right).
\end{split}
\end{equation}
By~\eqref{eq:factsplit}, the first line of~\eqref{eq:N3inner} plus $\mathbbm{1}_{\{P_3 \textrm{ is an integer}\}}$ is equal to $\CardZ((P_3-\Omega_3(\sigma_0),P_3+\Omega_3(\sigma_0)))$. The union and the intersection of the two intervals in the last line of~\eqref{eq:N3inner} are the two intervals
\[
\left(P_3-\tfrac{m-k}{2},P_3+\tfrac{m-k}{2}\right)\qquad\textrm{ and }\qquad(P_3-\Omega_3(\sigma_0),P_3+\Omega_3(\sigma_0)),
\]
in the order that depends on the sign of $\Omega_3(\sigma_0)-\frac{m-k}{2}$. By~\eqref{eq:factincl}, the last line of~\eqref{eq:N3inner} is equal to
\[
\CardZ\left(\left(P_3-\tfrac{m-k}{2},P_3+\tfrac{m-k}{2}\right)\right)+\CardZ((P_3-\Omega_3(\sigma_0),P_3+\Omega_3(\sigma_0))).
\]
Using~\eqref{eq:totalH3gen} and~\eqref{eq:factLH3} as in the case $\sigma_0\leq\fc$, and adding the number~\eqref{eq:outerH3}, we find that the total number of roots is equal to the number~\eqref{eq:totalH3c1} plus the number~\eqref{eq:totalH3c2}.
\end{proof}

\subsection{Proof of Theorem~\ref{th:wilmshurst}~(b) and~(c)}
Item~(b) is contained in Corollary~\ref{cor:totalH2}. We prove item~(c), where $d=\gc(n+k,m-k)$. By Proposition~\ref{prop:gcd}, the total number of roots of~\eqref{eq:H3} is obtained from the numbers given in Lemma~\ref{lem:totalH3} by replacing each term $\CardZ((x,y))$ by $d\,\CardZ((\frac{x}{d},\frac{y}{d}))$ and each indicator function $\mathbbm{1}_{\{x \textrm{ is an integer}\}}$ by $d\,\mathbbm{1}_{\{\frac{x}{d} \textrm{ is an integer}\}}$, whereas the numbers $n+2k$ and $n+2m$ are not modified. We consider the open intervals
\begin{equation}\label{eq:intmu}
\left(\frac{1}{d}\left(P_3-\frac{m-k}{2}\right),\frac{1}{d}\left(P_3+\frac{m-k}{2}\right)\right)
\end{equation}
and
\begin{equation}\label{eq:intkappa}
\left(\frac{1}{d}\left(P_3-\kappa_3\right),\frac{1}{d}\left(P_3+\kappa_3\right)\right).
\end{equation}
By~\eqref{eq:factL} with $x=\frac{P_3}{d}$ and $L=\frac{m-k}{d}$, the interval~\eqref{eq:intmu} contains at most $\frac{m-k}{d}$ integers. By~\eqref{eq:countlength}, the interval~\eqref{eq:intkappa} contains at most $\lceil\frac{2\kappa_3}{d}\rceil$ integers.

In case~(a) of Lemma~\ref{lem:totalH3} the total number of roots is $n+2k<n+2m$.

In case~(b) of Lemma~\ref{lem:totalH3} with $\sigma_0\leq\fc$, the total number of roots is at most $n+2k$ plus $2d$ times the number of integers in the closed interval with endpoints $\frac{1}{d}(P_3+\Omega_3(\sigma_1))$ and $\frac{1}{d}(P_3-\Omega_3(\sigma_1))$. Since $\Omega_3(\sigma_1)<0$,~\eqref{eq:rangeH3} gives $|\Omega_3(\sigma_1)|<\frac{m-k}{2}$, so that this closed interval is contained in the interval~\eqref{eq:intmu}. Hence the total number of roots is at most $n+2k+2(m-k)=n+2m$.

In case~(b) of Lemma~\ref{lem:totalH3} with $\fc<\sigma_0$, the total number of roots is at most $n+2k$ plus $2d$ times the sum of the numbers of integers in the two closed intervals
\[
\left[\tfrac{1}{d}(P_3+\Omega_3(\sigma_1)),\tfrac{1}{d}(P_3+\Omega_3(\sigma_0))\right]\qquad\textrm{ and }\qquad\left[\tfrac{1}{d}(P_3-\Omega_3(\sigma_0)),\tfrac{1}{d}(P_3-\Omega_3(\sigma_1))\right].
\]
Since $\sigma_0\in\mathbb{T}$ and $f_3(\sigma_0)=0$, Lemma~\ref{lem:windowH3} gives
\[
-\frac{m-k}{2}<\Omega_3(\sigma_1)<\Omega_3(\sigma_0)<\kappa_3.
\]
Hence the first closed interval and the second closed interval are contained in the open intervals
\[
\left(\tfrac{1}{d}\left(P_3-\tfrac{m-k}{2}\right),\tfrac{1}{d}(P_3+\kappa_3)\right)\qquad\textrm{ and }\qquad\left(\tfrac{1}{d}(P_3-\kappa_3),\tfrac{1}{d}\left(P_3+\tfrac{m-k}{2}\right)\right),
\]
respectively. The union and the intersection of these two open intervals are the intervals~\eqref{eq:intmu} and~\eqref{eq:intkappa}, in the order that depends on the sign of $\kappa_3-\frac{m-k}{2}$. By~\eqref{eq:factincl}, the total number of roots is at most
\[
n+2k+2d\left(\frac{m-k}{d}+\left\lceil\frac{2\kappa_3}{d}\right\rceil\right)=n+2m+2d\left\lceil\frac{2\kappa_3}{d}\right\rceil.
\]

In case~(c) of Lemma~\ref{lem:totalH3} with $\sigma_0\leq\fc$, the total number of roots is at most $n+2m$. In case~(c) with $\fc<\sigma_0$, it is at most $n+2m$ plus $2d$ times the number of integers in the closed interval with endpoints $\frac{1}{d}(P_3-\Omega_3(\sigma_0))$ and $\frac{1}{d}(P_3+\Omega_3(\sigma_0))$. Since $\sigma_0\in\mathbb{T}$ and $f_3(\sigma_0)=0$, Lemma~\ref{lem:windowH3} gives $0<\Omega_3(\sigma_0)<\kappa_3$, so that this closed interval is contained in the interval~\eqref{eq:intkappa}. In all the cases, the total number of roots of~\eqref{eq:H3} is at most the first number in~\eqref{eq:wilmH3}.

It remains to prove the last two inequalities in~\eqref{eq:wilmH3}. By Lemma~\ref{lem:windowH3}, $2\kappa_3<k(m-k)/(n-k)<k$. Since $d$ divides $m-k$,
\[
d\left\lceil\frac{2\kappa_3}{d}\right\rceil
\leq d\left\lceil\frac{k}{d}\right\rceil
\leq k+d-1\leq m-1.
\]
Hence the first number in~\eqref{eq:wilmH3} is at most $n+4m-2$. Finally,
\[
m(m-1)+3n-2-(n+4m-2)=(m-1)(m-2)+2(n-m-1)\geq0.
\]
\qedw

\subsection{Proof of Corollary~\ref{cor:uniform}}\label{sec:pruniform}
Since $m\leq n-1$ and $k\leq n-2$, we have $3n+2k-4\leq 5n-8$, $n+2m+2k\leq 5n-6$ and $n+4m-2\leq 5n-6$, and the upper bound follows from Theorem~\ref{th:wilmshurst}. For equality we take
\[
\mathscr H_2(\z)=\z^n+3\overline{\z}^{\,n-1}+\z^{n-2}.
\]
Since $\mathscr B(1)=1>0$, the triangle domain has shape (iii). Since $\gc(n-k,m+k)=\gc(2,2n-3)=1$, Corollary~\ref{cor:H2gap}~(d) gives $n+2(n-1)+2(n-2)=5n-6$ roots.
\qedw

\subsection{Proof of Theorem~\ref{th:maxima}}\label{sec:prmaxima}
(a) Let $A$ and $C$ be non-zero complex numbers. For a non-zero complex number $B$, let $r_0$ and $r_1$ be given in~\eqref{eq:r0b} and~\eqref{eq:r0r1}. Since $(m+k)(n-k)>(m-k)(n+k)$, we have
\[
\left(\tfrac{m+k}{n+k}\right)^{\frac{1}{n-m}}r_1>r_0\qquad\textrm{ and then }\qquad\mathscr{B}\left(\left(\tfrac{m+k}{n+k}\right)^{\frac{1}{n-m}}r_1\right)<\mathscr{B}(r_0),
\]
because $\mathscr{B}$ attains its global maximum over $[0,\infty)$ only at $r_0$. By~\eqref{eq:defABC} we have
\[
\mathscr{B}(r_0)=\frac{n-m}{n-k}\,|B|r_0^{m-k}-|C|\quad\textrm{ and }\quad\mathscr{B}\left(\left(\tfrac{m+k}{n+k}\right)^{\frac{1}{n-m}}r_1\right)=\frac{n-m}{n+k}\,|B|\left(\tfrac{m+k}{n+k}\right)^{\frac{m-k}{n-m}}r_1^{m-k}-|C|,
\]
where $|B|r_0^{m-k}$ and $|B|r_1^{m-k}$ are positive multiples of $|B|^{\frac{n-k}{n-m}}$ with factors that depend only on $n$, $m$, $k$ and $|A|$. Hence there exists $|B|>0$ such that the first of these two values of $\mathscr{B}$ is positive and the second one is negative. We fix such a modulus $|B|$. Then $\mathbb{T}$ has shape (iii), so that $\fb_1<r_0<\fb_2$ and $\mathscr{B}(r)>0$ for all $r\in(\fb_1,\fb_2)$. Since the second value is negative and it is attained at a radius larger than $r_0$, we obtain $\fb_2<(\frac{m+k}{n+k})^{\frac{1}{n-m}}r_1$, that is, $(n+k)|A|\fb_2^{n-m}<(m+k)|B|$, and Lemma~\ref{lem:general}~(vi) gives $f_1(\fb_2)<0$. By~\eqref{eq:defP1}, the pivot $P_1$ is a non-constant affine function of the argument $\beta$ of $B$, so that we can choose $\beta$ such that $(P_1+\frac{m+k}{2})/d$ is an integer. The number given in Corollary~\ref{cor:totalH1}~(d) is the sum of $n+2k$ and of non-negative terms, among which the indicator of the statement that $P_1+\frac{m+k}{2}$ is an integer appears twice. By Corollary~\ref{cor:totalH1}~(d) and Proposition~\ref{prop:gcd}, the total number of roots of~\eqref{eq:H11} is therefore at least $n+2k+2d$. If $2\kappa_1\leq d$, then the first number in~\eqref{eq:wilmH1} is equal to $n+2k+2d$, since $\kappa_1>0$, and Theorem~\ref{th:wilmshurst}~(a) shows that $n+2k+2d$ is the maximum. Finally, $2\kappa_1<k$ by Lemma~\ref{lem:windowH1}, so that $2\kappa_1\leq d$ when $d\geq k$.

(b) Assume that $\tau_3\leq 1$. Let $A$, $B$ and $C$ be non-zero complex numbers such that $f_3(r_{3,*})<0$, and let $\sigma_0<r_{3,*}<\sigma_1$ be the positive roots of $f_3$, see Lemma~\ref{lem:f3sign}. We claim that $\sigma_0<\fc$. Since $\sigma_0<r_{3,*}$, the definition of $r_{3,*}$ gives
\begin{equation}\label{eq:belowcrit}
(n-k)(n^2-mk)|A|^2\sigma_0^{2(n-k)}<m(m-k)^2|B|^2\sigma_0^{2(m-k)},
\end{equation}
and $f_3(\sigma_0)=0$ reads
\begin{equation}\label{eq:f3zero}
m(m-k)|B|^2\sigma_0^{2(m-k)}=(n^2-mk)|A|^2\sigma_0^{2(n-k)}+k(m-k)|C|^2.
\end{equation}
Multiplying~\eqref{eq:f3zero} by $m-k$ and inserting the result into~\eqref{eq:belowcrit}, and then using~\eqref{eq:f3zero} again, we obtain
\[
(n-m)(n^2-mk)|A|^2\sigma_0^{2(n-k)}<k(m-k)^2|C|^2\qquad\textrm{ and }\qquad m(n-m)|B|^2\sigma_0^{2(m-k)}<k(n-k)|C|^2.
\]
Taking square roots and adding, we find by~\eqref{eq:tau3} that $|A|\sigma_0^{n-k}+|B|\sigma_0^{m-k}<\tau_3|C|\leq|C|$, that is, $\mathscr{C}(\sigma_0)>0$, which yields $\sigma_0<\fc$ and proves the claim.

We recall that $d=\gc(n+k,m-k)$ for $j=3$. By the claim, the cases with $\fc<\sigma_0$ in Lemma~\ref{lem:totalH3}~(b) and~(c) do not occur. By Lemma~\ref{lem:totalH3} and Proposition~\ref{prop:gcd}, the total number of roots of~\eqref{eq:H3} is equal to $n+2k$ in case~(a), and to the numbers~\eqref{eq:totalH3b1} and~\eqref{eq:totalH3c1}, modified as in Proposition~\ref{prop:gcd}, in case~(b) and in case~(c), respectively. In case~(b) we have $-\frac{m-k}{2}<\Omega_3(\sigma_1)<0$ by~\eqref{eq:rangeH3} and Lemma~\ref{lem:totalH3}~(b), so that the closed interval with endpoints $\frac{1}{d}(P_3+\Omega_3(\sigma_1))$ and $\frac{1}{d}(P_3-\Omega_3(\sigma_1))$ has length less than $\frac{m-k}{d}$ and contains at most $\frac{m-k}{d}$ integers. The modified number~\eqref{eq:totalH3b1} is at most $n+2k$ plus $2d$ times the number of integers in this closed interval, that is, at most $n+2m$. The modified number~\eqref{eq:totalH3c1} is at most $n+2m$, and it is equal to $n+2m$ in shape (iii), where $D(\fa)=2$. If $|B|>|A|+|C|$, then $\mathscr{B}(1)>0$ and $\mathbb{T}$ has shape (iii), so that $n+2m$ is the maximum.
\qedw

\appendix
\section{Bohl's method: finding the pivot terms for \texorpdfstring{$\mathscr{H}_1$}{H1}}\label{ap:H1}

In Appendix~\ref{ap:H1} we determine the non-zero roots of~\eqref{eq:H11} by counting the radii and signs for which $P_1+\varepsilon\Omega_1(r)$ is an integer. The two signs coincide in the congruences at a degenerate triangle, and the number of solutions depends on $\gc(n+k,m+k)$. We also prove Lemma~\ref{lem:general}. We do not assume that $C>0$. Lemma~\ref{lem:triangle} is due to Bohl, see p.~558 of~\cite{Bohl}. Lemma~\ref{lem:nosol}, Proposition~\ref{prop:unoH1} and Proposition~\ref{prop:dosH1} adapt Lemma~2.6, Proposition~2.3 and Proposition~2.4 of~\cite{Barrera}, respectively. Recall the notation~\eqref{eq:congruence}.

For $r>0$ and $\phi\in\mathbb{R}$, dividing $\mathscr{H}_1(re^{\ii\phi})$ by $r^ke^{\ii(\gamma-k\phi)}$ shows that $re^{\ii\phi}$ is a root of~\eqref{eq:H11} if and only if
\begin{equation}\label{eq:rotated}
|A|r^{n-k}e^{\ii(\alpha-\gamma+(n+k)\phi)}+|B|r^{m-k}e^{\ii(\beta-\gamma+(m+k)\phi)}+|C|=0.
\end{equation}
For $r\in\overline{\mathbb{T}}$ we keep the notation $w_1(r)$ and $w_2(r)$ for the angles opposite to the sides of lengths $|A|r^{n-k}$ and $|B|r^{m-k}$ of the (possibly degenerate) triangle. At the points of $\overline{\mathbb{T}}\setminus\mathbb{T}$ we have $(w_1(r),w_2(r))=(0,0)$ at $\fc$, $(w_1(r),w_2(r))=(\pi,0)$ at $\fa$ and $(w_1(r),w_2(r))=(0,\pi)$ at $\fb$, $\fb_1$ and $\fb_2$, in agreement with~\eqref{eq:omegaext}.

\begin{lemma}[Closing a triangle]\label{lem:triangle}
Let $x,y,z>0$ be the side lengths of a possibly degenerate triangle, and let $w_1$ and $w_2$ be the angles opposite to the sides of lengths $x$ and $y$, respectively. Let $\theta_1,\theta_2\in\mathbb{R}$. Then
\[
xe^{\ii\theta_1}+ye^{\ii\theta_2}+z=0
\]
if and only if there exists $\varepsilon\in\{-1,1\}$ such that
\[
\theta_1\equiv\pi-\varepsilon w_2\quad\textrm{ and }\quad\theta_2\equiv\pi+\varepsilon w_1.
\]
\end{lemma}

\begin{proof}
The projection formula $z=x\cos(w_2)+y\cos(w_1)$ and the Law of Sines $x\sin(w_2)=y\sin(w_1)$, which also hold for degenerate triangles, give
\begin{equation}\label{eq:closing}
xe^{-\ii\varepsilon w_2}+ye^{\ii\varepsilon w_1}=z\quad\textrm{ for each }\varepsilon\in\{-1,1\}.
\end{equation}
Multiplying~\eqref{eq:closing} by $-1=e^{\ii\pi}$ proves the \textit{if} part. Conversely, assume that $xe^{\ii\theta_1}+ye^{\ii\theta_2}+z=0$. Then $|xe^{\ii\theta_1}+z|=y$, that is,
\[
x^2+z^2+2xz\cos(\theta_1)=y^2.
\]
By the Law of Cosines $\cos(\theta_1)=-\cos(w_2)$, hence $\theta_1\equiv\pi-\varepsilon w_2$ for some $\varepsilon\in\{-1,1\}$. By~\eqref{eq:closing} we obtain
\[
ye^{\ii\theta_2}=-z+xe^{-\ii\varepsilon w_2}=-ye^{\ii\varepsilon w_1},
\]
that is, $\theta_2\equiv\pi+\varepsilon w_1$.
\end{proof}

\begin{lemma}[A system of two congruences]\label{lem:congr}
Let $p$ and $q$ be positive integers, and let $\theta_1,\theta_2\in\mathbb{R}$.
\begin{itemize}
\item[(a)] If $\gc(p,q)=1$, then the system $p\phi\equiv\theta_1$, $q\phi\equiv\theta_2$ has a solution $\phi\in\mathbb{R}$ if and only if $q\theta_1-p\theta_2\in 2\pi\mathbb{Z}$. In this case the solution is unique modulo $2\pi$.
\item[(b)] Let $d:=\gc(p,q)$. The system $p\phi\equiv\theta_1$, $q\phi\equiv\theta_2$ has a solution $\phi\in\mathbb{R}$ if and only if $(q\theta_1-p\theta_2)/d\in 2\pi\mathbb{Z}$. In this case it has exactly $d$ solutions modulo $2\pi$.
\end{itemize}
\end{lemma}

\begin{proof}
For (a), assume that $\gc(p,q)=1$. If $\phi$ is a solution, then
\[
q\theta_1-p\theta_2\equiv qp\phi-pq\phi=0.
\]
Conversely, assume that $q\theta_1-p\theta_2\in2\pi\mathbb{Z}$. By B\'ezout's identity there exist $\lambda,\mu\in\mathbb{Z}$ such that $\lambda p+\mu q=1$. Then $\phi=\lambda\theta_1+\mu\theta_2$ is a solution, since
\[
\begin{split}
p\phi&=(\lambda p+\mu q)\theta_1-\mu(q\theta_1-p\theta_2)\equiv\theta_1,\\
q\phi&=(\lambda p+\mu q)\theta_2+\lambda(q\theta_1-p\theta_2)\equiv\theta_2.
\end{split}
\]
The difference of two solutions, multiplied by $p$ and multiplied by $q$, belongs to $2\pi\mathbb{Z}$. Since $\lambda p+\mu q=1$, this difference belongs to $2\pi\mathbb{Z}$.
This proves~(a). For~(b), note that $\gc(p/d,q/d)=1$, and that $\phi$ solves the system if and only if $d\phi$ solves the system of~(a) with $p/d$ and $q/d$ in place of $p$ and $q$. By~(a), the latter system has a solution if and only if $(q\theta_1-p\theta_2)/d\in2\pi\mathbb{Z}$, and in this case its solution is unique modulo $2\pi$. Since the map $\phi\mapsto d\phi$, considered modulo $2\pi$, takes each value exactly $d$ times, the system $p\phi\equiv\theta_1$, $q\phi\equiv\theta_2$ has exactly $d$ solutions modulo $2\pi$.
\end{proof}

\begin{lemma}\label{lem:nosol}
Assume Hypothesis~\ref{hyp:standing}. Let $r>0$ be such that $|A|r^n$, $|B|r^m$ and $|C|r^k$ are not the side lengths of a possibly degenerate triangle, that is, $r\notin\overline{\mathbb{T}}$. Then there is no root of~\eqref{eq:H11} of modulus $r$. The same holds for~\eqref{eq:H2} and~\eqref{eq:H3}.
\end{lemma}

\begin{proof}
If three complex numbers of moduli $x$, $y$, $z$ add up to zero, then the triangle inequality gives $x\leq y+z$, $y\leq x+z$ and $z\leq x+y$. Apply this to~\eqref{eq:rotated}, and to the analogous identities for~\eqref{eq:H2} and~\eqref{eq:H3}.
\end{proof}

\begin{proposition}\label{prop:unoH1}
Assume Hypothesis~\ref{hyp:standing}. Let $\z_0=re^{\ii\phi}$ be a non-zero root of~\eqref{eq:H11} with $r>0$ and $\phi\in\mathbb{R}$. Then $r\in\overline{\mathbb{T}}$ and there exists $\varepsilon\in\{-1,1\}$ such that
\begin{equation}\label{eq:type}
\alpha-\gamma+(n+k)\phi\equiv\pi-\varepsilon w_2(r)
\quad\textrm{ and }\quad
\beta-\gamma+(m+k)\phi\equiv\pi+\varepsilon w_1(r).
\end{equation}
We say that $\z_0$ is a root of type $\varepsilon$. In particular, $P_1+\varepsilon\Omega_1(r)$ is an integer.
\end{proposition}

\begin{proof}
By Lemma~\ref{lem:nosol} we have $r\in\overline{\mathbb{T}}$, and Lemma~\ref{lem:triangle} applied to~\eqref{eq:rotated} gives~\eqref{eq:type}. Multiplying the first congruence in~\eqref{eq:type} by $m+k$ and the second one by $n+k$ and subtracting, we obtain
\begin{equation}\label{eq:identity1}
(m+k)(\alpha-\gamma-\pi)-(n+k)(\beta-\gamma-\pi)\equiv-\varepsilon\big((n+k)w_1(r)+(m+k)w_2(r)\big),
\end{equation}
and dividing~\eqref{eq:identity1} by $2\pi$ shows that $P_1+\varepsilon\Omega_1(r)$ is an integer.
\end{proof}

\begin{proposition}\label{prop:dosH1}
Assume Hypothesis~\ref{hyp:standing} and that $\gc(n+k,m+k)=1$. Let $r\in\mathbb{T}$ and $\varepsilon\in\{-1,1\}$ be such that $P_1+\varepsilon\Omega_1(r)$ is an integer. Then~\eqref{eq:H11} has exactly one root of modulus $r$ and type $\varepsilon$. Moreover, a root of modulus $r$ cannot be of type $1$ and of type $-1$ at the same time.
\end{proposition}

\begin{proof}
By Lemma~\ref{lem:triangle} and~\eqref{eq:rotated}, $re^{\ii\phi}$ is a root of type $\varepsilon$ if and only if
\begin{equation}\label{eq:system1}
(n+k)\phi\equiv\pi-\varepsilon w_2(r)-(\alpha-\gamma)\quad\textrm{ and }\quad(m+k)\phi\equiv\pi+\varepsilon w_1(r)-(\beta-\gamma).
\end{equation}
A direct computation using~\eqref{eq:defP1} and~\eqref{eq:defomega1} gives
\[
\begin{split}
&(m+k)\big(\pi-\varepsilon w_2(r)-(\alpha-\gamma)\big)-(n+k)\big(\pi+\varepsilon w_1(r)-(\beta-\gamma)\big)\\
&\qquad=-2\pi\big(P_1+\varepsilon\Omega_1(r)\big)\in2\pi\mathbb{Z}.
\end{split}
\]
By Lemma~\ref{lem:congr}~(a) with $p=n+k$ and $q=m+k$, the system~\eqref{eq:system1} has exactly one solution $\phi$ modulo $2\pi$. If a root were of both types, the first congruence in~\eqref{eq:type} would give $2w_2(r)\equiv 0$, which contradicts $w_2(r)\in(0,\pi)$.
\end{proof}

\begin{lemma}[Roots on the degenerate circles]\label{lem:degen}
Assume Hypothesis~\ref{hyp:standing} and that $\gc(n+k,m+k)=1$. Let $s\in\overline{\mathbb{T}}\setminus\mathbb{T}$. Then~\eqref{eq:H11} has a root of modulus $s$ if and only if $P_1+\Omega_1(s)$ is an integer, and in this case this root is unique.
\end{lemma}

\begin{proof}
At $s$ we have $(w_1(s),w_2(s))\in\{(0,0),(\pi,0),(0,\pi)\}$, so the two choices of $\varepsilon$ in~\eqref{eq:type} give the same congruences, and $2\Omega_1(s)$ is an integer, so $P_1+\Omega_1(s)$ is an integer if and only if $P_1-\Omega_1(s)$ is an integer. The claim follows from Proposition~\ref{prop:unoH1} and from the proof of Proposition~\ref{prop:dosH1}, which uses $r\in\mathbb{T}$ only in its last sentence.
\end{proof}

\begin{proof}[Proof of Lemma~\ref{lem:general}]
(i) By~\eqref{eq:r0b},~\eqref{eq:r0r1} and~\eqref{eq:defcrit},
\[
r_0^{2(n-m)}=\left(\frac{m-k}{n-k}\right)^2\frac{|B|^2}{|A|^2},\qquad
r_*^{2(n-m)}=\frac{m(m-k)}{n(n-k)}\frac{|B|^2}{|A|^2},\qquad
r_1^{2(n-m)}=\frac{|B|^2}{|A|^2}.
\]
Since $n>m>k$, we have $n(m-k)<m(n-k)$, that is, $\frac{m-k}{n-k}<\frac{m}{n}$, which gives $r_0<r_*$. Since $m(m-k)<n(n-k)$, we have $r_*<r_1$. In addition,
\[
\mathscr{A}(r_1)-\mathscr{B}(r_1)=2r_1^{m-k}(|A|r_1^{n-m}-|B|)=0
\]
and $\mathscr{A}(r_1)+\mathscr{B}(r_1)=-2|C|$, so $\mathscr{A}(r_1)=-|C|<0$, which yields $r_1<\fa$.

(ii) For all $r>0$,
\[
\tfrac{\ud}{\ud r}f_1(r)=2(n-m)r^{2(m-k)-1}\left(n(n-k)|A|^2r^{2(n-m)}-m(m-k)|B|^2\right),
\]
which is negative on $(0,r_*)$ and positive on $(r_*,\infty)$. Clearly
\[
f_1(0)=(nm-k^2)|C|^2>0,
\]
since $nm>k^2$. Since $|A|r_1^{n-k}=|B|r_1^{m-k}$, we have
\[
f_1(r_1)=(n-m)^2|A|^2r_1^{2(n-k)}+(nm-k^2)|C|^2>0.
\]

(iii) This follows from~(ii) and the Intermediate Value Theorem.

(iv) Straightforward computations give
\begin{equation}\label{eq:deff1n}
\begin{split}
f_1(r)&=((n-k)|A|r^{n-k}-(m-k)|B|r^{m-k})^2+(nm-k^2)\mathscr{A}(r)\mathscr{B}(r)\\
&\quad+ k((n-k)|A|r^{n-k}-(m-k)|B|r^{m-k})(\mathscr{A}(r)-\mathscr{B}(r))
\end{split}
\end{equation}
for all $r\geq 0$, where $\mathscr{A}$ and $\mathscr{B}$ are given in~\eqref{eq:defABC}. By~\eqref{eq:r0b} we have
\[
(n-k)|A|r_0^{n-k}-(m-k)|B|r_0^{m-k}=0,
\]
hence
\[
f_1(r_0)=(nm-k^2)\mathscr{A}(r_0)\mathscr{B}(r_0).
\]
By~(i) we have $r_0<\fa$, hence $\mathscr{A}(r_0)<0$, and the sign of $f_1(r_0)$ is the opposite of the sign of $\mathscr{B}(r_0)$.

(v) By~\eqref{eq:defABC},
\begin{equation}\label{ec:new0}
\begin{split}
&((n-k)|A|r^{n-k}-(m-k)|B|r^{m-k})(\mathscr{A}(r)-\mathscr{B}(r))\\
&\qquad=2r^{2(m-k)}((n-k)|A|r^{n-m}-(m-k)|B|)(|A|r^{n-m}-|B|)
\end{split}
\end{equation}
for all $r\geq 0$. Both factors $(n-k)|A|r^{n-m}-(m-k)|B|$ and $|A|r^{n-m}-|B|$ are increasing in $r$, the first one vanishes at $r_0$ and the second one vanishes at $r_1>r_0$. Hence the right-hand side of~\eqref{ec:new0} is non-negative for all $r\in[0,r_0]\cup[r_1,\infty)$. For $r\in\mathbb{T}$ we have $\mathscr{A}(r)<0$ and $\mathscr{B}(r)<0$, hence $(nm-k^2)\mathscr{A}(r)\mathscr{B}(r)>0$. By~\eqref{eq:deff1n} we conclude that $f_1(r)>0$ for all $r\in\mathbb{T}$ with $r\leq r_0$ or $r\geq r_1$.

(vi) Straightforward computations give
\begin{equation}\label{eq:twofactor}
\begin{split}
f_1(r)&=\big((n-k)|A|r^{n-k}-(m-k)|B|r^{m-k}\big)\big((n+k)|A|r^{n-k}-(m+k)|B|r^{m-k}\big)\\
&\quad+(nm-k^2)\mathscr{A}(r)\mathscr{B}(r)
\end{split}
\end{equation}
for all $r\geq 0$. Since $\mathscr{C}(\fc)=0$, we have $|C|=|A|\fc^{n-k}+|B|\fc^{m-k}$, and inserting this identity into~\eqref{ec:rdef} we obtain
\[
f_1(\fc)=\big((n+k)|A|\fc^{n-k}+(m+k)|B|\fc^{m-k}\big)\big((n-k)|A|\fc^{n-k}+(m-k)|B|\fc^{m-k}\big)>0.
\]
For $s\in\{\fb,\fb_1,\fb_2\}$ we have $\mathscr{B}(s)=0$, and~\eqref{eq:twofactor} gives~\eqref{eq:f1atb}. By~\eqref{eq:r0b}, the factor $(n-k)|A|s^{n-m}-(m-k)|B|$ is negative for $s<r_0$ and positive for $s>r_0$. Assume that $\mathbb{T}$ has shape (iii), so that $\fb_1<r_0<\fb_2$. Since $(m-k)(n+k)<(m+k)(n-k)$, we have
\[
(n+k)|A|\fb_1^{n-m}<(n+k)|A|r_0^{n-m}=\frac{(n+k)(m-k)}{n-k}|B|<(m+k)|B|.
\]
Hence both factors in~\eqref{eq:f1atb} are negative for $s=\fb_1$, and $f_1(\fb_1)>0$. For $s=\fb_2$ the first factor in~\eqref{eq:f1atb} is positive, hence $f_1(\fb_2)<0$ if and only if $(n+k)|A|\fb_2^{n-m}<(m+k)|B|$.
\end{proof}

\phantomsection
\section*{Statements and declarations}
\addcontentsline{toc}{section}{Statements and declarations}

\noindent
\textbf{Acknowledgments.} Gerardo Barrera would like to express his gratitude to the Center for Mathematical Analysis, Geometry and Dynamical Systems CAMGSD and Instituto Superior T\'ecnico (IST) Lisbon, Portugal
for all the facilities used during this work.

\noindent
\textbf{Funding.}
The research of Gerardo Barrera is supported by Horizon Europe Marie Sk\l{}odowska-Curie Actions Staff Exchanges (project no.\ 101183168 -- LiBERA). Also, G.~Barrera was partially funded by Funda\c{c}\~ao para a Ci\^encia e Tecnologia (FCT), Portugal, and the Recovery and Resilience Plan (PRR) through projects UID/04459/2025 (\url{https://doi.org/10.54499/UID/04459/2025}) and UID/PRR/04459/2025 (\url{https://doi.org/10.54499/UID/PRR/04459/2025}).
The research of Waldemar Barrera is partially supported by SECIHTI-SNI 35822. The research of Juan Pablo Navarrete is partially supported by SECIHTI-SNI 35874.

\noindent
\textbf{Availability of data and material.}
All the coefficients needed to reproduce the numerical values are given in the manuscript.

\noindent
\textbf{Conflict of interest.} The authors declare that they have no conflict of interest.

\noindent
\textbf{Ethical approval.} Not applicable.

\noindent
\textbf{Authors' contributions.}
All authors have contributed equally to the manuscript.

\noindent
\textbf{Disclaimer.}
Funded by the European Union. Views and opinions expressed are however those of the author(s) only and do not necessarily reflect those of the European Union or the European Education and Culture Executive Agency (EACEA). Neither the European Union nor EACEA can be held responsible for them.

\noindent
\textbf{Disclaimer: Usage of AI.} The original ideas of this paper are the authors' own. After preparing the manuscript, the authors used Claude (Anthropic) and ChatGPT (OpenAI) to assist with literature searches, numerical computations, the verification of mathematical arguments, and the revision of the text and proofs. The authors independently verified all results and proofs and take full responsibility for the final manuscript.

\phantomsection

\end{document}